\documentclass[11pt]{amsart}
\usepackage{amsmath,amssymb,amsthm,mathtools}
\usepackage[margin=2.9cm]{geometry}

\usepackage[T1]{fontenc}
\usepackage{lmodern,microtype,xcolor}
\usepackage{booktabs,array,longtable}
\usepackage{tikz}
\usetikzlibrary{calc,shapes.geometric}
\definecolor{wallink}{gray}{0.22}
\definecolor{capink}{RGB}{42,85,103}
\usepackage{enumitem}
\usepackage[colorlinks=true,linkcolor=blue!50!black,citecolor=blue!50!black,%
urlcolor=blue!50!black]{hyperref}

\newtheorem{thm}{Theorem}[subsection]
\newtheorem{lemma}[thm]{Lemma}
\newtheorem{prop}[thm]{Proposition}
\newtheorem{cor}[thm]{Corollary}
\theoremstyle{definition}
\newtheorem{definition}[thm]{Definition}
\theoremstyle{remark}
\newtheorem{remark}[thm]{Remark}
\theoremstyle{plain}
\newtheorem{theorem}{Theorem}

\newtheorem{corollary}[theorem]{Corollary}

\newcommand{\C}{\mathbb{C}}
\newcommand{\R}{\mathbb{R}}
\newcommand{\Z}{\mathbb{Z}}
\newcommand{\CH}{\mathbf{H}^2_{\C}}
\newcommand{\B}{\mathbb{B}}
\newcommand{\ip}[2]{\langle #1,#2\rangle}
\newcommand{\hp}[2]{\langle #1,#2\rangle_0}
\renewcommand{\Re}{\operatorname{Re}}
\renewcommand{\Im}{\operatorname{Im}}

\DeclareMathOperator{\tr}{tr}
\DeclareMathOperator{\cl}{cl}
\DeclareMathOperator{\Gr}{Gr}
\DeclareMathOperator{\Ax}{Ax}
\newcommand{\Dih}{\mathrm{Dih}}
\newcommand{\Vc}{\mathcal V}
\newcommand{\eperp}[1]{e_{#1}^{\perp}}
\newcommand{\fp}{\mathfrak p}
\allowdisplaybreaks[1]
\title[Schwartz's conjecture for \lowercase{$(n,\infty,\infty)$} triangle groups]{Schwartz's
conjecture for \texorpdfstring{\lowercase{$(n,\infty,\infty)$}}{(n,inf,inf)} complex
hyperbolic triangle groups}
\author[K.~Gongopadhyay]{Krishnendu Gongopadhyay}
\address{Indian Institute of Science Education and Research (IISER) Mohali,
Knowledge City,
S.A.S.\ Nagar, Sector 81, P.O. Manauli, 140306, India}
\email{krishnendu@iisermohali.ac.in}

\author[A.~Pratoussevitch]{Anna Pratoussevitch}
\address{Department of Mathematical Sciences, University of Liverpool, Peach
Street,
Liverpool L69~7ZL, UK}
\email{annap@liverpool.ac.uk}

\subjclass[2020]{Primary 22E40; Secondary 20H10, 32M15, 51M10}
\keywords{Complex hyperbolic triangle groups, discrete embeddings, complex
reflections, bisectors, screw-parabolic isometries}
\hypersetup{pdftitle={Schwartz's conjecture for (n,infinity,infinity)
complex hyperbolic triangle groups},pdfauthor={Krishnendu Gongopadhyay and Anna
Pratoussevitch}}

\begin{document}

\begin{abstract}
We prove Schwartz's conjecture for complex hyperbolic triangle groups
of type $(n,\infty,\infty)$ for every $n\ge3$. These groups are
generated by three complex reflections $I_0,I_1,I_2$ of order two,
whose mirrors form a triangle with angles $\pi/n,0,0$. For each $n$,
the groups form a one-parameter family indexed by the angular
invariant $\theta\in[0,\pi]$. We show that the natural representation
of the corresponding real hyperbolic triangle group is a discrete
embedding if and only if Schwartz's two distinguished words $W_A$
and $W_B$ are nonelliptic.

The discrete embeddings occur precisely for
\[
\begin{cases}
\theta\in[\pi/n,\pi]        & \text{if }3\le n\le9,\\
\theta\in[\theta_B(n),\pi]  & \text{if }n\ge10.
\end{cases}
\]
At the left endpoint, $W_A$ is unipotent for $3\le n\le9$,
whereas $W_B$ is screw-parabolic for $n\ge10$. An explicit cubic
determines $\cos\theta_B(n)$. In particular, for $n\ge10$,
we establish the conjecture for an infinite family of type~B. Previously, discrete embeddings were known only on the range where $W_B$ is loxodromic and only for sufficiently large n, without an explicit bound, by Schwartz's horotube surgery theorem.

For $3\le n\le9$, a single bisector gives a ping-pong domain
throughout the interval of discrete embeddings. For $n\ge10$,
this construction fails near the left endpoint. We use the
fixed points of a conjugate of $W_B$ to construct a wedge
bounded by two bisectors through the finite vertex of the
triangle. To establish the required disjointness of the rotated wedges,
we study how rotation orbits intersect the bisectors by
analysing the sign changes of trigonometric polynomials
of degree at most two. This leads to a geometric
criterion for discreteness and faithfulness, which we verify
by explicit algebraic estimates.

Finally, by letting
$n\to\infty$, we recover the Goldman--Parker conjecture for  ideal triangle groups.
\end{abstract}
\maketitle

\section{Introduction}
\subsection{The groups}\label{ssec:groups}
A complex hyperbolic triangle with angles $\pi/n,0,0$ has one finite
vertex $P$ and two ideal vertices. We ask when the reflections in its
three sides give a discrete and faithful representation of the real
hyperbolic triangle group.

Fix an integer $n\ge3$ and put $\alpha=\pi/n$, $c=\cos\alpha$,
$s=\sin\alpha$ and $S=s^2$. Let $I_0,I_1,I_2$ be
complex reflections of order two in $\CH$. The mirrors of $I_0$ and
$I_2$ meet at $P$ at angle $\alpha$. The mirror of $I_1$ is asymptotic
to both. Choose a unit positive polar vector $N_j$ for the mirror of
$I_j$. The \emph{angular invariant}
\[
 \theta=\arg\bigl(\ip{N_0}{N_2}\ip{N_2}{N_1}\ip{N_1}{N_0}\bigr)
\]
is independent of the phases of the $N_j$. Complex conjugation changes
its sign, so we take $0\le\theta\le\pi$. For fixed $\theta$ the three
reflections are unique up to holomorphic conjugacy
(Lemma~\ref{lem:normal}). Sending $\varepsilon_j$ to $I_j$ defines a
representation $\rho_\theta$ of
\[
 \Delta_n=\langle\varepsilon_0,\varepsilon_1,\varepsilon_2\mid
 \varepsilon_0^2=\varepsilon_1^2=\varepsilon_2^2=
 (\varepsilon_2\varepsilon_0)^n=1\rangle
 \;\cong\;\Dih_n*(\Z/2),
\]
where $\Dih_n=\langle\varepsilon_0,\varepsilon_2\rangle$ is the dihedral
group of order $2n$. A \emph{discrete embedding} is a faithful
representation with discrete image. At $\theta=\pi$ we obtain the complexification
of the real reflection group of the triangle with angles $\pi/n,0,0$.
At $\theta=0$ the corresponding angles are $\pi-\pi/n,0,0$.

The two generators fixing $P$ generate the dihedral group
$F=\langle I_0,I_2\rangle$ of order $2n$. Write
\[
 J=I_1,\qquad R=I_2I_0,\qquad f_k=R^kI_0\quad(k\in\Z/n).
\]
On the tangent space at $P$, identified with $P^\perp\cong\C^2$, $R$
acts as a real rotation through $2\alpha$ with eigenvalues
$e^{\pm2i\alpha}$. The $f_k$ are the reflections in $F$. In particular,
$f_0=I_0$ and $f_1=I_2$.

Schwartz's conjecture \cite[Conj.~5.1]{S-ICM} singles out two words,
\[
 W_A=I_1I_2I_0I_2=Jf_2,\qquad W_B=I_0I_1I_2.
\]
It asserts that $\rho_\theta$ is a discrete embedding precisely when
neither word is elliptic, and that these parameters form a closed
interval. Necessity follows from the free product decomposition
(Lemma~\ref{lem:easy}). The problem is to prove sufficiency, including
the endpoint at which one word is parabolic. We shall often use
$g=RJ=I_2W_BI_2$ in place of $W_B$.

\begin{remark}\label{rem:schwartzletters}
In Schwartz's notation the words are $W_A=I_pI_rI_qI_r$ and
$W_B=I_pI_qI_r$, where $I_p$ is the reflection in the side opposite the
vertex with angle $\pi/p$. With $I_p=I_1$, $I_q=I_0$ and $I_r=I_2$, our
$W_A$ is Schwartz's $W_A$, and our $W_B$ is conjugate to the inverse of
his, which does not affect ellipticity. With the other choice $I_q=I_2$,
$I_r=I_0$, Schwartz's $W_A$ is $Jf_{n-1}$. It has the same type, by
\eqref{eq:mirror}, because $\sin(k\alpha)\sin((k-1)\alpha)$ is invariant
under $k\mapsto n+1-k$.
\end{remark}

\subsection{The main result}\label{ssec:main}
For $0<c\le1$ define
\begin{equation}\label{eq:cubicG}
\begin{split}
 G_c(x)={}&(c^8+15c^6+30c^4+7c^2+8)-2c(4c^6+37c^4+32c^2+20)\,x\\
 &+c^2(4c^2+5)(4c^2+17)\,x^2-64c^3x^3 .
\end{split}
\end{equation}
For $n\ge10$ let $\theta_B(n)$ be the unique angle in $(\alpha,\pi)$
for which $G_c(\cos\theta_B(n))=0$. This is the parameter at which
$W_B$ is parabolic (Proposition~\ref{prop:cubic} and
Theorem~\ref{thm:endpoint}). We write $\theta_B$ when $n$ is fixed.

\begin{theorem}\label{thm:main}
Let $n\ge3$ and $0\le\theta\le\pi$. The following conditions are equivalent.
\begin{enumerate}[label=\textup{(\roman*)},nosep]
\item $\rho_\theta$ is a discrete embedding.
\item Neither $W_A$ nor $W_B$ is elliptic.
\item $\theta\in[\alpha,\pi]$ if $3\le n\le9$, and
      $\theta\in[\theta_B,\pi]$ if $n\ge10$.
\end{enumerate}
At the left endpoint, $W_A$ is unipotent and $W_B$ is loxodromic for
$3\le n\le9$. For $n\ge10$, $W_A$ is loxodromic and $W_B$ is
screw-parabolic there.
\end{theorem}

The distinction between the two cases can be read from the trace.
As $\theta$ decreases from $\pi$, $W_A$ remains loxodromic until
$\theta=\alpha$, where it becomes unipotent. It is elliptic for
$\theta<\alpha$ (Proposition~\ref{prop:Jfk}). For $W_B$, Goldman's
discriminant is $256G_c(\cos\theta)$. At $\theta=\alpha$ it equals
\[
  256\sin^6\alpha\,(9\sin^2\alpha-1)
  \qquad\text{(Lemma~\ref{lem:discWB}).}
\]
For $3\le n\le9$ the sign is positive, and $W_B$ is loxodromic
throughout $[\alpha,\pi]$ (Proposition~\ref{prop:WB}). For $n\ge10$
the sign is negative. In this case $W_B$ is regular elliptic on
$[\alpha,\theta_B)$ and loxodromic on $(\theta_B,\pi]$
(Theorem~\ref{thm:endpoint}). In Schwartz's terminology, a family is of
type~A if $W_A$ becomes elliptic before $W_B$ as $\theta$ decreases from
$\pi$, and of type~B if $W_B$ becomes elliptic first. Thus the families
with $3\le n\le9$ are of type~A and those with $n\ge10$ are of type~B.

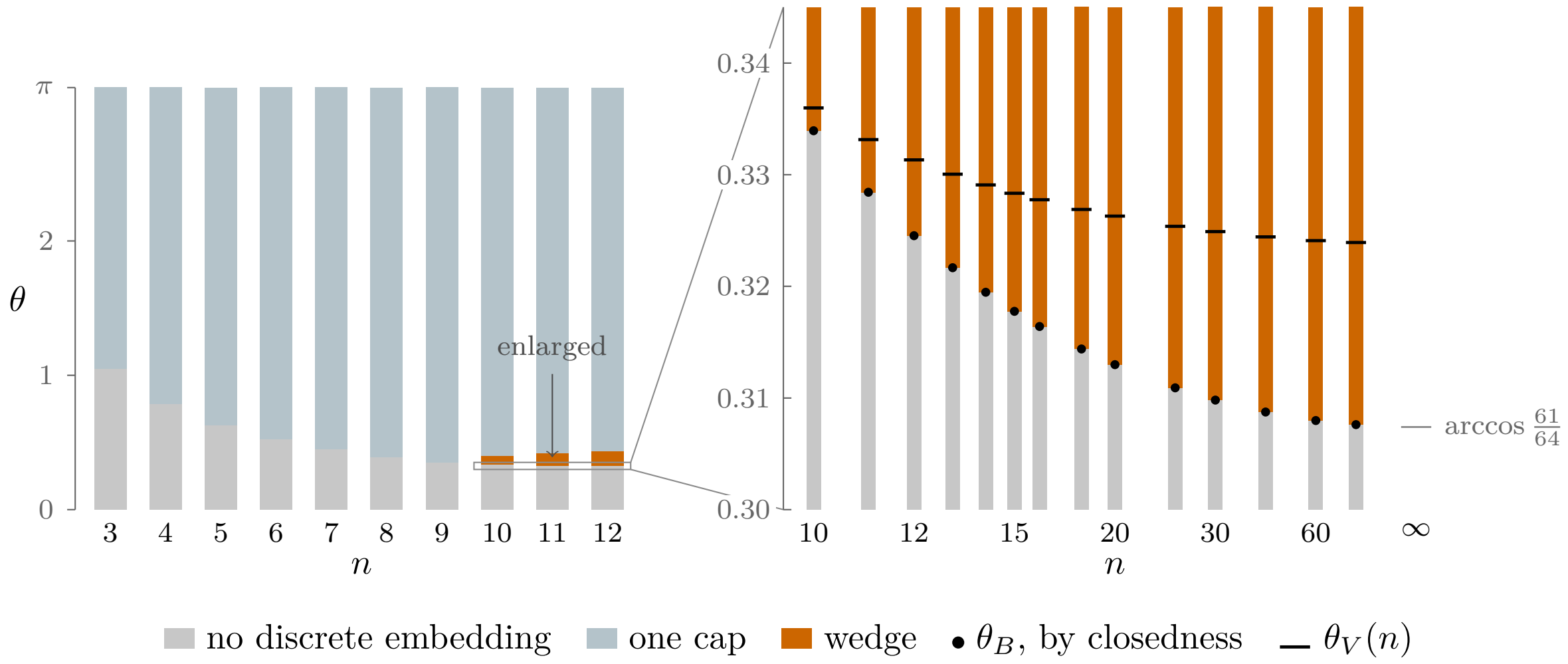
\begin{figure}[htbp]
\centering
\begin{tikzpicture}[font=\small,line cap=butt]
  \foreach \i/\n/\t in
  {0/3/1.0472,1/4/0.7854,2/5/0.6283,3/6/0.5236,4/7/0.4488,5/8/0.3927,%
  6/9/0.3491}{
    \fill[black!22] ({0.55*\i-0.16},0) rectangle ({0.55*\i+0.16},{\t*4.2/pi});
    \fill[capink!35] ({0.55*\i-0.16},{\t*4.2/pi}) rectangle
    ({0.55*\i+0.16},4.2);
    \node[below,font=\scriptsize] at ({0.55*\i},0) {$\n$};}
  \foreach \i/\n/\t/\w in
  {7/10/0.33394/0.40264,8/11/0.32843/0.42281,9/12/0.32454/0.43737}{
    \fill[black!22] ({0.55*\i-0.16},0) rectangle ({0.55*\i+0.16},{\t*4.2/pi});
    \fill[orange!80!black] ({0.55*\i-0.16},{\t*4.2/pi}) rectangle
    ({0.55*\i+0.16},{\w*4.2/pi});
    \fill[capink!35] ({0.55*\i-0.16},{\w*4.2/pi}) rectangle
    ({0.55*\i+0.16},4.2);
    \node[below,font=\scriptsize] at ({0.55*\i},0) {$\n$};}
  \draw[black!60] (-0.35,0) -- (-0.35,4.2);
  \foreach \t in {0,1,2}{\draw[black!60] (-0.35,{\t*4.2/pi}) --
  (-0.43,{\t*4.2/pi}) node[left,font=\scriptsize] {$\t$};}
  \draw[black!60] (-0.35,4.2) -- (-0.43,4.2) node[left,font=\scriptsize]
  {$\pi$};
  \node[left] at (-0.7,2.1) {$\theta$};
  \node[below] at (2.5,-0.35) {$n$};
  \draw[black!45,thin] (3.62,0.40) rectangle (5.18,0.47);
  \draw[black!45,thin] (5.18,0.47) -- (6.7,5.0);
  \draw[black!45,thin] (5.18,0.40) -- (6.7,0);
  \draw[black!70,->] (4.4,1.35) -- (4.4,0.52);
  \node[above,font=\scriptsize,black!70] at (4.4,1.35) {enlarged};
  \begin{scope}[xshift=7.0cm]
    \draw[black!60] (-0.3,0) -- (-0.3,5);
    \foreach \t in {0.30,0.31,0.32,0.33,0.34}{\draw[black!60]
    (-0.22,{(\t-0.3)*1000/9}) -- (-0.3,{(\t-0.3)*1000/9})
    node[left,font=\scriptsize,xshift=-2pt,fill=white,inner sep=1.5pt] {$\t$};}
    \foreach \n/\b/\v in
    {10/0.33394/0.33599,11/0.32843/0.33315,12/0.32454/0.33133,%
    13/0.32167/0.33004,
        14/0.31948/0.32908,15/0.31777/0.32834,16/0.31641/0.32776,%
      18/0.31439/0.32689,20/0.31299/0.32629,
        25/0.31091/0.32538,30/0.30981/0.32490,40/0.30874/0.32443,%
      60/0.30799/0.32410,100/0.30761/0.32393}{
      \pgfmathsetmacro\x{60*(0.1-1/\n)}
      \fill[black!22] ({\x-0.07},0) rectangle ({\x+0.07},{(\b-0.3)*1000/9});
      \fill[orange!80!black] ({\x-0.07},{(\b-0.3)*1000/9}) rectangle
      ({\x+0.07},5);
      \fill[black] ({\x},{(\b-0.3)*1000/9}) circle[radius=0.045];
      \draw[black,line width=0.9pt] ({\x-0.1},{(\v-0.3)*1000/9}) --
      ({\x+0.1},{(\v-0.3)*1000/9});}
    \foreach \n in {10,12,15,20,30,60}{\node[below,font=\scriptsize] at
    ({60*(0.1-1/\n)},0) {$\n$};}
    \node[below,font=\scriptsize] at (6,0) {$\infty$};
    \draw[black!60] (5.85,{(0.30740-0.3)*1000/9}) --
    (6.15,{(0.30740-0.3)*1000/9}) node[right,font=\scriptsize]
    {$\arccos\frac{61}{64}$};
    \node[below] at (3,-0.35) {$n$};
  \end{scope}
\end{tikzpicture}

\smallskip
{\small
\tikz\fill[black!22] (0,0) rectangle (0.3,0.2);~no discrete embedding\quad
\tikz\fill[capink!35] (0,0) rectangle (0.3,0.2);~one cap\quad
\tikz\fill[orange!80!black] (0,0) rectangle (0.3,0.2);~wedge\quad
\tikz\fill[black] (0.15,0.1) circle[radius=0.06];~$\theta_B$, by
closedness\quad
\tikz\draw[line width=0.9pt] (0,0.1) -- (0.3,0.1);~$\theta_V(n)$}
\caption{The interval of discrete embeddings for each order $n$.
The left panel shows $0\le\theta\le\pi$. The right panel enlarges
$0.30\le\theta\le0.345$ for $n\ge10$, with horizontal spacing proportional
to the change in $1/n$. In grey at least one word is elliptic. In blue
we use one cap (Corollary~\ref{prop:bound}). In orange we use the wedge
criterion (Theorem~\ref{thm:wedgecrit}), up to
$\theta=\arccos\frac7{8c}$, which lies above the right panel. The dots mark
the endpoints obtained by closedness. The short bars give numerical
estimates of the limit $\theta_V(n)$ of the one-cap argument
\cite[\S2.5]{Note}.}
\label{fig:map}
\end{figure}

If we take $\theta$ modulo $2\pi$, complex conjugation extends the two
intervals in (iii) to $[\alpha,2\pi-\alpha]$ and
$[\theta_B,2\pi-\theta_B]$, respectively. As $n\to\infty$,
$\cos\theta_B(n)\to61/64$ (Proposition~\ref{prop:limit}), the critical
value for ideal triangle groups~\cite{GP}. Figure~\ref{fig:map} shows
where each step of the proof applies.

\subsection{Proof of sufficiency}\label{ssec:strategy}
The classification of the two words and Lemma~\ref{lem:easy} give
the first two implications in Theorem~\ref{thm:main}. To prove
\textup{(iii)}$\Rightarrow$\textup{(i)} we apply the ping-pong lemma
to the two factors of $\Delta_n$ (Lemma~\ref{lem:pingpong}).
For $n\ge10$ we obtain the endpoint $\theta_B$ by taking a limit
(Theorem~\ref{thm:closed}).

\medskip \emph{One bisector.} Let
\[
 D=\{z\in\CH:\ d(z,JP)<d(z,P)\}
\]
be the open half-space bounded by the bisector of $P$ and $JP$ on
the side of $JP$. We call $D$ the \emph{cap}. Since $J$ exchanges the two
sides, it suffices to show that $D\cap fD=\varnothing$ for every
$1\ne f\in F$ (Corollary~\ref{lem:ping}).

For a reflection $f$ this is equivalent to the mirrors of $f$ and $J$
being disjoint in $\CH$. All the reflections satisfy this condition
precisely when $\theta\ge\alpha$ (Corollary~\ref{cor:refl}).
For a rotation, symmetry and convexity reduce the question to separating
a filled ellipse from a unit disc in the plane. A separating line for
$R$ gives one for each nontrivial power of $R$
(Corollary~\ref{cor:manyrot}).

At $\theta=\alpha$ the cap has a particularly simple slice. In an
$R$-invariant complex geodesic through $P$ it subtends a half-angle
$\arcsin(1/3)$ at $P$, whereas $R$ rotates the slice through $2\alpha$
\cite[Figure~1]{Note}. The full caps $D$ and $RD$ are disjoint
exactly when $3\sin\alpha\ge1$ \cite[Proposition~2.2]{Note}.
This is the same inequality that determines the type of the family.
For $n\le9$ one choice of separating line works throughout
$[\alpha,\pi]$. For $n\ge10$ the same choice works on
$[\arccos\frac7{8c},\pi]$ (Corollary~\ref{prop:bound}).

\medskip \emph{Why the cap fails near $\theta_B$.}
Since $gP=RJP$ and $g^{-1}P=JP$, the caps $RD$ and $D$ consist of
points closer to $gP$ and $g^{-1}P$, respectively, than to $P$.
At $\theta_B$ the screw-parabolic motion of $g$ makes the caps overlap,
and $D\cap RD\ne\varnothing$ for all $\theta$ in a neighbourhood of
$\theta_B$~\cite[Proposition~2.5]{Note}. At $\theta_B$ itself the
same holds for a side of any bisector whose sides are exchanged by
$J$~\cite[Theorem~2.11]{Note}. We do not know whether, for $\theta$
slightly larger than $\theta_B$, some other bisector of this kind
gives a ping-pong domain.
Let $\theta_V(n)$ be the infimum of all
$\theta'\ge\alpha$ such that $D\cap RD=\varnothing$ for every
$\theta\in[\theta',\pi]$. For $n\ge10$, we have
$\theta_V(n)\le\arcsin\frac13$ \cite[Corollary~2.7]{Note}. For instance,
when $n=10$, we have $\theta_B(10)\approx0.3339$ and
$\theta_V(10)\approx0.3360$, both less than
$\arcsin\frac13\approx0.3398$ \cite[Table~1]{Note}. We do not use this
improvement, because the wedge works on the whole interval
$(\theta_B,\arccos\frac7{8c}]$.

\medskip \emph{Two bisectors.} For $\theta>\theta_B$, $g$ is loxodromic.
Its two fixed points determine a complex geodesic $C_g$. Let $\Sigma$
be the bisector through $P$ with complex spine $C_g$ and real spine
perpendicular to the axis of $g$. Write $\Sigma^+$ for the side whose
closure contains the attracting fixed point and $\Sigma^-$ for the
other side. The wedge
\[
  \mathcal W=\Sigma^-\cap R^{-1}\Sigma^+
\]
is disjoint from its two neighbours. Indeed,
$R\mathcal W\subset\Sigma^+$ and
$R^{-1}\mathcal W\subset R^{-1}\Sigma^-$.
The difficulty is to control the other rotations and the reflections.

Let $\Phi$ be the Hermitian form defining $\Sigma$, positive on
$\Sigma^+$, and put $\mathcal H=g\{\Phi\ge0\}$. This is the closed
half-space bounded by $g\Sigma$ on the side away from $P$. We write
$R_\varphi$ for rotation through $\varphi$ in the one-parameter group
with $R_{2\alpha}=R$.

By Lemma~\ref{lem:trig}, for each $v$ the function
$\varphi\mapsto\Phi(R_\varphi v)$ is a trigonometric polynomial
\[
 \Phi(R_\varphi v)=(A_1\cos\varphi+A_1'\sin\varphi)
 +(A_2\cos2\varphi+A_2'\sin2\varphi)
\]
with real coefficients depending on $v$ and no constant term. We call
the first bracket, which has frequency $1$ in $\varphi$, the
\emph{first harmonic}, and the second bracket, which has frequency $2$,
the \emph{second harmonic}. The \emph{amplitude} of the $j$-th harmonic is
$\sqrt{A_j^2+A_j'^2}$. Condition (W3) below compares the two amplitudes,
and we call it the \emph{harmonic condition}.

\medskip \textbf{Wedge criterion} (Theorem~\ref{thm:wedgecrit}).
\emph{Let $n\ge10$ and $\theta_B<\theta\le\pi$. Suppose the following conditions hold.}
\begin{enumerate}[label=\textup{(W\arabic*)},leftmargin=3.5em,nosep]
\item \emph{The mirror of $J$ lies in $\Sigma^-$.}
\item \emph{The half-space $\mathcal H$ lies in the cone
$\Vc_+=\{\lvert z_+\rvert>\kappa_D\lvert z_-\rvert\}$ of
Section~\ref{ssec:cone}.}
\item \emph{The half-space $\mathcal H$ lies in the region $\mathcal M$
where the amplitude of the first harmonic of
$\varphi\mapsto\Phi(R_\varphi v)$ exceeds twice that of the second.}
\end{enumerate}
\emph{Then $\rho_\theta$ is a discrete embedding.}
\smallskip

For (W1) we project the two fixed points of $g$ onto the mirror of $J$.
The condition says that the distance between the projections is at
most the translation length of $g$ (Proposition~\ref{prop:W1meaning}).
An exact formula for this distance gives a strict inequality
(Theorem~\ref{thm:W1}). For (W2) we use the fact that every reflection
in $F$ interchanges the two cones. Projection onto $C_g$ decomposes
$\mathcal H$ into complex slices, and the inclusion follows from a
Cauchy--Schwarz estimate on each slice (Section~\ref{sec:cone2}).

The function $\varphi\mapsto\Phi(R_\varphi v)$ has only two harmonics.
Under (W3) it changes sign exactly twice in a period for each $v$
representing a point of $\mathcal H$. On such
an orbit the open wedge and its distinct translates are disjoint
(Corollary~\ref{cor:funddom}). For points of the cap outside
$\mathcal M$ we use the separation of $\overline D$ from
$R^k\overline D$ for $2\le k\le n-2$ (Proposition~\ref{prop:second}).

To prove (W3) we fix a slice and the value of a positive definite
Hermitian form on it. The corresponding points lie on a circle, and on this
circle a square can be completed in $|\xi_1|^2$
(Lemma~\ref{lem:circle}). The coefficients are ratios of coordinates of the
polar vector of $C_g$, which has a simple form in the eigenbasis of $R$
(Lemma~\ref{lem:polar}). They have short closed forms. After a factor of order $\sin^2(\pi/n)$
cancels, an elementary inequality in two variables remains
(Section~\ref{sec:harmonic}). The argument is the same for all $n\ge10$.

\subsection{The critical parameter for \texorpdfstring{$n\le9$}{n<=9}}
At the critical parameter $\theta=\alpha$, Ma, Xie and Xu~\cite{MXX}
studied the parabolic products of $J$ with the reflections in $F$.
These include $JI_0$, $JI_2$ and $W_A$. They observed that there are
at least $n$ conjugacy classes of parabolic elements and conjectured that
the manifold at infinity of the even subgroup is the complement of the
$n$-component chain link~\cite[Conj.~6.2]{MXX}. The link conjecture was
proved for $n=3$ in~\cite{MX}, for $n=4$ in~\cite{MXX} and for all
$3\le n\le9$ by Quijas-Aceves~\cite[Thm.~3]{QA}. For $n=4$ the group lies
in the Gauss--Picard modular group~\cite{Thompson,MXX}.

That $\rho_\alpha$ is a discrete embedding for $3\le n\le9$ and that the group
has $n$ cusps is known from \cite[Thms.~3, 4 and~7]{QA}. Our construction also
shows where the cusps lie: they are the points at which the closed cap touches
its translates. Here $\overline X$ denotes closure in
$\CH\cup\partial\CH$ (Definition~\ref{def:closures}).

\begin{prop}\label{thm:critical}
Let $3\le n\le9$, $\theta=\pi/n$ and
$\Gamma=\rho_\theta(\Delta_n)$. For each $k=0,\ldots,n-1$,
let $\fp_k\in\partial\CH$ be the unique fixed point of the
unipotent element $Jf_k$ (Proposition~\ref{prop:Jfk}).
\begin{enumerate}[label=\textup{(\roman*)},leftmargin=*]
\item If $f\in F$ is a nontrivial rotation, then
\[
\overline D\cap f\overline D=\varnothing.
\]
For each $k=0,\ldots,n-1$, we have
\[
\overline D\cap f_k\overline D=\{\fp_k\}.
\]

\item The points $\fp_0,\ldots,\fp_{n-1}$ belong to $n$
distinct $\Gamma$-orbits. Consequently, if $k\ne l$, then
$Jf_k$ is not conjugate in $\Gamma$ to either $Jf_l$ or
$(Jf_l)^{-1}$.
\end{enumerate}
\end{prop}

Part~(i) follows directly from Lemma~\ref{lem:refl} and
Corollary~\ref{cor:manyrot}. For part~(ii) we give a direct proof from
Theorem~\ref{thm:main} and the algebra of~$\Delta_n$; it uses the
normal form in $\Delta_n$ and Lemma~\ref{lem:nilpotent}.
The proposition does not determine the topology of the manifold at infinity, for
which we refer to~\cite{QA}.
The two ideal vertices are $\fp_0$ and $\fp_1$, and $W_A$ fixes
$\fp_2$.

\subsection{The limit \texorpdfstring{$n\to\infty$}{n to infinity}}

Goldman and Parker \cite{GP} studied the discreteness of complex
hyperbolic ideal triangle groups and formulated a conjecture
subsequently proved by Schwartz \cite{S-Ann,S-GT}.
We recover Schwartz's theorem by letting $n\to\infty$ in
Theorem~\ref{thm:main}.

Let
\[
\Delta_\infty=\langle\varepsilon_0,\varepsilon_1,\varepsilon_2
\mid \varepsilon_0^2=\varepsilon_1^2=\varepsilon_2^2=1\rangle.
\]
For $\theta\in(0,\pi]$, let $\rho^\infty_\theta$ be the
representation sending $\varepsilon_j$ to a complex reflection
$I_j$ of order two, where the three mirrors are pairwise
asymptotic and have angular invariant $\theta$.
The value $\theta=0$ is excluded because the Gram matrix
$\Gr(1,0)$ of the polar vectors (compare Lemma~\ref{lem:gram}) has rank one,
and the three mirrors share an ideal point fixed by the group.

\begin{corollary}[Goldman--Parker conjecture]\label{cor:GP}
For $\theta\in(0,\pi]$ the following are equivalent:
\textup{(i)} $\rho^\infty_\theta$ is a discrete embedding;
\textup{(ii)} $I_0I_1I_2$ is not elliptic;
\textup{(iii)} $\cos\theta\le61/64$, that is, $\cot^2(\theta/2)\le125/3$.
\end{corollary}

Goldman and Parker parametrise these groups instead by Cartan's angular
invariant $\mathbb A$ of the three ideal vertices, see~\cite{GP}. A direct
computation with the Gram matrix of Lemma~\ref{lem:gram} gives
$|\mathbb A|=(\pi-\theta)/2$, so $|\tan\mathbb A|=\cot(\theta/2)$, and
condition~(iii) is their condition $|\tan\mathbb A|\le\sqrt{125/3}$.
The proof is in Section~\ref{sec:GP}. It uses Theorem~\ref{thm:main}
only for large $n$.

\subsection{Previous work}
\emph{Schwartz's conjecture.}
Goldman and Parker began the study of complex hyperbolic deformations of
triangle groups with the ideal triangle groups \cite{GP}, and Schwartz proved
their conjecture \cite{S-Ann,S-GT}. He formulated the general conjecture
in~\cite{S-ICM}. It has been proved for the $(3,3,n)$ groups by Parker, Wang
and Xie~\cite{PWX}. For the $(3,n,\infty)$ groups, the case $n=3$ was treated
by Parker and Will~\cite{PW}, the case $n=4$ by Han~\cite{Han}, and the cases
$n\ge5$ by Xu, Wang and Xie~\cite{XWX}. The $(4,4,\infty)$ groups were
studied by Wyss-Gallifent~\cite{WG}, and Jiang, Wang and Xie proved the
conjecture for them~\cite{JWX}. Apart from the ideal triangle groups, all
these families are of type~A.

\smallskip
\emph{The $(n,\infty,\infty)$ groups.}
For every $n$, Afonso showed that the restriction of $\rho_\theta$ to a
subgroup of index $2n$ is a discrete embedding in some neighbourhood, not made
explicit, of the $\R$-Fuchsian representation
$\theta=\pi$~\cite[Thm.~3.8]{Af}, and for $n=4$ he determined the whole
interval of discrete embeddings~\cite[Thm.~3.13]{Af}. For all sufficiently
large $n$, Schwartz's horotube surgery theorem~\cite[Thm.~1.10]{S-Dehn} shows
that $\rho_\theta$ is a discrete embedding whenever $W_B$ is loxodromic, that
is, on the whole interval $(\theta_B(n),\pi]$; closedness then gives the
endpoint. The theorem is not effective: it gives no value of $n$ from which it
applies, so it does not decide the question for any particular order, and it
does not concern the type~A orders $n\le9$.

Several results concern only the critical parameter $\theta=\alpha$ for
$n\le9$. Discreteness was known there for $n=3$ from the spherical CR
uniformisation of~\cite{MX}, for $n=4$ from the inclusion in the Gauss--Picard
modular group~\cite{Thompson,MXX}, and for $n=3,4,6$ from Thompson's
arithmeticity criterion~\cite[Thm.~2.5.1, Cor.~2.5.2]{Thompson}.
Quijas-Aceves proved for all $3\le n\le9$ that $\rho_\alpha$ is a discrete
embedding~\cite[Thms.~3 and~7]{QA}, using a Dirichlet domain centred at $P$,
and identified the manifold at infinity of the even subgroup.

Xu and Zhang use Ford domains centred at the common fixed point of $I_1$ and
$I_2$. In~\cite[version~2, Cor.~C and Thm.~5.3]{XZ} they gave a sufficient condition for
a discrete embedding that can be tested at each parameter, namely that,
among finitely many specified pairs of isometric spheres, one pair is tangent at
an ideal point and all the others are disjoint; the first version of
that paper deduces the conjecture for $n=3,4,5$~\cite[version~1, Cor.~A]{XZ}.
In~\cite{XZ2}, which appeared one week after the first version of the present
paper, they determine when this happens. The Ford domain has the same cellular
structure as at $\theta=\pi$ if and only if $W_A$ is loxodromic and the
isometric spheres of $I_1I_2I_0$, a conjugate of $W_B$, and of its inverse are
disjoint~\cite[Thm.~E]{XZ2}, and then $\rho_\theta$ is a discrete embedding.
One step of the proof is computer-assisted~\cite[Rem.~1.3]{XZ2}. They deduce
the conjecture for $3\le n\le8$~\cite[Cor.~F]{XZ2}. For $n\ge9$ the condition
on the two spheres is more restrictive. For $n\ge10$ it fails at
$\theta_B(n)$, because the fixed point of a parabolic element lies on its
isometric sphere and on that of its inverse. By~\cite[Table~1]{XZ2} it holds
only for $\theta>0.3504\ldots$ if $n=9$, where $\alpha=0.3490\ldots$, and only
for $\theta>0.3449\ldots$ if $n=10$, where $\theta_B=0.3339\ldots$.

\smallskip
\emph{What is new.}
For $3\le n\le9$ we use a single half-space and one separating line for all
$\theta\in[\alpha,\pi]$. The proof is short, needs no computer assistance and
does not use the results above. To our knowledge, it is the first proof of the
conjecture for $n=9$. For $n\ge10$, Theorem~\ref{thm:main} is, to our
knowledge, the first result that determines the interval of discrete
embeddings for any explicitly given order; for large $n$ it agrees with the
conclusion of the horotube surgery theorem, which it makes effective. These orders are of type~B. Apart from the
ideal case and Schwartz's theorem for small angles, we know of no earlier
proof of the conjecture for a family of type~B.

\smallskip
\emph{Relation to the ideal case.}
Schwartz's first proof of the Goldman--Parker conjecture \cite{S-Ann} used a
rigorous computation. In \cite{Comp} we gave a short computer-free proof by a
wall-and-strip construction. Section~\ref{part:wedge} adapts it to a finite
vertex; no result of~\cite{Comp} is used in the proofs. The adaptation is not
routine. At an ideal vertex the powers of the parabolic element $I_0I_1$ move
the wall monotonically to one side~\cite[Lemma~5.11(b)]{Comp}, whereas at a
vertex with angle $\pi/n$ the rotations $R^k$, $2\le k\le n-2$, have no such
ordering. We control them by the harmonic condition (W3), which has no
counterpart in~\cite{Comp} and accounts for most of the estimates in
Section~\ref{part:estimates}.

\smallskip
\emph{Types and non-discreteness.}
The order in which the two words become elliptic is studied
in~\cite{WG,Gro,Wang,LP}. For finite orders Grossi \cite{Gro} proves type~A
when the least order is at most~$9$ and type~B when it is at least~$14$. Liao
and Parker's criterion \cite[Thm.~1.4]{LP} allows infinite orders and gives
the division at $n=10$ for our family. Sun~\cite{Sun} gives non-discreteness
conditions for the $(n,\infty,\infty)$ case on the interval where $W_B$ is
elliptic. For the
groups in which the mirrors of $I_1$ and $I_2I_0I_2$ are asymptotic or meet at
an angle $\pi/m$ with $3\le m<\infty$, so that $W_A$ is parabolic or elliptic of
order $m$, Liao and Parker show that, apart from an explicit list of exceptions,
the group is not discrete if $W_B$ is elliptic~\cite[Thm.~1.1]{LP2}. They order
the angles of the triangle and of the mirrors in $W_A$ by size; for finite $m$ our
groups satisfy this condition after $I_0$ is replaced by $I_2I_0I_2$, which does not
affect the ellipticity of $W_B$. In our family this concerns only the
parameters $\theta\le\alpha$. For trace formulas
see~\cite{Pra}.

\subsection{Organisation of the proof}\label{ssec:organisation}
Section~\ref{part:onecap} determines the types of the two words and proves
Theorem~\ref{thm:main} for $3\le n\le9$ and Proposition~\ref{thm:critical}.
It also proves the one-cap result for $n\ge10$. Section~\ref{part:wedge}
constructs the wedge and proves (W1). Section~\ref{part:estimates} proves (W2)
and (W3).
Section~\ref{part:complete} finishes the proof and takes the limit
$n\to\infty$. Appendix~\ref{sec:closed} supplies the limit arguments
both at $\theta_B$ and as $n\to\infty$.
Table~\ref{tab:roadmap} gives the argument for each parameter range.

\begin{table}[htbp]
\centering\small
\renewcommand{\arraystretch}{1.15}
\begin{tabular}{@{}lll@{}}
\toprule
Order & Parameter & Decisive step\\
\midrule
All $n$ & $0\le\theta<\alpha$ & $W_A$ elliptic (Proposition~\ref{prop:Jfk})\\
$3\le n\le9$ & $\alpha\le\theta\le\pi$ & One cap (Corollary~\ref{prop:bound}(a))\\
\midrule
$n\ge10$ & $\alpha\le\theta<\theta_B$ &
$W_B$ regular elliptic (Theorem~\ref{thm:endpoint})\\
 & $\theta=\theta_B$ & Closedness (Theorem~\ref{thm:closed})\\
 & $\theta_B<\theta\le\arccos\frac7{8c}$ & Wedge (Theorem~\ref{thm:free})\\
 & $\arccos\frac7{8c}\le\theta\le\pi$ & One cap (Corollary~\ref{prop:bound}(b))\\
\bottomrule
\end{tabular}
\medskip
\caption{Proof of Theorem~\ref{thm:main}. Ellipticity excludes a
discrete embedding by Lemma~\ref{lem:easy}. Both constructions apply
at $\theta=\arccos\frac7{8c}$ for $n\ge10$.}
\label{tab:roadmap}
\end{table}

For $3\le n\le9$ the only results needed from
Section~\ref{sec:rot} are the planar test, the separating line of
Lemma~\ref{lem:bound} and Corollary~\ref{prop:bound}(a).
Proposition~\ref{thm:critical} also uses Lemma~\ref{lem:nilpotent}. The proof
of Corollary~\ref{cor:GP} uses Theorem~\ref{thm:main} only for large $n$.

\medskip
\emph{Verification of the calculations.}
The proof uses no computer search and no computer-generated
certificate. Every constant is stated in the text, and the numerical
comparisons are between fractions or short decimals and can be checked
with a pocket calculator. We have also checked the main polynomial
identities derived in the paper by symbolic computation, and the
numerical comparisons of Section~\ref{part:estimates} in exact rational
arithmetic, in the program \texttt{identities.py} in~\cite{Code}. The header
of the program lists the identities and comparisons it checks.

The supplement~\cite{Note} discusses the limitations of the
single-bisector construction, including the slice of the caps at the
critical parameter $\theta=\pi/n$, and the obstruction at $\theta_B(n)$.

\medskip
\emph{Notation.} Table~\ref{tab:notation} lists the notation used
across Sections~\ref{part:onecap}--\ref{part:complete}. We introduce the parameters for the estimates
only in Section~\ref{part:estimates} (Table~\ref{tab:symbols3}).
\begin{table}[htbp]
\centering\small
\renewcommand{\arraystretch}{1.12}
\begin{tabular}{@{}lp{70mm}l@{}}
\toprule
Symbol & Meaning & Defined in\\
\midrule
$\alpha,c,s,S$ & $\pi/n$, $\cos\alpha$, $\sin\alpha$, $s^2$ &
\S\ref{ssec:groups}\\
$J,R,F,f_k,g$ & $I_1$, $I_2I_0$, $\langle I_0,I_2\rangle$, $R^kI_0$, $RJ$ &
\S\ref{ssec:groups}\\
$\theta_B$ & parabolic parameter of $W_B$ for fixed $n\ge10$ & \S\ref{ssec:main}\\
$\B$ & unit ball model of $\CH$ & \S\ref{ssec:conventions}\\
$P,\widehat P,\mathbf H$ & the finite vertex, its lift $(0,0,1)$, and
the matrix $\operatorname{diag}(1,1,-1)$ of the form &
\S\ref{ssec:conventions}, \S\ref{ssec:normal}\\
$N,M_k$ & unit polar vectors of $J$ and of $f_k$ & Lemma~\ref{lem:normal},
\S\ref{ssec:fk}\\
$r,\delta$ & third entry of $N$, $1-c\cos\theta$ &
Lemma~\ref{lem:normal}, \S\ref{ssec:normal}\\
$a,b,\omega$ & cap parameters in terms of the mirror distance &
\S\ref{ssec:normal}\\
$u,D$ & the unit direction of $JP$ and the cap &
\S\ref{ssec:normal}, Def.~\ref{def:cap}\\
$\overline X$, $\cl X$ & closures in $\overline\B$ and in $\B$ &
Def.~\ref{def:closures}\\
$\nu_\pm,z_\pm,p,q$ & eigenvectors of $R$, coordinates, weights of $u$ &
\S\ref{ssec:eigenbasis}\\
$\tau$, $\operatorname{Disc}$ & the trace $\tr W_B$, Goldman's discriminant &
\S\ref{ssec:traces}\\
$\kappa_D,\Vc_\pm$ & the cone constant and the cones &
\S\ref{ssec:cone}\\
$\sigma,\iota$ & antiunitary symmetries & Lemma~\ref{lem:sigma}\\
$e_\pm,\Phi,\Phi^+,\Sigma,\Sigma^\pm$ & null eigenvectors of $g$, wall forms,
wall and its sides & \S\ref{sec:wall}\\
$\mathcal W,\mathcal O$ & open wedge and the open region outside it &
\S\ref{ssec:regions}\\
$\mathcal C,\mathcal U,\mathcal H$ & $J\mathcal O$, the ping-pong domain,
and the half-space $g\{\Phi\ge0\}$ & \S\ref{ssec:regions}\\
$\lambda,\ell$ & eigenvalue of $g$ of modulus $e^\ell>1$ &
\S\ref{sec:wall}\\
$L,\psi,\eta,t,y,Z$ & $\lambda=Le^{i\psi}$, $L+L^{-1}$, $-\cos\psi$,
$\sin\psi$, $2\delta-S$ & \S\ref{sec:W1}\\
$R_\varphi,\kappa_L,\xi_1,\xi_2,\mathcal M$ & rotations about $P$,
$L-L^{-1}$, the harmonics of $\Phi$, the region
$\lvert\xi_1\rvert>2\lvert\xi_2\rvert$ & \S\ref{sec:rot2}\\
(P1)--(P3) & conditions of the ping-pong lemma & Lemma~\ref{lem:pingpong}\\
(W1)--(W3), (WR) & mirror, cone, harmonic and rotation conditions &
Thm~\ref{thm:wedgecrit}, Prop.~\ref{thm:wedge}\\
\bottomrule
\end{tabular}
\caption{Global notation.}\label{tab:notation}
\end{table}

\newpage
\section{The cap and the interval of discreteness}\label{part:onecap}

\subsection{The bisector at the finite vertex}\label{sec:vertex}

\subsubsection{Conventions}\label{ssec:conventions}
On $\C^3$ we use the Hermitian form
$\ip xy=x_1\bar y_1+x_2\bar y_2-x_3\bar y_3$, with matrix
$\mathbf H=\operatorname{diag}(1,1,-1)$, and on $\C^2$ the positive form
$\hp zv=z_1\bar v_1+z_2\bar v_2$ with norm $\|z\|$. The point $z$ of the
unit ball $\B=\{z\in\C^2:\|z\|<1\}$ represents the negative line spanned
by $(z,1)$, and the unit sphere represents $\partial\CH$. We identify a
subset of $\B$ with a set of negative lines. The sign of a Hermitian
form at a point of $\B$ is independent of the lift. For negative vectors $X,Y$ the distance
satisfies
\[
 \cosh^2\frac{d(X,Y)}2=\frac{|\ip XY|^2}{\ip XX\ip YY};
\]
with this normalisation a loxodromic element with an eigenvalue of
modulus $e^{\ell}>1$ moves the points of its axis by $2\ell$. For a unit
positive vector $N$, the distance from $X$ to the complex line $N^\perp$
satisfies
\[
 \sinh^2\frac{d(X,N^\perp)}2=\frac{|\ip XN|^2}{-\ip XX} .
\]

A unit positive vector $N$ defines the complex reflection
$I_N(x)=-x+2\ip xN N$, whose mirror is the complex line $N^\perp$. We
always use this lift, which lies in $\mathrm{SU}(2,1)$. Products such as
$R$ and $g$ are products of these matrices, and \emph{trace} refers to
these lifts. Two distinct mirrors with unit polar vectors $M,N$ meet at
an angle~$\phi$ with $\cos\phi=|\ip MN|$ if $|\ip MN|<1$, are asymptotic
if $|\ip MN|=1$, and are ultraparallel if $|\ip MN|>1$~\cite[Ch.~3]{G}.
The product $I_MI_N$ is accordingly elliptic, parabolic or loxodromic.
A parabolic element that is not unipotent is called
\emph{screw-parabolic}. Goldman \cite{G} calls it ellipto-parabolic.

A \emph{side} of a bisector is an open component of its complement in
$\CH$. We take the exponent $k$ of $R^k$ modulo $n$. We call $R$ and
$R^{-1}$ \emph{adjacent} rotations and the $R^k$ with $2\le k\le n-2$
\emph{nonadjacent} rotations.

\begin{definition}[closures]\label{def:closures}
For $X\subset\B$ we write $\overline X$ for the closure of $X$ in the
closed ball $\overline{\B}=\CH\cup\partial\CH$, and $\cl X=\overline
X\cap\B$ for its closure in $\CH$. For open $X,Y\subset\B$ the implications
\[
 \overline X\cap\overline Y=\varnothing
 \quad\Longrightarrow\quad \cl X\cap\cl Y=\varnothing
 \quad\Longrightarrow\quad X\cap Y=\varnothing
\]
distinguish contact at infinity from contact inside the ball.
Since $X$ is open, $X\cap Y=\varnothing$ is equivalent to
$X\cap\cl Y=\varnothing$.
\end{definition}

\subsubsection{Normal form}\label{ssec:normal}
We place $P$ at the origin and choose real polar vectors for the two
mirrors through $P$. We then use the angular invariant to determine the third mirror.

\begin{lemma}\label{lem:normal}
Let $n\ge3$ and $0\le\theta\le\pi$. Put
$r=|e^{-i\theta}-c|/s>0$. In the coordinates
\begin{equation}\label{eq:normal}
 \widehat P=(0,0,1),\qquad N_0=(1,0,0),\qquad N_2=(c,s,0),\qquad
 N=N_1=\left(1,\frac{e^{-i\theta}-c}{s},r\right)
\end{equation}
the polar vectors $N_0,N_2,N$ are unit positive vectors and
\[
 \ip{N_0}{N_2}=c,\quad \ip{N_0}{N}=1,\quad
 \ip{N_2}{N}=e^{i\theta},\quad \widehat P\perp N_0,N_2.
\]
The reflections $I_j=I_{N_j}$ therefore have finite vertex
$P=[\widehat P]$ and angular invariant $\theta$. Every triple in
Section~\ref{ssec:groups} with this invariant is holomorphically
conjugate to this one. Moreover,
\begin{equation}\label{eq:radius}
 r^2=\frac{1+c^2-2c\cos\theta}{s^2},\qquad
 r^2-1=\frac{2c(c-\cos\theta)}{s^2},\qquad
 1+r^2=\frac{2(1-c\cos\theta)}{s^2},
\end{equation}
and in particular $r\ge1$ if and only if $\theta\ge\alpha$.
\end{lemma}

\begin{proof}
Since $c<1$, we have $e^{-i\theta}\ne c$, so $r>0$. Direct substitution gives the three
inner products, and $\ip NN=1+r^2-r^2=1$. Conversely, given a
triple as in Section~\ref{ssec:groups}, move $P$ to $[\widehat P]$. The mirrors of $I_0$
and $I_2$ contain $P$, so $N_0,N_2$ lie in $P^\perp=\C^2\times\{0\}$. The
stabiliser of $P$ acts on $P^\perp$ as $\mathrm U(2)$, so we may take
$N_0=(1,0,0)$. Since $|\ip{N_0}{N_2}|=c$, the vector $N_2$ has
coordinates of moduli $c$ and $s$; rescaling $N_2$ by a unit scalar and
applying $\operatorname{diag}(1,e^{i\phi},1)$ gives $N_2=(c,s,0)$. Write
$N=(x,y,w)$. Asymptoticity of the mirrors of $I_0$ and $I_1$ gives
$|x|=1$, and after multiplying $N$ by a unit scalar, $x=1$. Then
$\ip{N_0}{N_2}\ip{N_2}{N}\ip{N}{N_0}=c\,(c+s\bar y)$. Asymptoticity of
the mirrors of $I_1$ and $I_2$ gives $|c+s\bar y|=1$, and the definition
of $\theta$ gives $c+s\bar y=e^{i\theta}$, so
$y=(e^{-i\theta}-c)/s$. Finally $\ip NN=1$
gives $|w|=|y|=r$, and the isometry $\operatorname{diag}(1,1,e^{i\phi})$,
which fixes $P$, $N_0$ and $N_2$, makes $w=r\ge0$. The formulas
\eqref{eq:radius} follow from $|e^{-i\theta}-c|^2=1+c^2-2c\cos\theta$ and
$c^2+s^2=1$.
\end{proof}

To describe the bisector of $P$ and $JP$, put
\[
 \delta=1-c\cos\theta,\qquad
 a=1+2r^2,\quad b=2r\sqrt{1+r^2},\quad
 \omega=\frac{r}{\sqrt{1+r^2}}.
\]
Equation~\eqref{eq:radius} gives
\begin{equation}\label{eq:dict}
\begin{gathered}
r^2=\frac{2\delta}{S}-1,\qquad a=\frac{4\delta}{S}-1,\qquad
\omega=\frac{a-1}{b}=\sqrt{1-\frac{S}{2\delta}},\qquad a^2-b^2=1,\\
c-\cos\theta=\frac{\delta-S}{c},\qquad c^2\sin^2\theta=2\delta-\delta^2-S,\\
\theta\ge\alpha\iff r\ge1\iff\delta\ge S\iff\omega^2\ge\tfrac12\iff a\ge3 .
\end{gathered}
\end{equation}
Each of $r,a,b,\omega$ is determined by the distance $d_J$ from $P$
to the mirror $\mathcal L_J=N^\perp$. Indeed, $d(P,JP)=2d_J$,
$\ip{\widehat P}N=-r$ and $|\ip{\widehat P}{J\widehat P}|=a$
(see Lemma~\ref{lem:cap}). The distance formulas give
\[
 r=\sinh\frac{d_J}{2},\qquad a=\cosh d_J,\qquad b=\sinh d_J,\qquad
 \omega=\tanh\frac{d_J}{2}.
\]
Let
\[
 u=\frac{(s,e^{-i\theta}-c)}{\sqrt{2\delta}}\in\C^2 .
\]
Thus $\|u\|=1$ and $N=(\sqrt{1+r^2}\,u,r)$.
In the ball, $JP=\tanh(d_J)\,u$, and the foot of the perpendicular
from $P$ to $\mathcal L_J$, represented by
$\widehat P+rN$, is $\omega u$. In particular $\theta\ge\pi/n$ if and only
if $d_J\ge2\operatorname{arsinh}1$.
We also use the angle $\chi_1=\arccos\omega=\arctan(1/r)$; by
Lemma~\ref{lem:cap}(c) below and the proof of Lemma~\ref{lem:cone}, it is
the angular radius of the cap $D$ seen from $P$.

\subsubsection{The cap}

\begin{definition}\label{def:cap}
The \emph{cap} associated with $J$ is the open half-space
\[
 D=\{z\in\B:d(z,JP)<d(z,P)\}.
\]
\end{definition}

Each $f\in F$ fixes $P$ and acts on the ball by a unitary map of $\C^2$.
We denote that map by $f$ as well. For a rotation it is the restriction
of the lift to $P^\perp=\C^2\times\{0\}$. For a reflection it is minus
that restriction, since the lift sends $\widehat P$ to $-\widehat P$.
For example, $I_0=\operatorname{diag}(1,-1,-1)$ acts on the ball by
$(z_1,z_2)\mapsto(-z_1,z_2)$.

\begin{lemma}\label{lem:cap}
\begin{enumerate}[label=\textup{(\alph*)},leftmargin=*]
\item In ball coordinates, the cap is
\[
 D=\{z\in\B:|a-b\hp zu|<1\},
\]
where $u$ is the unit direction of $JP$ defined above. The reflection
$J$ exchanges $D$ with the opposite open half-space
$\{z:d(z,JP)>d(z,P)\}$.
\item For any unitary map $f$ of $\C^2$,
\[
 fD=\{z\in\B:|a-b\hp z{fu}|<1\}
    =\{z\in\B:d(z,fJP)<d(z,0)\}.
\]
\item $D$ is Euclidean convex, and
\[
 \overline D=\{z:\|z\|\le1,\ |a-b\hp zu|\le1\}.
\]
Every $z\in\overline D$ satisfies $\Re\hp zu\ge\omega>0$, so
$0\notin\overline D$. These assertions apply to every unitary image
$fD$ upon replacing $u$ by $fu$.
\end{enumerate}
\end{lemma}

\begin{proof}
(a) Since $\ip{\widehat P}N=-r$ and $N=(\sqrt{1+r^2}\,u,r)$,
\[
 J\widehat P=-\widehat P-2rN=-(bu,a).
\]
The vector $(bu,a)$ is unit negative and represents $JP=(b/a)u$.
For $z\in\B$,
\[
 |\ip{(z,1)}{\widehat P}|=1,\qquad
 |\ip{(z,1)}{(bu,a)}|=|a-b\hp zu|.
\]
The distance formula gives the stated inequality. Since $J$ exchanges
$P$ and $JP$, it exchanges the two open half-spaces.

(b) A unitary map of the ball fixes $P=0$ and preserves distance.
The coordinate formula follows from $\hp{f^{-1}z}u=\hp z{fu}$.

(c) The cap is the intersection of $\B$ with the inverse image of an
open disc under a linear map. Hence it is convex. The point $JP=(b/a)u$
satisfies both inequalities strictly. Joining any point $z$ of the closed
set to $JP$ proves the closure formula: the points of the open segment
$(z,JP)$ satisfy both inequalities strictly, so they lie in the cap, and
$z$ is a limit of such points. Finally,
$|a-b\hp zu|\le1$ implies $b\Re\hp zu\ge a-1$, and $(a-1)/b=\omega$.
\end{proof}

\subsubsection{The ping-pong lemma}\label{ssec:group}

We use the free product decomposition
$\Delta_n=\Dih_n*\langle\varepsilon_1\rangle$.
By the normal form theorem for free products \cite[Ch.~IV]{LS},
every element outside $\Dih_n$ can be written as a reduced word
\[
d_0\varepsilon_1d_1\varepsilon_1\cdots
\varepsilon_1d_j,
\]
where $j\ge1$, $d_i\in\Dih_n$ and $d_i\ne1$ for $1\le i<j$.
Every nonempty reduced word represents a nontrivial element.
A \emph{cyclically reduced} word of length at least two (for
instance a product of one nontrivial element from each factor) has
infinite order. Two cyclically reduced elements of length at least
two are conjugate only if one is a cyclic permutation of the other
\cite[Ch.~IV, Thm.~1.4]{LS}. In the proof of Proposition~\ref{thm:critical}
we shall also use that every infinite nilpotent subgroup of $\Delta_n$
is infinite cyclic (Lemma~\ref{lem:nilpotent}); this follows from the
action of $\Delta_n$ on the Bass--Serre tree of the free product and is
proved in Appendix~\ref{sec:closed}.

We now use this decomposition to establish a ping-pong criterion for
$\rho_\theta$ to be a discrete embedding.
\begin{lemma}[ping-pong]\label{lem:pingpong}
Let $X\subset\B$ satisfy
\begin{enumerate}[label=\textup{(P\arabic*)},leftmargin=3em,nosep]
\item $X\cap JX=\varnothing$;
\item $JX$ contains a neighbourhood of $P$;
\item $fX\subset JX$ for every $f\in F\setminus\{1\}$.
\end{enumerate}
Then $\rho_\theta$ is a discrete embedding.
\end{lemma}

\begin{proof}
On $\B$ the reflections $I_0,I_2$ act as complex-linear extensions of
the reflections of $\R^2$ in two lines meeting at angle~$\alpha$, so
$R=I_2I_0$ acts as a rotation through~$2\alpha$
and fixes~$\widehat P$.
Hence $\rho_\theta$ maps $\Dih_n$ isomorphically onto $F$.

By \textup{(P2)} we can choose a ball $B_0$ about $P=0$ with
$B_0\subset JX$; it is $F$-invariant, since $F$ acts on $\B$ by unitary
linear maps. Then $JB_0\subset X$, and for every $f\in F$
\[
B_0\cap fX=f(B_0\cap X)\subset f(JX\cap X)=\varnothing
\]
by \textup{(P1)}. Consider a reduced word
$d_0\varepsilon_1d_1\cdots\varepsilon_1d_j$ outside $\Dih_n$.
Its rightmost factor $\rho_\theta(d_j)$ preserves $B_0$, and $J$ sends
$B_0$ into $X$. Each subsequent pair $J\rho_\theta(d_i)$ with
$1\le i<j$ sends $X$ into itself by \textup{(P3)}. Thus the word sends
$B_0$ into $\rho_\theta(d_0)X$, disjoint from $B_0$. This proves
faithfulness, since the restriction to $\Dih_n$ is already faithful.

Any sequence in the image converging to the identity eventually sends
$P$ into $B_0$. By the preceding paragraph every element outside $F$
sends $B_0$, hence $P$, outside $B_0$; so the terms of the sequence
eventually belong to the finite group $F$, and are then eventually the
identity. This proves discreteness.
\end{proof}

\begin{cor}[one cap]\label{lem:ping}
If $D\cap fD=\varnothing$ for every $f\in F\setminus\{1\}$, then
$\rho_\theta$ is a discrete embedding.
\end{cor}

\begin{proof}
Take $X=D$. By Lemma~\ref{lem:cap}(a), $JD=\B\setminus\cl D$, which gives
\textup{(P1)}; this set is open and contains $P=0$ by
Lemma~\ref{lem:cap}(c), which gives \textup{(P2)}. For $f\ne1$ the open set
$fD$ misses $D$, hence misses $\cl D$ (Definition~\ref{def:closures}), so
$fD\subset JD$, which is \textup{(P3)}.
\end{proof}

\begin{lemma}[necessity]\label{lem:easy}
If $\rho_\theta$ is a discrete embedding, then neither $W_A$ nor $W_B$
is elliptic.
\end{lemma}

\begin{proof}
The word $\varepsilon_1\varepsilon_2\varepsilon_0\varepsilon_2$ is a
product of one nontrivial element from each factor of $\Delta_n$, so it
has infinite order; the same holds for
$\varepsilon_2\varepsilon_0\varepsilon_1$, which is conjugate to
$\varepsilon_0\varepsilon_1\varepsilon_2$. Suppose the image of such a
word is elliptic. If it has finite order, $\rho_\theta$ is not faithful.
If it has infinite order, its powers lie in the compact stabiliser of a
point and accumulate at the identity, so the image is not discrete.
\end{proof}

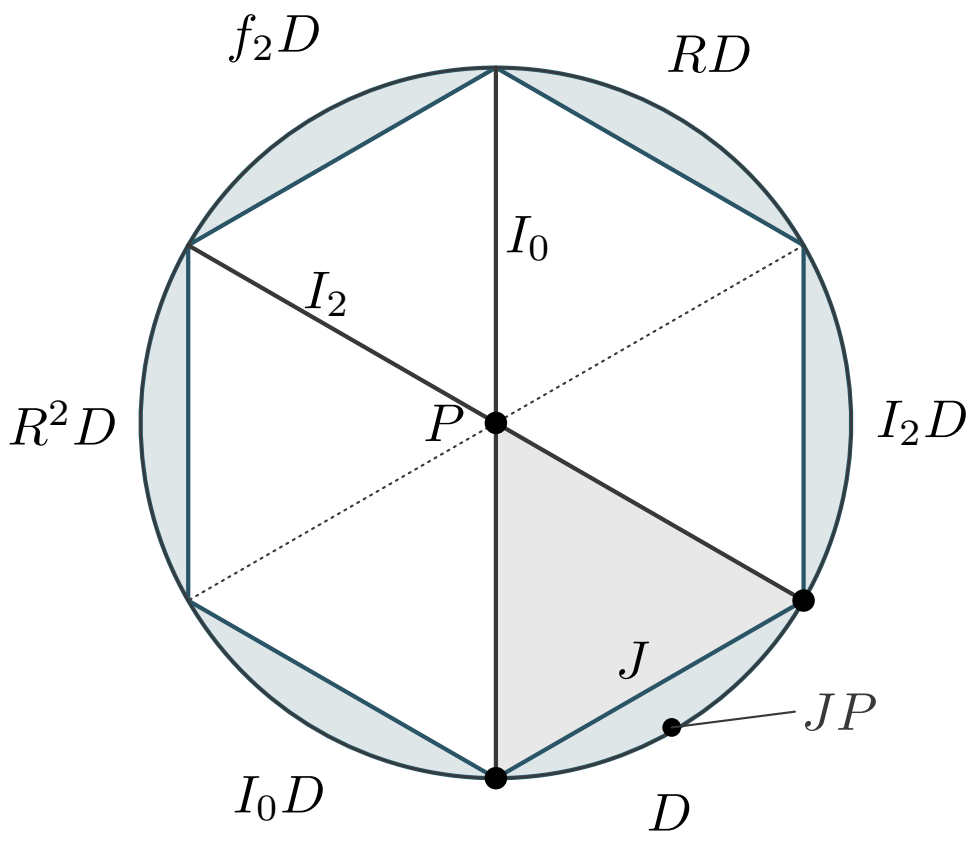
\begin{figure}[htbp]
\centering
\begin{tikzpicture}[scale=2.35,font=\small,line cap=round,line join=round]
  \fill[black!9] (0,0) -- (-90:1) -- (-30:1) -- cycle;
  \foreach \s in {-90,-30,30,90,150,210}{
    \filldraw[draw=capink,fill=capink!15,thick]
      (\s:1) arc[start angle=\s,end angle=\s+60,radius=1] -- cycle;
  }
  \draw[wallink,thin] (0,0) circle (1);
  \draw[wallink,thick] (-90:1) -- (90:1);
  \draw[wallink,thick] (-30:1) -- (150:1);
  \draw[wallink,thin,densely dotted] (30:1) -- (210:1);
  \fill (-90:1) circle[radius=0.9pt];
  \fill (-30:1) circle[radius=0.9pt];
  \fill (0,0) circle[radius=0.9pt] node[left=2pt] {$P$};
  \fill (-60:0.98974) circle[radius=0.75pt];
  \draw[wallink,thin] (-60:0.98974) -- (-44:1.17) node[right,inner sep=1pt]
  {$JP$};
  \node[right,inner sep=1.5pt] at (0,0.52) {$I_0$};
  \node[above,inner sep=1.5pt] at (150:0.55) {$I_2$};
  \node[inner sep=1pt] at (-60:0.77) {$J$};
  \node at (-66:1.2) {$D$};
  \node at (0:1.2) {$I_2D$};
  \node at (60:1.2) {$RD$};
  \node at (120:1.25) {$f_2D$};
  \node at (180:1.22) {$R^2D$};
  \node at (-120:1.22) {$I_0D$};
\end{tikzpicture}
\caption{The real slice $\B\cap\R^2$ at $\theta=\pi$ for $n=3$. All polar
vectors are real, so the slice is preserved by $I_0,I_1,I_2$; it is a
Klein model of the real hyperbolic plane, in which geodesics are chords.
The diameters are the mirrors of the three reflections in $F$ (the mirror
of $f_2=I_2I_0I_2$ is dotted), the chord labelled $J$ is the mirror of
$J=I_1$, and the grey triangle has angles $\pi/3,0,0$. The six caps $fD$,
$f\in F$, are cut off by the sides of an ideal hexagon around $P$; in
this slice the boundary of $D$ is the mirror of $J$. Neighbouring caps
meet only at ideal points. For instance $D$ meets $I_0D$ and $I_2D$ at
the ideal vertices of the triangle, as in Lemma~\ref{lem:refl}(c).}
\label{fig:real}
\end{figure}

Figure~\ref{fig:real} shows the caps at $\theta=\pi$ for $n=3$, where
the whole configuration is visible in a real slice; the caps at the
critical parameter are shown in \cite[Figure~1]{Note}.

\subsection{The words \texorpdfstring{$W_A$}{WA} and
\texorpdfstring{$W_B$}{WB}}\label{sec:refl}

\subsubsection{The elements \texorpdfstring{$Jf_k$}{Jf\_k}}\label{ssec:fk}
The reflection with unit polar vector $(e,0)$, $e\in\C^2$, acts on $\B$ by
$z\mapsto z-2\hp ze\cdot e$. The reflection $f_k=R^kI_0$ has the unit
polar vector
\[
 M_k=(\cos k\alpha,\sin k\alpha,0)\qquad(k\in\Z);
\]
thus $M_0=N_0$ and $M_1=N_2$. Since $M_{k+n}=-M_k$, the reflection $f_k$
and the quantities $|\ip N{M_k}|$ below depend only on $k\in\Z/n$.

\begin{prop}\label{prop:Jfk}
Let $n\ge3$, $\theta\in[0,\pi]$ and $k\in\Z/n$. Then
\begin{equation}\label{eq:mirror}
 |\ip
 N{M_k}|^2-1=\frac{2(c-\cos\theta)}{s^2}\,\sin(k\alpha)\,\sin((k-1)\alpha),%
 \qquad
 \tr(Jf_k)=4\,|\ip N{M_k}|^2-1 .
\end{equation}
Hence $Jf_0=I_1I_0$ and $Jf_1=I_1I_2$ are unipotent for every $\theta$,
and for $2\le k\le n-1$ the element $Jf_k$ is elliptic if $\theta<\pi/n$,
unipotent if $\theta=\pi/n$ and loxodromic if $\theta>\pi/n$. For $k=2$
this is $W_A$, and $\tr W_A=3+16c^2-16c\cos\theta$.
\end{prop}

\begin{proof}
For $\phi\in\R$ and $M=(\cos\phi,\sin\phi,0)$, \eqref{eq:normal} gives
\[
 \ip NM=\cos\phi+\frac{e^{-i\theta}-c}{s}\sin\phi .
\]
Taking squared moduli and using \eqref{eq:radius}, we obtain
\begin{align*}
 |\ip NM|^2-1
 &= (r^2-1)\sin^2\phi+
    \frac{2(\cos\theta-c)}{s}\sin\phi\cos\phi\\
 &=\frac{2(c-\cos\theta)}{s^2}\sin\phi\sin(\phi-\alpha).
\end{align*}
Taking $\phi=k\alpha$ proves the first formula. The
lifts $-1+2\ip\cdot NN$ and $-1+2\ip\cdot{M_k}M_k$ have product of trace
$3-2-2+4\ip{M_k}N\ip N{M_k}$, which is the second formula.

For $k=0,1$ the right side of the first formula vanishes, and for $2\le
k\le n-1$ both sines are positive, so it has the sign of $c-\cos\theta$,
that is, of $\theta-\alpha$. By the classification of products of two
reflections (Section~\ref{ssec:conventions}) $Jf_k$ is elliptic,
parabolic or loxodromic as this sign is negative, zero or positive. A
parabolic $Jf_k$ has trace $3$. The eigenvalues of a parabolic element of
$\mathrm{SU}(2,1)$ have modulus one \cite[Ch.~6]{G}, and three complex
numbers of modulus one with sum $3$ are all equal to $1$; so $Jf_k$ is
unipotent. Finally $W_A=I_1\cdot I_2I_0I_2=Jf_2$, and the trace follows
from \eqref{eq:mirror} with $k=2$.
\end{proof}

\subsubsection{The reflection condition}

\begin{lemma}\label{lem:refl}
Let $f\in F$ be the reflection with unit polar vector $M=(e,0)$.
\begin{enumerate}[label=\textup{(\alph*)},leftmargin=*]
\item $D\cap fD=\varnothing$ if and only if $|\ip NM|\ge1$.
\item $\overline D\cap f\overline D=\varnothing$ if and only if $|\ip NM|>1$.
\item If $|\ip NM|=1$, then $\overline D\cap f\overline D$ is the common
ideal point of the mirrors of $J$ and $f$.
\end{enumerate}
\end{lemma}

\begin{proof}
(a) The set $D\cap fD$ is convex, and it is $f$-invariant because
$f^2=1$. If it contains $z$,
it also contains the midpoint $(z+fz)/2$, which is fixed by $f$.
Conversely, a point of $D$ fixed by $f$ lies in $D\cap fD$. So
$D\cap fD\ne\varnothing$ if and only if $D$ meets the fixed disc
$\mathcal L_f=\{z\in\B:\hp ze=0\}$ of $f$.

Project $u$ orthogonally onto $e^\perp$ and write
$u'=u-\hp ue\cdot e$. On $\mathcal L_f$ the functional
$\zeta=\hp zu$ equals $\hp z{u'}$. Its image is the open disc of
radius $\|u'\|$ about $0$, or $\{0\}$ if $u'=0$.
The cap condition is $|\zeta-a/b|<1/b$. The leftmost point of the
boundary circle is $\omega=(a-1)/b$, and the equation of
$\mathcal L_J$ is $\zeta=\omega$. Thus $\mathcal L_f$ enters $D$
exactly when $\|u'\|>\omega$, equivalently when $\mathcal L_f$
meets $\mathcal L_J$ in $\B$. Now
$\|u'\|^2=1-|\hp ue|^2$ and $((a-1)/b)^2=r^2/(1+r^2)$. Hence the discs are
disjoint if and only if $|\hp ue|^2\ge1/(1+r^2)$, that is,
$|\ip NM|\ge1$, since $M=(e,0)$ and
$N=(\sqrt{1+r^2}\,u,r)$. This proves (a).

(b), (c) The same argument applies to the closures $\overline D$ and
$f\overline D$ in the closed ball, with closed discs. If $|\ip NM|<1$, the
open caps already meet. If $|\ip NM|>1$, then $\|u'\|<(a-1)/b$ and the
closed discs are disjoint. If $|\ip NM|=1$, then $\|u'\|=(a-1)/b>0$ and
the closed discs meet only at $\zeta=\|u'\|$. A point $z$ of the closed disc
$\overline{\mathcal L}_f$ with $\hp z{u'}=\|u'\|$ must be $x=u'/\|u'\|$,
which has norm one. So $x$ is the only point of $\overline D\cap
f\overline D$ fixed by $f$. Any point $z$ of $\overline D\cap f\overline
D$ satisfies $(z+fz)/2=x$; since $x$ lies on the unit sphere and $z,fz$
lie in the closed ball, this forces $z=fz=x$. Thus $\overline D\cap
f\overline D=\{x\}$.

Finally $\hp xu=\hp x{u'}=\omega$, so $x$ also lies on the ideal
boundary of $\mathcal L_J$. The two mirrors are asymptotic, hence $x$
is their unique common ideal point.
\end{proof}

\begin{cor}\label{cor:refl}
\begin{enumerate}[label=\textup{(\alph*)},leftmargin=*]
\item $D\cap fD=\varnothing$ for every reflection $f\in F$ if and only if
$\theta\ge\alpha$.
\item For $\theta=\alpha$ every $k$ satisfies $|\ip N{M_k}|=1$. For
$\theta>\alpha$ we have $|\ip N{M_k}|=1$ for $k=0,1$ and $|\ip
N{M_k}|>1$ for $2\le k\le n-1$.
\end{enumerate}
\end{cor}

\begin{proof}
This is \eqref{eq:mirror} together with Lemma~\ref{lem:refl}(a).
\end{proof}

\subsubsection{The trace and discriminant of
\texorpdfstring{$W_B$}{WB}}\label{ssec:traces}

\begin{lemma}\label{lem:traces}
For every $n\ge3$ and $\theta\in[0,\pi]$,
\begin{equation}\label{eq:traces}
\tr(I_0I_1I_2)=-5-4c^2+8c\,e^{i\theta},\qquad
\tr(I_1I_2I_0I_2)=3+16c^2-16c\cos\theta .
\end{equation}
\end{lemma}

\begin{proof}
With the lifts $I_j=-1+2P_j$, where $P_j$ is the Hermitian projection onto
the polar line, expanding the product gives (cf.\ \cite[\S4]{Sun})
$\tr(I_0I_1I_2)=-3+6-4\sum_{i<j}\tr(P_iP_j)+8\tr(P_0P_1P_2)$. Here
$\tr(P_iP_j)$ is the squared modulus of the pairing of the unit polars,
with the three values $1,1,c^2$, and
$\tr(P_0P_1P_2)=\ip{N_0}{N_2}\ip{N_2}{N_1}\ip{N_1}{N_0}=ce^{i\theta}$ by
Lemma~\ref{lem:normal}. Thus $\tr W_B=3-4(2+c^2)+8ce^{i\theta}$. The second
formula is Proposition~\ref{prop:Jfk} with $k=2$.
\end{proof}

Since $g=I_2W_BI_2$, the two elements have the same type and trace
$\tau$. Goldman's discriminant is
\[
 \operatorname{Disc}(\tau)=|\tau|^4-8\Re(\tau^3)+18|\tau|^2-27.
\]
A positive discriminant gives a loxodromic element and a negative one
a regular elliptic element \cite[\S6.2]{G}. The discriminant vanishes
precisely when the characteristic polynomial has a repeated root.

The zero set bounds the region of regular elliptic traces and is
known as Goldman's deltoid. Equation~\eqref{eq:traces} places $\tau$
on the circle of centre $-5-4c^2$ and radius $8c$. At $\theta=\alpha$
the trace lies outside the deltoid for $n\le9$ and inside for $n\ge10$.
In the latter case the arc $\alpha\le\theta\le\pi$ leaves the deltoid
at $\theta_B$ (Proposition~\ref{prop:WB} and
Theorem~\ref{thm:endpoint}).

\begin{lemma}\label{lem:discWB}
For every $n\ge3$ and $\theta\in[0,\pi]$,
$\operatorname{Disc}(\tr W_B)=256\,G_c(\cos\theta)$, with $G_c$ as in \eqref{eq:cubicG}.
Moreover,
\[
G_c(c)=s^6(9s^2-1),\qquad G_c(\pm1)=(1\mp c)^2(c^2\mp2c+2)^3.
\]
\end{lemma}

\begin{proof}
By \eqref{eq:traces}, $\tau=\tr W_B=\tau_0+\tau_1e^{i\theta}$ with
$\tau_0=-5-4c^2$ and $\tau_1=8c$. With $x=\cos\theta$,
\[
\begin{aligned}
|\tau|^2&=\tau_0^2+\tau_1^2+2\tau_0\tau_1x,\\
\Re\tau^3&=\tau_0^3+3\tau_0^2\tau_1x+3\tau_0\tau_1^2(2x^2-1)+\tau_1^3(4x^3-3x).
\end{aligned}
\]
Substituting into $\operatorname{Disc}$ and collecting powers of $x$ gives
$256\,G_c(x)$. At $x=c$ we obtain
$G_c(c)=(c^2-1)^3(9c^2-8)=s^6(9s^2-1)$.
Substitution of $x=1$ and $x=-1$ gives the other two values.
\end{proof}

\subsubsection{The parameter
\texorpdfstring{$\theta_B$}{thetaB}}\label{sec:higher}
The sign of $G_c(c)$ determines which word becomes elliptic first.
We first locate the zero of $G_c$ on the relevant arc.
Section~\ref{ssec:typeWB} determines the type of $W_B$ at that zero.

\begin{lemma}\label{lem:numbers}
$3\sin(\pi/n)>1$ for $3\le n\le9$ and $3\sin(\pi/n)<1$ for $n\ge10$.
\end{lemma}

\begin{proof}
The function $\varphi_3(x)=3x-4x^3$ is increasing on $[0,1/2]$ with
$\varphi_3(\sin(\pi/9))=\sin(\pi/3)=\sqrt3/2$.
Since $\varphi_3(1/3)=23/27$ and $(27\sqrt3)^2=2187>2116=46^2$, we have
$\varphi_3(1/3)<\sqrt3/2$, so $\sin(\pi/9)>1/3$.
Also $\sin(\pi/10)=(\sqrt5-1)/4<1/3$ because
$3\sqrt5<7$.
The result follows since $\sin(\pi/n)$ decreases in $n$.
\end{proof}

\begin{prop}\label{prop:WB}
At $\theta=\alpha$ Goldman's discriminant of $\tr W_B$ is
$256\,s^6(9s^2-1)$. Hence $W_B$ is loxodromic at $\theta=\alpha$ for
$3\le n\le9$, and in fact for all $\theta\in[\alpha,\pi]$. For $n\ge10$
it is regular elliptic at $\theta=\alpha$, so $W_B$ is elliptic for all
$\theta$ in a neighbourhood of $\alpha$.
\end{prop}

\begin{proof}
By Lemma~\ref{lem:discWB}, the discriminant is $256\,G_c(\cos\theta)$, and
$G_c(c)=s^6(9s^2-1)$. Its sign is given by Lemma~\ref{lem:numbers}.
Regular ellipticity is an open condition \cite[Ch.~6]{G}, and $W_B$
depends continuously on $\theta$.

Let $3\le n\le9$. Then $9s^2>1$, that is $c^2<\frac89$, and expanding
\eqref{eq:cubicG} gives
\[
G_c(c-\epsilon_c)=s^6(9s^2-1)+2cs^2(12c^4-33c^2+20)\,\epsilon_c+c^2(16c^4-104c^2+85)\,\epsilon_c^2
+64c^3\epsilon_c^3 .
\]
Both $12c^4-33c^2+20$ and $16c^4-104c^2+85$ decrease as functions of $c^2$
on $[0,\frac89]$, where they are at least $\frac{4}{27}$ and
$\frac{421}{81}$. All coefficients are positive, so $G_c(c-\epsilon_c)>0$ for
$\epsilon_c\ge0$. Hence $G_c(x)>0$ for $x\le c$, and the discriminant is
positive for $\alpha\le\theta\le\pi$.
\end{proof}

\begin{prop}\label{prop:cubic}
For $n\ge10$ the cubic $G_c$ of \eqref{eq:cubicG} has exactly one root
$x_B$ in $(-1,c)$. It is simple, $G_c>0$ on $[-1,x_B)$ and $G_c<0$ on
$(x_B,c]$.
\end{prop}

\begin{proof}
By Lemma~\ref{lem:discWB}, $G_c(c)=s^6(9s^2-1)$ and
$G_c(\pm1)=(1\mp c)^2(c^2\mp2c+2)^3$. For $n\ge10$,
$s\le\sin(\pi/10)<1/3$ by Lemma~\ref{lem:numbers}. Consequently
$G_c(c)<0$, while $G_c(\pm1)>0$ because $c<1$. The leading coefficient
$-64c^3$ is negative, so $G_c(x)\to-\infty$ as $x\to+\infty$. Hence $G_c$
has a real root in each of $(-1,c)$, $(c,1)$ and $(1,\infty)$. A cubic has
at most three roots, so each of these is simple and is the only root
in its interval. The signs follow.
\end{proof}

\begin{lemma}\label{lem:6164}
Let $n\ge10$ and $\theta_B\le\theta\le\pi$. Then
$\cos(\pi/n)\cos\theta<61/64$.
\end{lemma}

\begin{proof}
We have $\cos\theta\le x_B<c$. If $c^2<61/64$, then
$c\cos\theta<c^2<61/64$. Suppose $c^2\ge61/64$ and put
$x_0=61/(64c)$, so that $0<x_0\le c$. Substituting in \eqref{eq:cubicG}
gives
\[
 G_c(x_0)=-\frac{(1-c^2)\,G_{\rm aux}(c^2)}{512},\qquad
 G_{\rm aux}(x)=512x^3+4288x^2-9022x+4261 .
\]
Now $G_{\rm aux}(61/64)=333/512$, and $G_{\rm aux}'(x)=1536x^2+8576x-9022$ is
increasing for $x>0$ with $G_{\rm aux}'(61/64)>0$. Hence $G_{\rm aux}>0$ on
$[61/64,1]$ and $G_c(x_0)<0$. By Proposition~\ref{prop:cubic}, $G_c>0$ on
$[-1,x_B)$, so $x_0>x_B$ and $c\cos\theta\le cx_B<61/64$.
\end{proof}

\begin{prop}\label{prop:limit}
$\cos\theta_B(n)\to61/64$ as $n\to\infty$.
\end{prop}

\begin{proof}
For $c=1$ the discriminant polynomial factors as
$G_1(x)=(1-x)^2(61-64x)$. Lemma~\ref{lem:6164} gives
$\cos\theta_B(n)<61/(64c)$. Conversely, let $0<x_1<61/64$. Then
$G_1(x_1)>0$, and since the coefficients of $G_c$ depend continuously on
$c$, also $G_c(x_1)>0$ for $c$ close to $1$. As $G_c<0$ on $(x_B,c]$ and
$x_1<c$, this gives $x_B>x_1$.
\end{proof}

The root $x=61/64$ of $G_1$ corresponds to $\cot^2(\theta/2)=125/3$, the
critical value of Goldman and Parker \cite{GP,S-Ann}. That the family is
of type~B exactly for $n\ge10$ also follows from Theorem~1.4 of Liao and
Parker~\cite{LP}. In its notation $w_{\rm LP}=1+2\cos\frac{2\pi}n=3-4\sin^2\frac\pi n$
and $x_{\rm LP}=y_{\rm LP}=3$. Part~(a) gives type~B when $w_{\rm LP}+x_{\rm LP}\ge50/9$, that is,
$3\sin(\pi/n)\le1$, and part~(b) gives type~A when $w_{\rm LP}+x_{\rm LP}\le50/9$ and
$\max\{1,x_{\rm LP},\frac32(w_{\rm LP}+x_{\rm LP})-\frac{16}3\}\le y_{\rm LP}$, which here means
$3\sin(\pi/n)\ge1$. The cubic \eqref{eq:cubicG} gives the transition
parameter within the family.

\subsubsection{The eigenbasis of \texorpdfstring{$R$}{R}}\label{ssec:eigenbasis}
The rotation $R=I_2I_0$ acts on $P^\perp=\C^2$ as the real rotation
through $2\alpha$. Its unit eigenvectors are
$\nu_\pm=\frac1{\sqrt2}(1,\mp i)$, with $R\nu_\pm=e^{\pm2i\alpha}\nu_\pm$.
We write $z_\pm=\hp z{\nu_\pm}$ for the coordinates of $z\in\C^2$ in this
basis, and
\begin{equation}\label{eq:pq}
p=|\hp u{\nu_+}|^2=\frac{1-\cos(\theta+\alpha)}{2\delta},\qquad
q=|\hp u{\nu_-}|^2=\frac{1-\cos(\theta-\alpha)}{2\delta}.
\end{equation}
Indeed, in the coordinates of \eqref{eq:normal},
\[
 \hp u{\nu_\pm}=\frac{s\pm i(e^{-i\theta}-c)}{2\sqrt\delta}.
\]
The numerator has squared modulus $2(\delta\pm s\sin\theta)$,
and $\delta\pm s\sin\theta=1-\cos(\theta\pm\alpha)$. Then $p+q=1$, and for
$\theta\in[0,\pi]$
\begin{equation}\label{eq:product}
p-q=\frac{s\sin\theta}{\delta}\ \ge 0,\qquad
2\sqrt{pq}=\frac{|c-\cos\theta|}{\delta}=\frac{|r^2-1|}{c\,(1+r^2)},\qquad
q=0\iff\theta=\alpha ,
\end{equation}
where the second form of $2\sqrt{pq}$ follows from \eqref{eq:radius}.
We multiply $\nu_+$ and $\nu_-$ by unit scalars so that
\begin{equation}\label{eq:unorm}
u=e^{-i\alpha}\sqrt p\,\nu_++e^{i\alpha}\sqrt q\,\nu_- ,
\end{equation}
which is possible for every $\theta$ (for $q=0$ the second condition is
empty). With respect to the basis $(\nu_+,\nu_-,\widehat P)$ of
$\C^{2,1}$ the Hermitian form is $\mathbf H=\operatorname{diag}(1,1,-1)$,
$R=\operatorname{diag}(e^{2i\alpha},e^{-2i\alpha},1)$. Since
$N=(\sqrt{1+r^2}\,u,r)$ in the original coordinates,
\begin{equation}\label{eq:Ncoords}
N=\bigl(e^{-i\alpha}N_+,\ e^{i\alpha}N_-,\ r\bigr),\qquad
N_+=\sqrt{(1+r^2)p},\quad N_-=\sqrt{(1+r^2)q} .
\end{equation}
We use this normalisation throughout. In these coordinates the antiunitary
symmetries of Section~\ref{sec:wedge} are coordinatewise complex
conjugation up to $R$ (Lemma~\ref{lem:sigmacoords}). Section~\ref{part:onecap}
uses mostly the moduli $|z_\pm|$ and the weights $p,q$.

\subsubsection{The type of \texorpdfstring{$W_B$}{WB}}\label{ssec:typeWB}

\begin{lemma}[eigenspaces of $g$]\label{lem:eigen}
Let $\alpha<\theta\le\pi$. Then every eigenspace of $g=RJ$ in $\C^3$ is a
line, and no eigenvalue of $g$ is the negative of an eigenvalue of $R$.
Hence $g$ is diagonalisable if and only if its eigenvalues are distinct,
that is, if and only if $\operatorname{Disc}(\tr g)\ne0$.
\end{lemma}

\begin{proof}
In the eigenbasis $(\nu_+,\nu_-,\widehat P)$ of $R$ the eigenvalues
$d_1=e^{2i\alpha}$, $d_2=e^{-2i\alpha}$, $d_3=1$ are distinct, and the
coordinates $n_1,n_2,n_3$ of $N$ have moduli $\sqrt{(1+r^2)p}$,
$\sqrt{(1+r^2)q}$ and $r$, all nonzero by \eqref{eq:pq} and
\eqref{eq:product}. Since $J=-1+2\ip\cdot NN$, the equation $gv=\lambda_0 v$
reads $(R+\lambda_0)v=2\ip vN\,RN$. If $-\lambda_0$ is not an eigenvalue of $R$,
then $v$ is a multiple of $(R+\lambda_0)^{-1}RN$. If $\lambda_0=-d_j$, the $j$-th
coordinate of the equation is $0=2\ip vN d_jn_j$, so $\ip vN=0$ and
$(R-d_j)v=0$; thus $v$ is a multiple of the $j$-th basis vector, which is
not orthogonal to $N$, and so $v=0$.
\end{proof}

\begin{thm}\label{thm:endpoint}
Let $n\ge10$, $c=\cos(\pi/n)$, $x_B$ the unique root of $G_c$ in $(-1,c)$
and $\theta_B=\arccos x_B$, so $\pi/n<\theta_B<\pi$. Then $W_B$ is
regular elliptic for $\pi/n\le\theta<\theta_B$, screw-parabolic at
$\theta_B$, and loxodromic for $\theta_B<\theta\le\pi$, and $W_A$
is loxodromic at $\theta_B$. Hence $W_A$ and $W_B$ are both
nonelliptic exactly on $[\theta_B,\pi]$, and if $\rho_\theta$ is a
discrete embedding, then $\theta_B\le\theta\le\pi$.
\end{thm}

\begin{proof}
By Lemma~\ref{lem:discWB}, Proposition~\ref{prop:cubic} and the trace
classification, $W_B$ is
regular elliptic on $[\pi/n,\theta_B)$ and loxodromic on
$(\theta_B,\pi]$. At $\theta_B$ we have $\operatorname{Disc}(\tr g)=0$, so $g$ has a
repeated eigenvalue and, by Lemma~\ref{lem:eigen}, is not
diagonalisable. Elliptic and loxodromic elements are diagonalisable, so
$g$ is parabolic. If $g$ were unipotent, its lift in $\mathrm{SU}(2,1)$
would have the single eigenvalue $\lambda_0$ with $\lambda_0^3=1$, and trace
$3\lambda_0$. The real part of the trace in \eqref{eq:traces} is at most
$-1-4(1-c)^2$, which excludes $3$. For either of the other two values to
lie on the circle \eqref{eq:traces} one needs $16c^4-36c^2+19=0$, by
squaring the distance to its centre. But $c^2\ge(5+\sqrt5)/8>7/8$, and
$16x^2-36x+19$ decreases on $[7/8,1]$ from $-1/4$. So $g$ is not
unipotent, and it is screw-parabolic. By Proposition~\ref{prop:Jfk},
$W_A$ is elliptic exactly for $\theta<\pi/n<\theta_B$, and loxodromic
at $\theta_B$. The last assertion follows from Lemma~\ref{lem:easy}.
\end{proof}

For every $n\ge3$, the set of parameters $\theta$ for which $\rho_\theta$
is a discrete embedding is closed. This is Theorem~\ref{thm:closed},
proved in Appendix~\ref{sec:closed}.

\subsection{Rotations in \texorpdfstring{$F$}{F}}\label{sec:rot}

We use the eigenbasis of $R$ and the weights $p,q$ of Section~\ref{ssec:eigenbasis}.

\subsubsection{The planar test}\label{ssec:planar}
To decide whether $D$ meets $R^kD$, place the two caps symmetrically
about a totally real plane. If they intersect, convexity gives a point
of intersection in that plane. The two cap inequalities then coincide.
Their common form leads to a separation problem in $\C$.

\begin{lemma}[reduction to the plane]\label{lem:plane}
Let $1\le k\le n-1$ and $\beta=\min(k,n-k)\,\alpha\in(0,\pi/2]$. Let
\[
E_\beta=\bigl\{\cos\beta\,(\sqrt p\,x+\sqrt q\,y)+i\sin\beta\,(\sqrt p\,x-\sqrt
q\,y)\ :\ x,y\in\R,\ x^2+y^2\le1\bigr\}\subset\C,
\]
a filled ellipse centred at $0$ \textup{(}a segment if $pq=0$ or
$\beta=\pi/2$\textup{)}, and let $\mathbb D_a=\{\zeta\in\C:|\zeta-a|<1\}$. Then
\begin{enumerate}[label=\textup{(\alph*)},nosep]
\item $D\cap R^kD=\varnothing$ if and only if $bE_\beta\cap\mathbb
D_a=\varnothing$;
\item $\overline D\cap R^k\overline D=\varnothing$ if and only if
$bE_\beta\cap\overline{\mathbb D}_a=\varnothing$.
\end{enumerate}
\end{lemma}

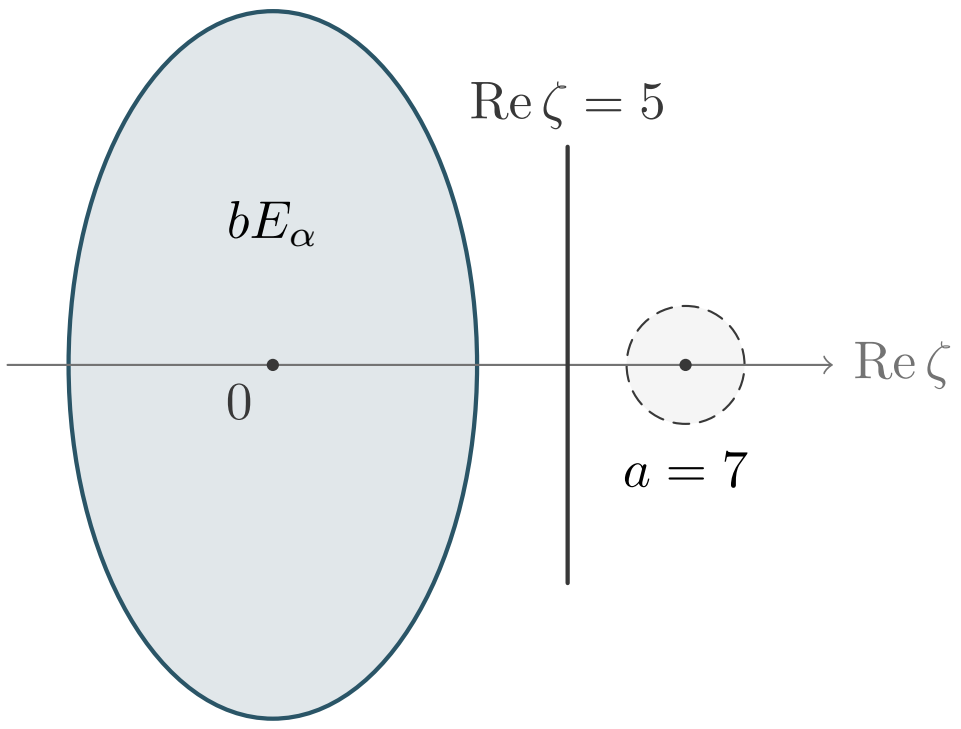
\begin{figure}[htbp]
\centering
\begin{tikzpicture}[x=.39cm,y=.39cm,font=\small,line cap=round]
  \fill[capink!14] (0,0) ellipse[x radius={2*sqrt(3)},y radius=6];
  \draw[capink,thick] (0,0) ellipse[x radius={2*sqrt(3)},y radius=6];
  \fill[black!4] (7,0) circle[radius=1];
  \draw[wallink,densely dashed] (7,0) circle[radius=1];
  \draw[->,black!55,thin] (-4.5,0) -- (9.5,0) node[right] {$\Re\zeta$};
  \draw[wallink,thick] (5,-3.7) -- (5,3.7)
    node[above,inner sep=3pt] {$\Re\zeta=5$};
  \fill[wallink] (0,0) circle[radius=1.15pt] node[below left] {$0$};
  \fill[wallink] (7,0) circle[radius=1.15pt];
  \node[below] at (7,-1.15) {$a=7$};
  \node at (0,2.4) {$bE_{\alpha}$};
\end{tikzpicture}
\caption{The planar test of Section~\ref{ssec:planar} for $n=3$, $\theta=\pi$,
$k=1$. Here $r^2=3$, $a=7$, $b=4\sqrt3$ and $p=q=1/2$. The filled ellipse
is $(\Re\zeta)^2/12+(\Im\zeta)^2/36\le1$, and the dashed circle bounds
the disc $|\zeta-7|<1$. The line $\Re\zeta=5$ separates them, so
$D\cap RD=\varnothing$.}
\label{fig:ellipse}
\end{figure}

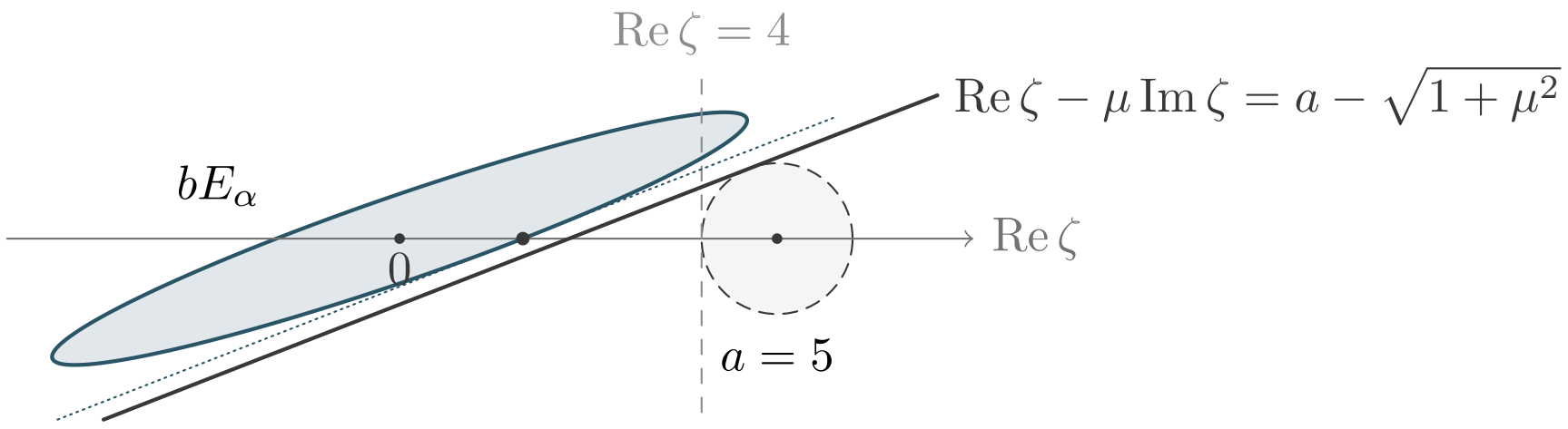
\begin{figure}[htbp]
\centering
\begin{tikzpicture}[x=.55cm,y=.55cm,font=\small,line cap=round]
  \filldraw[draw=capink,thick,fill=capink!14]
    plot[smooth cycle,samples=120,domain=0:357]
    ({4.52807*cos(\x)+0.83010*sin(\x)},{1.64808*cos(\x)-0.30213*sin(\x)});
  \fill[black!4] (5,0) circle[radius=1];
  \draw[wallink,densely dashed] (5,0) circle[radius=1];
  \draw[->,black!55,thin] (-5.2,0) -- (7.6,0) node[right] {$\Re\zeta$};
  \draw[black!45,thin,dashed] (4,-2.3) -- (4,2.3)
    node[above,inner sep=2pt] {$\Re\zeta=4$};
  \draw[wallink,thick] (-3.9217,-2.4) -- (7.1241,1.9)
    node[right,inner sep=3pt] {$\Re\zeta-\mu\Im\zeta=a-\sqrt{1+\mu^2}$};
  \draw[capink,thin,densely dotted] (-4.5321,-2.4) -- (5.7431,1.6);
  \fill[wallink] (1.63299,0) circle[radius=1.4pt];
  \fill[wallink] (0,0) circle[radius=1.1pt] node[below,inner sep=3pt] {$0$};
  \fill[wallink] (5,0) circle[radius=1.1pt];
  \node[below] at (5,-1.1) {$a=5$};
  \node at (-2.4,0.7) {$bE_{\alpha}$};
\end{tikzpicture}
\caption{The planar test of Section~\ref{ssec:planar} for $n=9$, $k=1$, at
the parameter $\theta=0.5002\ldots$ where $r^2=2$. Here $a=5$,
$b=2\sqrt6$, $p=0.967\ldots$ and $q=0.032\ldots$, so the ellipse
$bE_\alpha$ is tilted. It reaches $\Re\zeta=b\cos\alpha=4.60\ldots>a-1$,
so no vertical line separates it from the disc $|\zeta-5|<1$. The solid
line $\Re\zeta-\mu\Im\zeta=a-\sqrt{1+\mu^2}=2.24\ldots$ with
$\mu=(p-q)\cot\alpha=2.56\ldots$ is the line of Lemma~\ref{lem:lines} for
$\xi=p-q$. It touches the disc and separates it from $bE_\alpha$. The
dotted parallel line $\Re\zeta-\mu\Im\zeta=2\sqrt{2/3}$ supports
$bE_\alpha$ at a point of the real axis, as used in
Lemma~\ref{lem:bound}.}
\label{fig:tilted}
\end{figure}

\begin{proof}
Since $D\cap R^kD=R^k(R^{-k}D\cap D)$ and $R^{-k}=R^{n-k}$, we may assume
$k\le n/2$, so $\beta=k\alpha$. We work in the coordinates $z_\pm$ of
Section~\ref{ssec:eigenbasis}, in which $u=(e^{-i\alpha}\sqrt p,e^{i\alpha}\sqrt q)$
by \eqref{eq:unorm} and $R=\operatorname{diag}(e^{2i\alpha},e^{-2i\alpha})$.

\emph{Symmetric position.} Apply the unitary map
$\operatorname{diag}(e^{-i(\beta-\alpha)},e^{i(\beta-\alpha)})$.
By Lemma~\ref{lem:cap}(b), the two transformed caps are given by
\[
 \left|a-b\left(e^{\pm i\beta}\sqrt p\,z_+
             +e^{\mp i\beta}\sqrt q\,z_-\right)\right|<1 .
\]
Complex conjugation of $z_+,z_-$ exchanges these inequalities.
If $z$ lies in both caps, so does $\bar z$. Convexity then gives
a common point $(z+\bar z)/2$ with real coordinates. Thus the two
caps meet if and only if they have a common point with
$(z_+,z_-)=(x,y)\in\R^2$.

\emph{Restriction to the real plane.} At such a point the two
expressions inside the absolute values are complex conjugates.
Put
\[
 \phi_\beta(x,y)=\cos\beta\,(\sqrt p\,x+\sqrt q\,y)+i\sin\beta\,(\sqrt
 p\,x-\sqrt q\,y).
\]
Both cap conditions therefore reduce to $|a-b\,\phi_\beta(x,y)|<1$, and
$E_\beta=\phi_\beta(\{x^2+y^2\le1\})$. The points of $\B$ have
$x^2+y^2<1$, whereas $E_\beta$ is the image of the closed disc; this
is harmless, because $\phi_\beta$ is continuous and $\mathbb D_a$ is
open: if $b\phi_\beta(x,y)\in\mathbb D_a$ for some $x^2+y^2\le1$, then
also for some $x^2+y^2<1$. Hence the caps meet if and only if $bE_\beta$
meets $\mathbb D_a$ (Figures~\ref{fig:ellipse} and~\ref{fig:tilted}). The
same argument with closed sets gives (b).
\end{proof}

\begin{lemma}[separating lines]\label{lem:lines}
For $\beta\in(0,\pi/2]$ and $\xi\in\R$ put
\[
 H_\beta(\xi)=\sqrt{1+\xi^2\cot^2\beta}
 +b\cos\beta\,\sqrt{p(1-\xi)^2+q(1+\xi)^2}.
\]
Then
\begin{enumerate}[label=\textup{(\alph*)},nosep]
\item $bE_\beta\cap\mathbb D_a=\varnothing$ if and only if $H_\beta(\xi)\le a$
for some $\xi$;
\item $bE_\beta\cap\overline{\mathbb D}_a=\varnothing$ if and only if
$H_\beta(\xi)<a$ for some $\xi$;
\item for each fixed $\xi$ the function $\beta\mapsto H_\beta(\xi)$ is
nonincreasing on $(0,\pi/2]$.
\end{enumerate}
If $\beta<\pi/2$ and $H_\beta(\xi)\le a$, then the line
$\Re\zeta-\mu\Im\zeta=a-\sqrt{1+\mu^2}$ with $\mu=\xi\cot\beta$
separates $bE_\beta$ from $\mathbb D_a$.
\end{lemma}

\begin{proof}
\emph{Separation.} Suppose $bE_\beta\cap\mathbb
D_a=\varnothing$. Let $\zeta_*$ be the point of the compact convex set
$bE_\beta$ nearest to $a$ and $\gamma=a-\zeta_*$, so $|\gamma|\ge1$.
Since $bE_\beta$ is convex, $\Re(\bar\gamma\zeta)\le\Re(\bar\gamma\zeta_*)$
for $\zeta\in bE_\beta$. For $\zeta=a+\zeta'$ with $|\zeta'|<1$ we get
$\Re(\bar\gamma\zeta)>\Re(\bar\gamma\zeta_*)+|\gamma|^2-|\gamma|\ge\Re(\bar\gamma
\zeta_*)$. So the line $\Re(\bar\gamma\zeta)=\Re(\bar\gamma\zeta_*)$ separates
$bE_\beta$ from $\mathbb D_a$. If $bE_\beta$ misses even
$\overline{\mathbb D}_a$, then $|\gamma|>1$ and the same computation
with $|\zeta'|\le1$ gives a strict separation. Taking $\zeta=0\in bE_\beta$ and
$\zeta=a\in\mathbb D_a$ gives $a\Re\gamma>0$, so we may scale $\gamma$ to
$1-i\mu$ with $\mu\in\R$; then $\Re(\bar\gamma\zeta)=\Re\zeta-\mu\Im\zeta$.

\emph{Support functions.} The infimum of $\Re\zeta-\mu\Im\zeta$
over $\mathbb D_a$ is
$a-\sqrt{1+\mu^2}$, attained on $\overline{\mathbb D}_a$, and by the
Cauchy--Schwarz inequality its maximum over $bE_\beta$ is
\[
 b\sqrt{p(\cos\beta-\mu\sin\beta)^2+q(\cos\beta+\mu\sin\beta)^2}.
\]
Hence $bE_\beta\cap\mathbb D_a=\varnothing$ if and only if this maximum is
at most $a-\sqrt{1+\mu^2}$ for some $\mu$, and
$bE_\beta\cap\overline{\mathbb D}_a=\varnothing$ if and only if it is
less than $a-\sqrt{1+\mu^2}$ for some $\mu$. If $\beta<\pi/2$,
substitute $\mu=\xi\cot\beta$: it is chosen so that
$\cos\beta-\mu\sin\beta=(1-\xi)\cos\beta$ and
$\cos\beta+\mu\sin\beta=(1+\xi)\cos\beta$, which gives (a) and (b). If
$\beta=\pi/2$, then $E_\beta$ lies on the imaginary axis, at distance
$a>1$ from $a$, and $H_{\pi/2}(\xi)=1<a$ for every $\xi$.

\emph{Monotonicity.} Both terms of $H_\beta(\xi)$ are nonincreasing
in $\beta\in(0,\pi/2]$ for fixed $\xi$. Thus the same value of $\xi$
works for every larger angle in this interval.
\end{proof}

\begin{cor}[one line for many rotations]\label{cor:manyrot}
Let $1\le j\le n/2$. If $H_{j\alpha}(\xi)\le a$ for some $\xi$, then
$D\cap R^kD=\varnothing$ for all $k$ with $j\le k\le n-j$; if
$H_{j\alpha}(\xi)<a$, then $\overline D\cap R^k\overline D=\varnothing$ for
these $k$. In particular, if $D\cap RD=\varnothing$, then
$D\cap R^kD=\varnothing$ for $1\le k\le n-1$.
\end{cor}

\begin{proof}
For $j\le k\le n-j$ we have $j\alpha\le\min(k,n-k)\alpha\le\pi/2$, so
$H_{\min(k,n-k)\alpha}(\xi)\le H_{j\alpha}(\xi)$ by
Lemma~\ref{lem:lines}(c). Apply Lemmas~\ref{lem:lines} and~\ref{lem:plane}.
The last assertion is the case $j=1$, since by
Lemmas~\ref{lem:plane}(a) and~\ref{lem:lines}(a) the condition $D\cap
RD=\varnothing$ means $H_\alpha(\xi)\le a$ for some $\xi$.
\end{proof}

\subsubsection{The separating line with parameter
\texorpdfstring{$\xi=p-q$}{xi=p-q}}\label{ssec:threelines}
For $R$ and $R^2$ we choose $\xi=p-q$. This choice minimises
$p(1-\xi)^2+q(1+\xi)^2$.

\begin{lemma}[the separating line with parameter $\xi=p-q$]\label{lem:bound}
Let $n\ge3$ and $\alpha\le\theta\le\pi$. Then
\begin{equation}\label{eq:Halpha}
H_\alpha(p-q)=\frac{2\omega\sqrt{1-\omega^2}}{s}+a-\frac{4\omega^2+3\omega+%
1}{1+\omega}.
\end{equation}
Consequently $H_\alpha(p-q)\le a$ if and only if
\begin{equation}\label{eq:suffu}
 \delta\,(4\omega^2+3\omega+1)^2\ \ge\ 2\omega^2(1+\omega)^2 .
\end{equation}
\end{lemma}

\begin{proof}
For $\xi=p-q$ the supporting line of $bE_\alpha$ meets the ellipse
on the real axis (Figure~\ref{fig:tilted}). Since $p+q=1$, we
have $p(1-\xi)^2+q(1+\xi)^2=4pq(p+q)=4pq$ and $\xi^2=1-4pq$. By
\eqref{eq:product} and \eqref{eq:dict}, the two terms of $H_\alpha(p-q)$
are
\begin{equation}\label{eq:twoterms}
 \sqrt{1+\xi^2\cot^2\alpha}=\frac{\sqrt{1-4pqc^2}}s
 =\frac{2r}{s\,(1+r^2)}=\frac{2\omega\sqrt{1-\omega^2}}{s},\qquad
 \Xi:=2bc\sqrt{pq}=\frac{2r(r^2-1)}{\sqrt{1+r^2}} .
\end{equation}
With $1-\omega^2=1/(1+r^2)$ and $r^2-1=(2\omega^2-1)/(1-\omega^2)$,
\begin{equation}\label{eq:aminusE}
 a-\Xi=3+2(r^2-1)(1-\omega)
 =3+\frac{2(2\omega^2-1)}{1+\omega}=\frac{4\omega^2+3\omega+1}{1+\omega},
\end{equation}
which is \eqref{eq:Halpha}. Both sides of the inequality
$2\omega\sqrt{1-\omega^2}/s\le(4\omega^2+3\omega+1)/(1+\omega)$ are
positive; squaring and using $s^2=2\delta(1-\omega^2)$ from
\eqref{eq:dict} gives \eqref{eq:suffu}.
\end{proof}

\begin{cor}\label{prop:bound}
Let $n\ge3$ and $\alpha\le\theta\le\pi$. Inequality \eqref{eq:suffu} holds
in each of the following cases:
\begin{enumerate}[label=\textup{(\alph*)},leftmargin=*]
\item $3s\ge1$, that is, $n\le9$ \textup{(}Lemma~\ref{lem:numbers}\textup{)};
\item $\delta\ge\frac18$, that is, $c\cos\theta\le\frac78$.
\end{enumerate}
In both cases $D\cap fD=\varnothing$ for every $f\in F\setminus\{1\}$, and
$\rho_\theta$ is a discrete embedding.
\end{cor}

\begin{proof}
We use the notation of the proof of Lemma~\ref{lem:bound}.
(a) Since $\theta\ge\alpha$, we have $r\ge1$, so $a-\Xi\ge3$ by
\eqref{eq:aminusE}. Since $2r\le1+r^2$, the first term
in \eqref{eq:twoterms} is at most $1/s\le3$.

(b) Since $0<\omega<1$ we have $4\omega^2+3\omega+1\ge4\omega(1+\omega)$.
Hence, if $\delta\ge1/8$, the left-hand side of~\eqref{eq:suffu} is at
least $16\omega^2(1+\omega)^2/8=2\omega^2(1+\omega)^2$.

In both cases $D\cap R^kD=\varnothing$ for $1\le k\le n-1$ by
Corollary~\ref{cor:manyrot}, $D\cap fD=\varnothing$ for all reflections
$f\in F$ by Corollary~\ref{cor:refl}(a), and Corollary~\ref{lem:ping}
applies.
\end{proof}

\begin{prop}[the separating line with parameter $\xi=p-q$ for
$R^2$]\label{prop:second}
Let $n\ge10$ and $\alpha<\theta\le\pi$ with $c\cos\theta<61/64$. Then
$H_{2\alpha}(p-q)<a$. Consequently $\overline D\cap R^k\overline
D=\varnothing$ for $2\le k\le n-2$.
\end{prop}

Lemma~\ref{lem:6164} gives the hypothesis on all of $[\theta_B,\pi]$.
Thus the nonadjacent rotations separate the closed caps even where
the adjacent ones fail to do so. We shall use this fact in the proof
of the wedge criterion.

\begin{proof}
We show that, with $\upsilon_0=S/\delta\in(0,1)$, the first term of
$H_{2\alpha}(p-q)$ is less than $4-\upsilon_0$ and the second is at most
$a-(4-\upsilon_0)$. Then $H_{2\alpha}(p-q)<a$, and
Corollary~\ref{cor:manyrot} with $j=2$ gives the conclusion.

As in the proof of Lemma~\ref{lem:bound},
$p(1-\xi)^2+q(1+\xi)^2=4pq$ for $\xi=p-q$, so
\begin{equation}\label{eq:H2alpha}
H_{2\alpha}(p-q)=\sqrt{1+(p-q)^2\cot^22\alpha}+\frac{\cos2\alpha}{c}\,\Xi,
\end{equation}
with $\Xi$ as in \eqref{eq:twoterms}. Since $\theta>\alpha$, we have
$\delta>S$, so $\upsilon_0<1$; and $c\cos\theta<61/64$ gives
$\delta>3/64$.

\emph{The second term.} As $n\ge10$, we have $0<\cos2\alpha=2c^2-1\le c$,
so this term is at most $\Xi$. By \eqref{eq:aminusE},
$a-\Xi=(4\omega^2+3\omega+1)/(1+\omega)$, and
\[
 \frac{4\omega^2+3\omega+1}{1+\omega}-\bigl(2+2\omega^2\bigr)=\frac{(1-%
 \omega)(2\omega^2-1)}{1+\omega}\ \ge0,
\]
since $\omega^2\ge1/2$. As $2\omega^2-1=1-\upsilon_0$ by \eqref{eq:dict},
we obtain
\[
 a-\frac{\cos2\alpha}{c}\,\Xi\ \ge\ a-\Xi\ \ge\ 4-\upsilon_0\ >\ 3 .
\]

\emph{The first term.} By \eqref{eq:product},
$(p-q)^2=S\sin^2\theta/\delta^2$. Since
$\cot^22\alpha=\cos^22\alpha/(4Sc^2)\le1/(4S)$, it follows that
$(p-q)^2\cot^22\alpha\le\sin^2\theta/(4\delta^2)$. By \eqref{eq:dict},
\[
 \frac{\sin^2\theta}{4\delta^2}=\frac{2-\upsilon_0-\delta}{4c^2\delta}
 <6(2-\upsilon_0).
\]
Indeed $c^2>8/9$ because $3s<1$ (Lemma~\ref{lem:numbers}), and
$\delta>3/64$, so $4c^2\delta>1/6$. Finally
\[
 (4-\upsilon_0)^2-\{1+6(2-\upsilon_0)\}=2+(1-\upsilon_0)^2>0 .
\]
Thus the first term in \eqref{eq:H2alpha} is less than $4-\upsilon_0$.
\end{proof}

At $\theta_B$, the separation just proved coexists with
$D\cap RD\ne\varnothing$ \cite[Proposition~2.5]{Note}.

\subsubsection{A cone containing the cap}\label{ssec:cone}
For $\theta>\alpha$ put
\begin{equation}\label{eq:kappa}
 \kappa_D=\frac{\sqrt p+r\sqrt q}{r\sqrt p-\sqrt q}
 =\frac{(r^2-1)/(2c)+r}{\,r^2-(1-\cos(\theta-\alpha))/s^2\,}
\end{equation}
and define the \emph{cones}
\[
 \Vc_\pm=\{z\in\B:\ |z_\pm|>\kappa_D\,|z_\mp|\},
\]
where $z_\pm=\hp z{\nu_\pm}$ as in Section~\ref{ssec:eigenbasis}. The
denominator in \eqref{eq:kappa} is positive, since $r>1$ and $p\ge q$, and
the two expressions agree: multiply numerator and denominator of the first
by $r\sqrt p+\sqrt q$ and use \eqref{eq:pq}, \eqref{eq:product}. The
cones depend only on the moduli $|z_\pm|$.

For nonzero $x,y\in\C^2$ let
$\angle(x,y)=\arccos\bigl(|\hp xy|/(\|x\|\,\|y\|)\bigr)\in[0,\pi/2]$ be the
Hermitian angle, which is the Fubini--Study distance of the complex lines
$\C x$ and $\C y$; it satisfies the triangle inequality.

\begin{lemma}\label{lem:cone}
Let $\theta>\alpha$, $\chi_1=\arctan(1/r)\in(0,\pi/4)$ and
$\chi_0=\angle(u,\nu_+)=\arctan\sqrt{q/p}\in(0,\pi/4]$. Then
$\kappa_D=\tan(\chi_0+\chi_1)>1$, and every $z\in\overline D$ satisfies
$|z_-|\le\kappa_D|z_+|$. In other words, $\overline D$ does not meet the
cone $\Vc_-$, and $\kappa_D$ is the smallest constant with this property.
\end{lemma}

\begin{proof}
The addition formula for the tangent gives
$\tan(\chi_0+\chi_1)=(\sqrt{q/p}+1/r)/(1-\sqrt{q/p}/r)$, which is
\eqref{eq:kappa}. Let $z\in\overline D$. By Lemma~\ref{lem:cap}(c),
$|\hp zu|\ge\omega\ge\omega\|z\|$, so $\angle(z,u)\le\arccos\omega=\chi_1$.
The triangle inequality gives $\angle(z,\nu_+)\le\chi_1+\chi_0<\pi/2$, and
$\tan\angle(z,\nu_+)=|z_-|/|z_+|$. Equality is attained at the ideal point
$z=e^{-i\alpha}\cos(\chi_0+\chi_1)\nu_++e^{i\alpha}\sin(\chi_0+\chi_1)\nu_-$
of $\overline D$, for which $\hp zu=\cos\chi_1=\omega$ by
\eqref{eq:unorm}. Finally
$\tan(\chi_0+\chi_1)>1$ means $r(\sqrt p-\sqrt q)<\sqrt p+\sqrt q$;
squaring and using $2\sqrt{pq}\,(1+r^2)=(r^2-1)/c$ from \eqref{eq:product},
this is $c<1$.
\end{proof}

A reflection $f\in F$ satisfies $fRf^{-1}=R^{-1}$, so it exchanges the
eigenlines of $\nu_+$ and $\nu_-$, and $f\Vc_\pm=\Vc_\mp$. Since
$\kappa_D>1$, the two cones are disjoint. This is how the reflections are
controlled in Section~\ref{sec:wedge}.

\subsection{The orders \texorpdfstring{$3\le n\le9$}{3<=n<=9}}\label{sec:small}
We now prove Theorem~\ref{thm:main} for $n\le9$ and
Proposition~\ref{thm:critical}.

\begin{proof}[Proof of Theorem~\ref{thm:main} for $3\le n\le9$]
Lemma~\ref{lem:easy} gives (i)$\Rightarrow$(ii). If $W_A$ is
nonelliptic, Proposition~\ref{prop:Jfk} gives $\theta\ge\alpha$,
proving (ii)$\Rightarrow$(iii). Conversely, $3\sin\alpha>1$ by
Lemma~\ref{lem:numbers}, so Corollary~\ref{prop:bound}(a) gives a
discrete embedding for every $\theta\ge\alpha$. At $\theta=\alpha$,
Propositions~\ref{prop:Jfk} and~\ref{prop:WB} show that $W_A$ is
unipotent and $W_B$ is loxodromic.
\end{proof}

\begin{proof}[Proof of Proposition~\ref{thm:critical}]
By Proposition~\ref{prop:Jfk} each $Jf_k$ is unipotent at
$\theta=\alpha$, so $\fp_k$ is defined. By Theorem~\ref{thm:main},
$\rho_\alpha$ is a discrete embedding; we identify $\Delta_n$ with
$\Gamma$ through it, and denote the element of $\Dih_n$ corresponding to
$f_k$ by the same letter.

(i) By Corollary~\ref{cor:refl}(b), $|\ip N{M_k}|=1$ for every $k$, so by
Lemma~\ref{lem:refl}(c), $\overline D\cap f_k\overline D$ is the common
ideal point of the mirrors of $J$ and $f_k$, which is the fixed point
$\fp_k$ of the parabolic element $Jf_k$. Now let $f=R^k$ with $1\le
k\le n-1$. At $\theta=\alpha$ we have $a=3$ and $(p,q)=(1,0)$. Then
$H_\alpha(1)=\sqrt{1+\cot^2\alpha}=1/\sin\alpha$, which is less than $3$
by Lemma~\ref{lem:numbers}. By Corollary~\ref{cor:manyrot},
$\overline D\cap R^k\overline D=\varnothing$.

(ii) We show that an identification of two fixed points would force
nonzero powers of the corresponding words to be conjugate.
Let $k\ne l$, and suppose that $\gamma\fp_l=\fp_k$ for some
$\gamma\in\Gamma$. Put $\gamma'=\gamma\,(Jf_l)\,\gamma^{-1}$. The lifts of
$Jf_k$ and $\gamma'$ to $\mathrm{SU}(2,1)$ fixed in
Section~\ref{ssec:conventions} have all eigenvalues equal to $1$
(Proposition~\ref{prop:Jfk}). Hence they fix any null vector
$\widehat{\fp}_k$ representing $\fp_k$ and preserve the flag
$\C\widehat{\fp}_k\subset\widehat{\fp}_k^\perp\subset\C^3$.
In a basis adapted to this flag both are upper unitriangular (all diagonal
entries equal to $1$). Such $3\times3$ matrices form a $2$-step nilpotent
group, so $H=\langle Jf_k,\gamma'\rangle$ is nilpotent. It is infinite,
since
$Jf_k$ corresponds to the cyclically reduced word $\varepsilon_1f_k$ of
length two. By Lemma~\ref{lem:nilpotent}, $H$ is infinite cyclic, with a
generator $\gamma_0$, and $Jf_k=\gamma_0^{j_1}$, $\gamma'=\gamma_0^{j_2}$
with $j_1,j_2\ne0$. Hence $(Jf_k)^{j_2}=\gamma'^{\,j_1}$, and
$(\varepsilon_1f_k)^{j_2}$ is conjugate in $\Delta_n$ to
$(\varepsilon_1f_l)^{j_1}$.

Both words are cyclically reduced of length at least two. By
Section~\ref{ssec:group}, one is a cyclic permutation of the other. Every
cyclic permutation of a nonzero power of $\varepsilon_1f_k$ is an
alternating word in $\varepsilon_1$ and $f_k$ (since $\varepsilon_1$ and
$f_k$ are involutions, $(\varepsilon_1f_k)^{-1}=f_k\varepsilon_1$), so it
does not involve $f_l$. This contradiction shows that $\fp_k$ and $\fp_l$ lie in different
orbits of $\Gamma$. Finally, an element conjugating $Jf_l$ or its inverse
to $Jf_k$ would map $\fp_l$ to $\fp_k$.
\end{proof}

\section{The wedge}\label{part:wedge}

Throughout this section we assume, unless otherwise stated, that
\[
 n\ge10\qquad\text{and}\qquad \theta_B<\theta\le\pi .
\]
Then $g=RJ$ is loxodromic (Theorem~\ref{thm:endpoint}).

\subsection{The wedge construction}\label{sec:wedge}
We use the fixed points of $g$ to construct a
bisector through $P$. The region between this bisector and its
$R^{-1}$-translate plays the role of the strip in~\cite{Comp}.
We keep the cap $D$ of Section~\ref{sec:vertex}.

\subsubsection{A symmetry}
The triangle of mirrors is isosceles: an antiholomorphic symmetry
exchanges the mirrors of $I_0$ and $I_2$ and preserves the mirror of $J$.
An antiunitary map is a conjugate-linear isometry of the Hermitian form,
in the sense that $\ip{\sigma x}{\sigma y}=\overline{\ip xy}$.

\begin{lemma}[Symmetry]\label{lem:sigma}
There is an antiunitary involution $\sigma$ of $\C^{2,1}$ such that
\[
 \sigma I_0\sigma=I_2,\qquad \sigma J\sigma=J,\qquad
 \sigma P=P,\qquad \sigma R\sigma=R^{-1}.
\]
The map $\iota=R\sigma$ is an antiunitary involution fixing $P$, and
$\iota g\iota=g^{-1}$. Moreover $\sigma=\iota R$.
\end{lemma}

\begin{proof}
By \eqref{eq:normal}, the vectors $N_0,N_2,N$ form a basis of $\C^3$
and
\[
 \ip{N_0}{N_2}=c,\qquad \ip{N_0}{N}=1,\qquad \ip{N_2}{N}=e^{i\theta}.
\]
Let $\sigma$ be the conjugate-linear map with
$\sigma N_0=e^{-i\theta}N_2$, $\sigma N_2=e^{-i\theta}N_0$ and
$\sigma N=N$. Then
$\ip{\sigma N_0}{\sigma N_2}=\ip{N_2}{N_0}=c$,
$\ip{\sigma N_0}{\sigma N}=e^{-i\theta}\ip{N_2}{N}=1$ and
$\ip{\sigma N_2}{\sigma N}=e^{-i\theta}\ip{N_0}{N}=e^{-i\theta}$. These are
the complex conjugates of the three products above, and $\sigma$
preserves the three norms. Hence $\sigma$ is antiunitary. It is an
involution, since
$\sigma^2N_0=\sigma(e^{-i\theta}N_2)=e^{i\theta}e^{-i\theta}N_0=N_0$,
and similarly for $N_2$ and $N$. The identities for $I_0$, $I_2$ and
$J$ follow from $\sigma I_M\sigma^{-1}=I_{\sigma M}$, and then
$\sigma R\sigma=I_0I_2=R^{-1}$. The plane $P^\perp$ is spanned by $N_0$
and $N_2$ and is preserved by $\sigma$, so $\sigma$ fixes the point
$P$.

Next $\iota^2=R(\sigma R\sigma)=RR^{-1}=1$, and $\iota$ fixes $P$ because
$R$ and $\sigma$ do. Since $\sigma(RJR)\sigma=R^{-1}JR^{-1}$,
\[
 \iota g\iota=R\,\sigma(RJR)\sigma=JR^{-1}=g^{-1}.
\]
Finally $\iota R\iota=R\,(\sigma R^2\sigma)=R^{-1}$, so
$\iota R=R^{-1}\iota=\sigma$.
\end{proof}

\begin{lemma}[the symmetries in coordinates]\label{lem:sigmacoords}
In the coordinates \eqref{eq:Ncoords} of Section~\ref{ssec:eigenbasis},
$\iota(v)=\bar v$ and $\sigma(v)=R^{-1}\bar v$ for every $v\in\C^{2,1}$.
\end{lemma}

\begin{proof}
By \eqref{eq:Ncoords}, $\overline N=RN$. The map $\sigma'(v)=R^{-1}\bar v$
is antiunitary, fixes $N$, and satisfies $\sigma'R\sigma'=R^{-1}$. So
$\sigma'\sigma$ is unitary, commutes with $R$ and fixes $N$. As $R$ has
three distinct eigenvalues, $\sigma'\sigma$ is diagonal, and as no
coordinate of $N$ vanishes (here $\theta\neq\alpha$, so $q>0$),
$\sigma'\sigma=1$. Hence $\sigma=\sigma'$ and $\iota=R\sigma$ is complex
conjugation.
\end{proof}

\subsubsection{The wall through the finite vertex}\label{sec:wall}
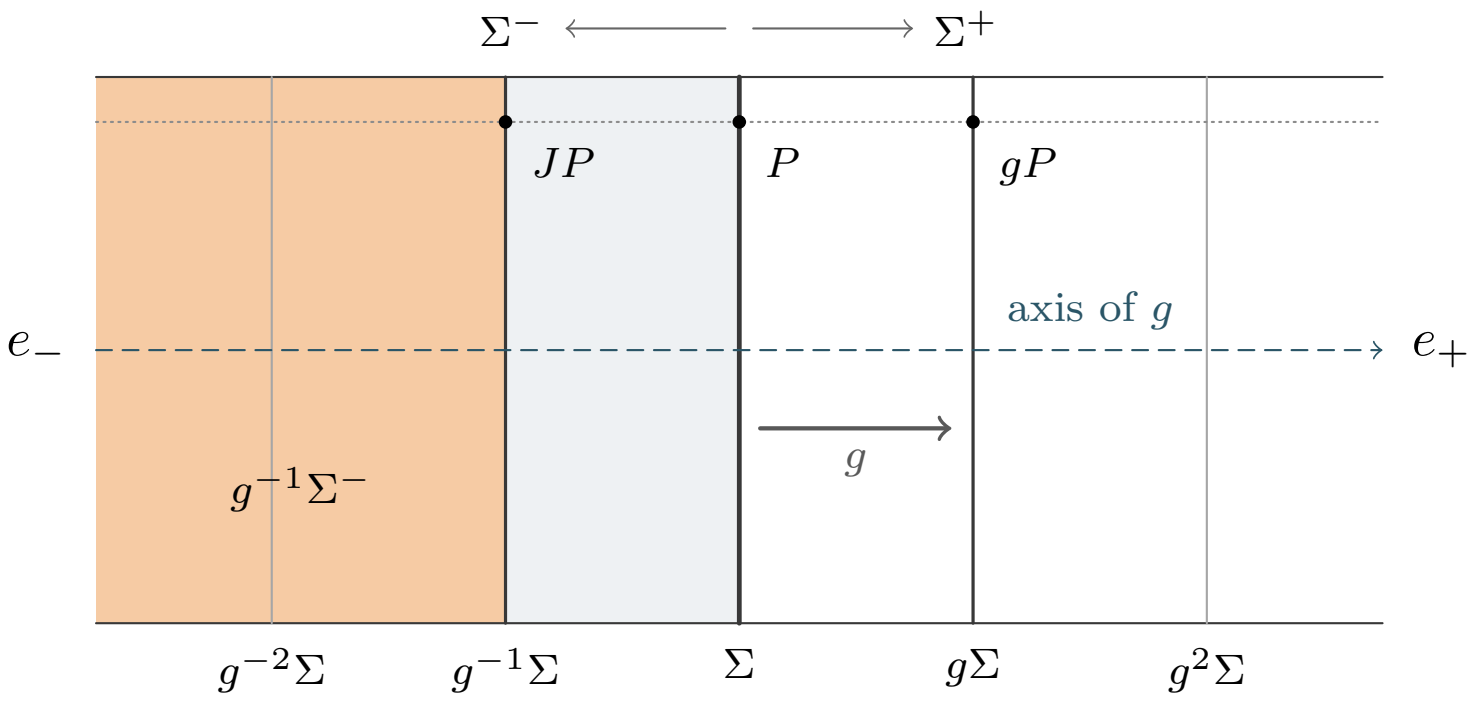
\begin{figure}[htbp]
\centering
\definecolor{capfill}{RGB}{236,140,52}
\begin{tikzpicture}[font=\small,line cap=round,line
join=round,x=1.15cm,y=1.15cm]
  \fill[capink!8] (-3.7,-1.5708) rectangle (0,1.5708);
  \fill[capfill!45] (-3.7,-1.5708) rectangle (-1.3446,1.5708);
  \draw[wallink,thin] (-3.7,1.5708) -- (3.7,1.5708);
  \draw[wallink,thin] (-3.7,-1.5708) -- (3.7,-1.5708);
  \foreach \k/\w/\c in
  {-2/0.4pt/black!35,-1/0.6pt/wallink,0/0.9pt/wallink,1/0.6pt/wallink,%
  2/0.4pt/black!35}{
    \draw[\c,line width=\w] ({1.3446*\k},-1.5708) -- ({1.3446*\k},1.5708);}
  \draw[capink,densely dashed,->] (-3.7,0) -- (3.7,0);
  \node[font=\scriptsize,capink,above] at (2.02,0) {axis of $g$};
  \draw[black!45,densely dotted] (-3.7,1.3123) -- (3.7,1.3123);
  \node[left] at (-3.75,0) {$e_-$};
  \node[right] at (3.75,0) {$e_+$};
  \node[circle,fill,inner sep=0.9pt,label={[font=\scriptsize]below
  right:{$JP$}}] at (-1.3446,1.3123) {};
  \node[circle,fill,inner sep=0.9pt,label={[font=\scriptsize]below right:{$P$}}]
  at (0,1.3123) {};
  \node[circle,fill,inner sep=0.9pt,label={[font=\scriptsize]below
  right:{$gP$}}] at (1.3446,1.3123) {};
  \draw[->,thick,black!65] (0.12,-0.45) -- (1.22,-0.45)
  node[midway,below,font=\scriptsize] {$g$};
  \node[font=\scriptsize] at (-2.52,-0.8) {$g^{-1}\Sigma^-$};
  \draw[black!60,<-] (-1.0,1.85) -- (-0.08,1.85);
  \draw[black!60,->] (0.08,1.85) -- (1.0,1.85);
  \node[font=\scriptsize,left] at (-1.0,1.85) {$\Sigma^-$};
  \node[font=\scriptsize,right] at (1.0,1.85) {$\Sigma^+$};
  \foreach \k/\t in
  {-2/{g^{-2}\Sigma},-1/{g^{-1}\Sigma},0/{\Sigma},1/{g\Sigma},2/{g^{2}\Sigma}}{
    \node[font=\scriptsize,below] at ({1.3446*\k},-1.6) {$\t$};}
\end{tikzpicture}
\caption{The wall $\Sigma$ in the orthogonal projection to the complex
line $C_g$ through the fixed points of $g$, computed for $n=10$ and
$\theta=0.4$. The picture is the same for every $\theta>\theta_B$, but the
walls move together as $\theta\downarrow\theta_B$.
The line $C_g$ is drawn in the band model: the fixed points
$e_-$ and $e_+$ are the two ends, the axis of $g$ is dashed, and $g$
acts as a horizontal translation. The walls $g^k\Sigma$ project to the
vertical geodesics perpendicular to the axis, and $g$ moves each of them
to the next (Lemma~\ref{lem:wall}(b)). The shaded half-band left of
$\Sigma$ is the side $\Sigma^-$; its darker part (orange) is the
half-space $g^{-1}\Sigma^-\subset\Sigma^-$, the side of $g^{-1}\Sigma$ at
the repelling end. The projections of $JP=g^{-1}P$, $P$ and $gP=RJP$ lie
on consecutive walls at the same distance from the axis (dotted), which
gives $\Phi(J\widehat P)<0<\Phi(RJ\widehat P)$
(Lemma~\ref{lem:wall}(c)).}
\label{fig:wall}
\end{figure}

Let $\lambda$ be the eigenvalue of $g$ of modulus
$|\lambda|=e^\ell>1$. The other eigenvalues are $\bar\lambda^{-1}$
and $\bar\lambda/\lambda$. The attracting and repelling fixed points
span a complex geodesic $C_g$. Project $P$ orthogonally onto $C_g$
and draw the geodesic through its projection perpendicular to the
axis of $g$. The inverse image of this geodesic under projection is
our \emph{wall} $\Sigma$ (Figure~\ref{fig:wall}). We now find a
Hermitian form defining it.

For $\lambda_0\in\{\lambda,\bar\lambda^{-1}\}$ put
$e(\lambda_0)=(R+\lambda_0)^{-1}RN$. Here $R+\lambda_0$ is invertible and
$1+\lambda_0\ne0$, since $|\lambda_0|\ne1$. By the proof of
Lemma~\ref{lem:eigen}, $e(\lambda_0)$ spans the $\lambda_0$-eigenline of $g$, and
the eigenvector equation $(R+\lambda_0)e(\lambda_0)=2\ip{e(\lambda_0)}N\,RN$ gives the
first of the identities
\begin{equation}\label{eq:eN}
 \ip{e(\lambda_0)}N=\tfrac12,\qquad \ip{e(\lambda_0)}{\widehat P}=-\frac r{1+\lambda_0} ;
\end{equation}
the second holds because $R^*\widehat P=\widehat P$ and
$\ip{RN}{\widehat P}=\ip N{\widehat P}=-r$. We put
\begin{equation}\label{eq:epm}
 e_+=-\frac{1+\lambda}{r}\,e(\lambda),\qquad
 e_-=-\frac{1+\bar\lambda^{-1}}{r}\,e(\bar\lambda^{-1}),
\end{equation}
so that $\ip{e_\pm}{\widehat P}=1$. We call this the \emph{standard
normalisation}. Thus $e_+$ and $e_-$ are null eigenvectors of $g$ at its
attracting and repelling fixed points. By Lemma~\ref{lem:sigma},
$g\,\iota e_+=\iota g^{-1}e_+=\bar\lambda^{-1}\iota e_+$, and by
Lemma~\ref{lem:sigmacoords} $\ip{\iota e_+}{\widehat P}=\overline{\ip{e_+}{\widehat
P}}=1$, since $\widehat P=(0,0,1)$ is real. Hence $e_-=\iota e_+$.
For $v\in\C^{2,1}$ define the Hermitian forms
\[
 \Phi(v)=|\ip v{e_-}|^2-|\ip v{e_+}|^2,\qquad
 \Phi^+(v)=|\ip v{e_-}|^2+|\ip v{e_+}|^2 .
\]
The sign of $\Phi$ at a point of $\B$ is well defined.

\begin{lemma}[The wall]\label{lem:wall}
\begin{enumerate}
\item[\textup{(a)}] $\Phi(\widehat P)=0$,
$\Phi\circ\iota=-\Phi$ and $\Phi\circ\sigma=-\Phi\circ R$.
\item[\textup{(b)}] For every $v$,
$\Phi(g^{\pm1}v)=\cosh(2\ell)\,\Phi(v)\pm\sinh(2\ell)\,\Phi^+(v)$,
and $\Phi^+(v)>0$ if $\ip vv<0$.
\item[\textup{(c)}] $\Phi(J\widehat P)<0<\Phi(RJ\widehat P)$.
\end{enumerate}
\end{lemma}

\begin{proof}
(a) The first assertion holds because $|\ip{\widehat P}{e_\pm}|=1$. Since
$\iota$ is an antiunitary involution exchanging $e_+$ and $e_-$,
$|\ip{\iota v}{e_\mp}|=|\ip{\iota v}{\iota e_\pm}|=|\ip v{e_\pm}|$, which
gives $\Phi\circ\iota=-\Phi$. Then
$\Phi(\sigma v)=\Phi(\iota Rv)=-\Phi(Rv)$.

(b) Unitarity gives
$\ip{gv}{e_+}=\ip v{g^{-1}e_+}=\bar\lambda^{-1}\ip v{e_+}$ and
$\ip{gv}{e_-}=\lambda\ip v{e_-}$. Hence
$\Phi(gv)=e^{2\ell}|\ip v{e_-}|^2-e^{-2\ell}|\ip v{e_+}|^2$, which is
the stated formula. Replace $g$ by $g^{-1}$ for the other sign. The
orthogonal complement of the span of $e_+$ and $e_-$ is a positive
line, so a negative vector is not orthogonal to both.

(c) Since $R\widehat P=\widehat P$, we have $J\widehat P=g^{-1}\widehat P$
and $RJ\widehat P=g\widehat P$. Now apply (a) and (b).
\end{proof}

To see that $\Phi$ defines $\Sigma$, write $v=xe_++ye_-+v^\perp$
with $v^\perp$ orthogonal to both eigenvectors. Then
\[
 \Phi(v)=|\ip{e_+}{e_-}|^2(|x|^2-|y|^2).
\]
The projection of $[v]$ onto $C_g$ is $[xe_++ye_-]$. The equation
$|x|=|y|$ defines a geodesic perpendicular to the axis of $g$ in
$C_g$. By Lemma~\ref{lem:wall}(a) it contains the projection of $P$.
Thus $\Sigma=\{\Phi=0\}$, and $\Sigma$ contains the totally real
plane fixed by $\iota$. We write
\[
 \Sigma^\pm=\{\pm\Phi>0\}
\]
for the two sides of the wall. The closure of $\Sigma^+$ contains the
attracting fixed point of $g$, since $\Phi(e_+)=|\ip{e_+}{e_-}|^2>0$, and
$g\,\Sigma^+\subset\Sigma^+$ by Lemma~\ref{lem:wall}(b).

\subsubsection{The ping-pong domain}\label{ssec:regions}
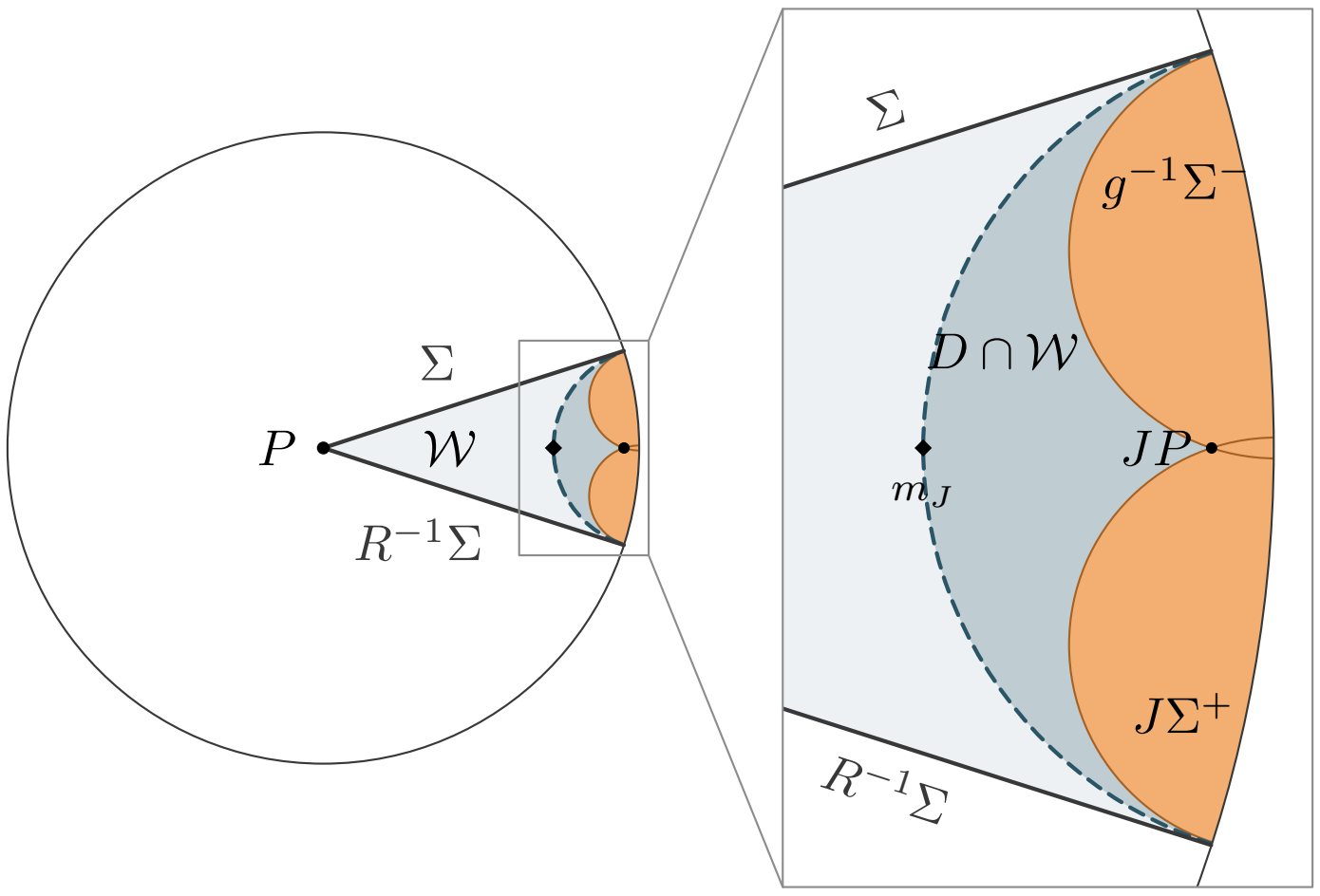
\begin{figure}[htbp]
\centering
\definecolor{capfill}{RGB}{236,140,52}
\def\Wregion{(0.0000,0.0000) -- (0.1586,0.0521) -- (0.3172,0.1039) --
(0.4758,0.1553) -- (0.6344,0.2064) -- (0.7930,0.2571) -- (0.9516,0.3075)
arc[start angle=17.907,end angle=-17.907,radius=1] -- (0.7930,-0.2571) --
(0.6344,-0.2064) -- (0.4758,-0.1553) -- (0.3172,-0.1039) -- (0.1586,-0.0521) --
(0.0000,0.0000) -- cycle}
\newcommand{\sliceregions}{%
  \begin{scope}
    \clip (0,0) circle (1);
    \fill[capink!8] \Wregion;
    \begin{scope}\clip \Wregion; \fill[capink!30] (1.0505,0) circle
    (0.3218);\end{scope}
    \fill[capfill!70] (1.0022,-0.1525) circle (0.1606);
    \fill[capfill!70] (1.0022,0.1525) circle (0.1606);
    \draw[capfill!70!black,thin] (1.0022,-0.1525) circle (0.1606);
    \draw[capfill!70!black,thin] (1.0022,0.1525) circle (0.1606);
    \draw[capink,thick,densely dashed] (1.0505,0) circle (0.3218);
  \end{scope}
  \draw[wallink,thick] (0.0000,0.0000) -- (0.1586,0.0521) -- (0.3172,0.1039) --
  (0.4758,0.1553) -- (0.6344,0.2064) -- (0.7930,0.2571) -- (0.9516,0.3075);
  \draw[wallink,thick] (0.0000,0.0000) -- (0.1586,-0.0521) -- (0.3172,-0.1039)
  -- (0.4758,-0.1553) -- (0.6344,-0.2064) -- (0.7930,-0.2571) --
  (0.9516,-0.3075);
  \draw[wallink,thin] (0,0) circle (1);
  \node[circle,fill,inner sep=0.8pt] at (0.9519,0) {};
  \node[diamond,fill=black,inner sep=0.9pt] at (0.7287,0) {};}
\begin{tikzpicture}[font=\small,line cap=round,line join=round]
  \begin{scope}[scale=2.2]
    \sliceregions
    \node[circle,fill,inner sep=0.9pt,label=left:{$P$}] at (0,0) {};
    \node[wallink] at (0.36,0.27) {$\Sigma$};
    \node[wallink] at (0.30,-0.29) {$R^{-1}\Sigma$};
    \node at (0.40,0) {$\mathcal W$};
    \draw[black!45,thin] (0.62,-0.34) rectangle (1.03,0.34);
  \end{scope}
  \draw[black!45,thin] (2.266,0.748) -- (3.2,3.06);
  \draw[black!45,thin] (2.266,-0.748) -- (3.2,-3.06);
  \begin{scope}[shift={(-2.38,0)},scale=9]
    \begin{scope}
      \clip (0.62,-0.34) rectangle (1.03,0.34);
      \sliceregions
    \end{scope}
    \draw[black!45,thin] (0.62,-0.34) rectangle (1.03,0.34);
    \node[left] at (0.9519,0) {$JP$};
    \node[below,font=\scriptsize] at (0.7287,-0.012) {$m_J$};
    \node at (0.79,0.075) {$D\cap\mathcal W$};
    \node at (0.925,0.205) {$g^{-1}\Sigma^-$};
    \node at (0.93,-0.205) {$J\Sigma^+$};
    \node[wallink,rotate=17.9] at (0.70,0.262) {$\Sigma$};
    \node[wallink,rotate=-17.9] at (0.70,-0.262) {$R^{-1}\Sigma$};
  \end{scope}
\end{tikzpicture}
\caption{The wedge at $n=10$, $\theta=0.335$, in the complex geodesic
through $P$ and $JP$. Here $\theta_B(10)<\theta<\theta_V(10)$ and
the caps $D$ and $RD$ overlap numerically \cite[Table~1]{Note}.
The right panel enlarges the boxed region. The walls bound the light
wedge $\mathcal W$. The dashed arc bounds $D$. The darker blue region
$D\cap\mathcal W$ and the two orange half-spaces in $\mathcal C$
together form $\mathcal U$ in this slice. The diamond marks the midpoint
$m_J$ of $P$ and $JP$, where the mirror of $J$ meets the slice.}
\label{fig:wedge}
\end{figure}

Both $\Sigma$ and $R^{-1}\Sigma$ pass through $P$. The signs of
$\Phi(v)$ and $\Phi(Rv)$ distinguish the open wedge $\mathcal W$
from the open region $\mathcal O$ outside it,
\begin{equation}\label{eq:regions}
\begin{aligned}
 \mathcal W&=\Sigma^-\cap R^{-1}\Sigma^+
            =\{v:\Phi(v)<0<\Phi(Rv)\},\\
 \mathcal O&=\Sigma^+\cup R^{-1}\Sigma^-
            =\{v:\Phi(v)>0\}\cup\{v:\Phi(Rv)<0\}.
\end{aligned}
\end{equation}
Put
\[
 \mathcal C=J\mathcal O=J\Sigma^+\cup g^{-1}\Sigma^- .
\]
Taking closures in $\B$ and using \eqref{eq:regions} gives
$\cl\mathcal C=J(\B\setminus\mathcal W)$.
The closure includes the points on the two bounding walls.
The second half-space in $\mathcal C$ faces the repelling fixed
point of $g$. We keep the part of $D$ inside the wedge and adjoin
these two open half-spaces. Our candidate for the set $X$ in
Lemma~\ref{lem:pingpong} is therefore
\[
 \mathcal U=(D\cap\mathcal W)\cup\mathcal C.
\]
Figure~\ref{fig:wedge} shows how the two half-spaces extend beyond
$D$ near the ideal boundary.

Symmetry will reduce the estimates on $\cl\mathcal C$ to estimates
on the single closed half-space
\[
 \mathcal H=g\{\Phi\ge0\}=\{v:\Phi(g^{-1}v)\ge0\}.
\]
It is bounded by $g\Sigma$ and excludes $P$ by Lemma~\ref{lem:wall}(c).
Recall also that $\Vc_-$ misses $\overline D$ (Lemma~\ref{lem:cone}).

\begin{lemma}\label{lem:regions}
\begin{enumerate}
\item[\textup{(a)}] $\sigma$ preserves each of $\mathcal W$, $\mathcal O$,
$\mathcal C$, $D$, $\mathcal U$ and $\Vc_\pm$, and
\[
\sigma(\{\Phi\ge0\})=\{\Phi\circ R\le0\}.
\]
\item[\textup{(b)}] $D\cap\mathcal W$ is an open neighbourhood of $JP$.
\item[\textup{(c)}] $J(\{\Phi\ge0\})\subset R^{-1}\Sigma^+$.
\end{enumerate}
\end{lemma}

\begin{proof}
(a) By Lemma~\ref{lem:wall}(a),
$\sigma(\{\pm\Phi>0\})=\{\pm\Phi\circ\sigma>0\}=R^{-1}\Sigma^\mp$,
and likewise with weak inequalities. Since
$\sigma R^{-1}\sigma=R$, also $\sigma(R^{-1}\Sigma^\pm)=\Sigma^\mp$.
So $\sigma$ exchanges the two sets in the definition of $\mathcal W$
and in that of $\mathcal O$. Since $\sigma$ commutes with $J$, it preserves
$\mathcal C$ and hence its closure. It fixes $P$ and $JP$ and is
antiunitary, so it preserves $D$. Since $\sigma R\sigma=R^{-1}$ and
$\sigma$ is conjugate-linear, $\sigma\nu_\pm$ is a unimodular multiple of
$\nu_\pm$, so $\sigma\Vc_\pm=\Vc_\pm$.

(b) $JP\in D$, and $JP\in\mathcal W$ by Lemma~\ref{lem:wall}(c).

(c) If $\ip vv<0$ and $\Phi(v)\ge0$, then $\Phi(gv)>0$ by
Lemma~\ref{lem:wall}(b), and $Jv=R^{-1}gv$.
\end{proof}

\subsubsection{The ping-pong conditions}

\begin{prop}[wedge construction]\label{thm:wedge}
Let $n\ge10$ and $\theta_B<\theta\le\pi$, with the regions
\eqref{eq:regions}. Assume that
\begin{enumerate}[label=\textup{(\roman*)},leftmargin=3em]
\item $\cl\mathcal C\subset\mathcal W$, that is, $J$ maps the complement
of the wedge into the wedge;
\item $\cl\mathcal C\subset\Vc_+$;
\item \textup{(WR)} for every $x\in\mathcal U$ and every $2\le k\le n-2$,
either $R^kx\in\mathcal O$ or $R^kx\notin\cl D\cup\cl\mathcal C$.
\end{enumerate}
Then $X=\mathcal U$ satisfies \textup{(P1)--(P3)} of
Lemma~\ref{lem:pingpong}, and $\rho_\theta$ is a discrete embedding.
\end{prop}

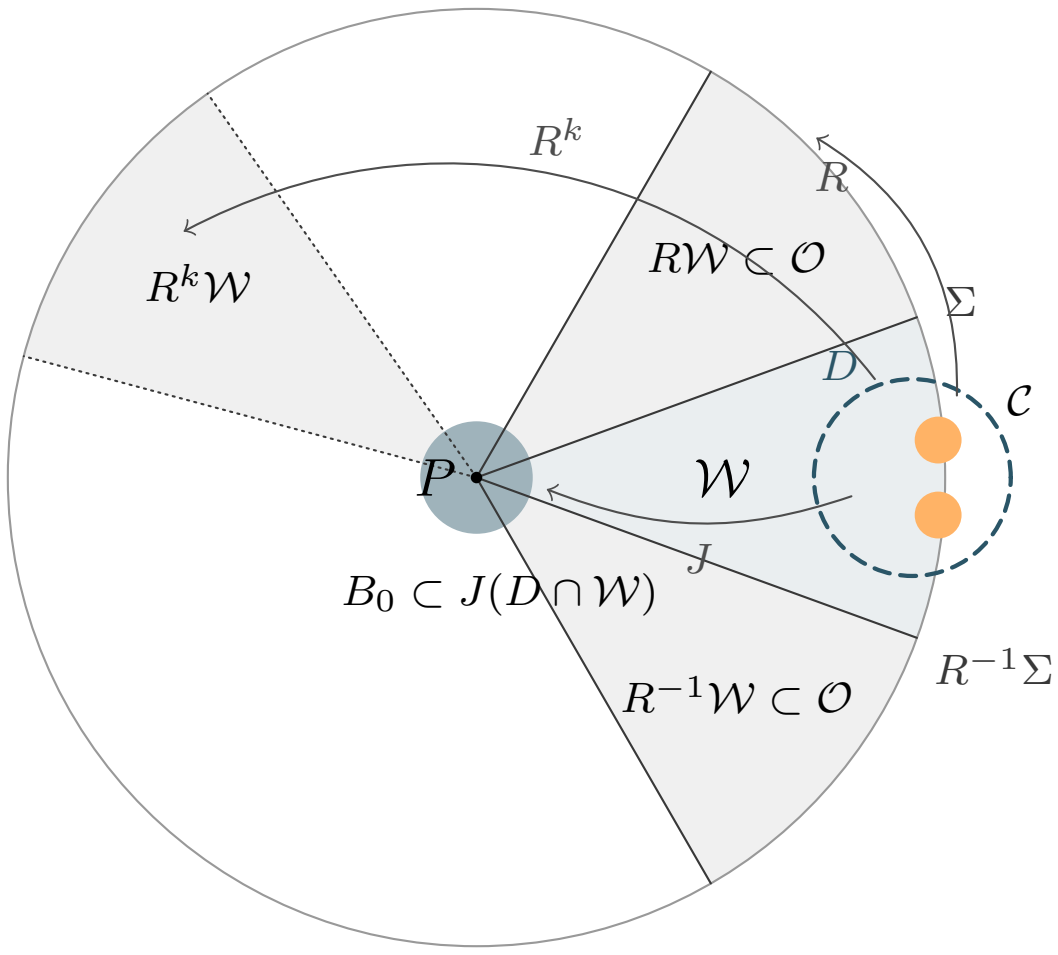
\begin{figure}[htbp]
\centering
\begin{tikzpicture}[font=\small,line cap=round,line join=round,scale=1.55]
  \fill[capink!10] (0,0) -- (-20:2) arc[start angle=-20,end angle=20,radius=2]
  -- cycle;
  \fill[black!6] (0,0) -- (20:2) arc[start angle=20,end angle=60,radius=2] --
  cycle;
  \fill[black!6] (0,0) -- (-60:2) arc[start angle=-60,end angle=-20,radius=2] --
  cycle;
  \fill[black!6] (0,0) -- (125:2) arc[start angle=125,end angle=165,radius=2] --
  cycle;
  \fill[capink!45] (0,0) circle (0.24);
  \draw[black!40] (0,0) circle (2);
  \foreach \a in {-60,-20,20,60}{\draw[wallink] (0,0) -- (\a:2);}
  \draw[wallink,densely dotted] (0,0) -- (125:2); \draw[wallink,densely dotted]
  (0,0) -- (165:2);
  \node[wallink,font=\scriptsize] at (20:2.2) {$\Sigma$};
  \node[wallink,font=\scriptsize] at (-20:2.35) {$R^{-1}\Sigma$};
  \node at (0:1.05) {$\mathcal W$};
  \node[font=\scriptsize] at (40:1.45) {$R\mathcal W\subset\mathcal O$};
  \node[font=\scriptsize] at (-40:1.45) {$R^{-1}\mathcal W\subset\mathcal O$};
  \node[font=\scriptsize] at (145:1.45) {$R^k\mathcal W$};
  \draw[capink,thick,densely dashed] (1.86,0) circle (0.42);
  \node[capink,font=\scriptsize] at (1.55,0.48) {$D$};
  \fill[orange!60] (1.97,0.16) circle (0.1); \fill[orange!60] (1.97,-0.16)
  circle (0.1);
  \node[font=\scriptsize] at (2.32,0.33) {$\mathcal C$};
  \node[font=\scriptsize] at (0.1,-0.5) {$B_0\subset J(D\cap\mathcal W)$};
  \fill (0,0) circle (0.7pt) node[left] {$P$};
  \draw[->,black!70] (1.6,-0.08) to[bend left=20] node[below,font=\scriptsize]
  {$J$} (0.3,-0.05);
  \draw[->,black!70] (2.05,0.35) to[bend right=30] node[pos=0.8,left,font=\scriptsize]
  {$R$} (1.45,1.45);
  \draw[->,black!70] (1.7,0.42) to[bend right=40] node[above,font=\scriptsize]
  {$R^k$} (-1.25,1.05);
\end{tikzpicture}
\caption{The wedge and its translates, drawn schematically.
Both adjacent translates lie in $\mathcal O\subset J\mathcal U$ by
definition. For the remaining rotations we must check (WR) at every
point of $\mathcal U$, including the points of $\mathcal C$, since
the curved walls need not separate all the translates. The set
$J(D\cap\mathcal W)=\B\setminus(\cl D\cup\cl\mathcal C)$ is the whole
complement of the cap and of $\mathcal C$; the shaded disc $B_0$ about
$P$ is the neighbourhood of $P$ inside it that enters condition (P2) of
Lemma~\ref{lem:pingpong}.}
\label{fig:schematic}
\end{figure}

The first two hypotheses are equivalent to (W1) and (W2), respectively
(Lemma~\ref{lem:wedgeforms} and Proposition~\ref{prop:W1meaning}).
The rotation condition (WR) concerns only nonadjacent rotations. In the
wedge criterion (Theorem~\ref{thm:wedgecrit}) we replace it by the
harmonic condition (W3) of Section~\ref{sec:rot2}.
Figure~\ref{fig:schematic} illustrates the distinction.

\begin{proof}[Proof of Proposition~\ref{thm:wedge}]
By hypothesis (i),
\[
 \mathcal C\subset\cl\mathcal C\subset\mathcal W .
\]
Thus $\mathcal U\subset\mathcal W$, $\mathcal U\subset D\cup\cl\mathcal C$
and $J\mathcal U=J(D\cap\mathcal W)\cup\mathcal O$.

\emph{Conditions \textup{(P1)} and \textup{(P2)}.}
Since $\mathcal U\subset\mathcal W$, it misses $\mathcal O$.
It also misses $J(D\cap\mathcal W)$. Indeed, $D\cap JD=\varnothing$
and
\[
 \mathcal C\cap J(D\cap\mathcal W)
 =J(\mathcal O\cap D\cap\mathcal W)=\varnothing.
\]
This proves (P1). By Lemma~\ref{lem:regions}(b), $D\cap\mathcal W$
contains a neighbourhood of $JP$, proving (P2).

\emph{Condition \textup{(P3)}.}
The two parts of $J\mathcal U$ give two ways to prove that a point
belongs to it. In fact
\[
 J\mathcal U=\mathcal O\cup
 \bigl(\B\setminus(\cl D\cup\cl\mathcal C)\bigr),
\]
since $JD=\B\setminus\cl D$ and
$J\mathcal W=\B\setminus\cl\mathcal C$. Fix $x\in\mathcal U$.

For the adjacent rotations we have $Rx\in\Sigma^+$ and
$R^{-1}x\in R^{-1}\Sigma^-$, both in $\mathcal O$. For the remaining
nontrivial rotations, (WR) puts $R^kx$ in one of the two sets above.

Now let $f\in F$ be a reflection. It exchanges $\Vc_+$ and $\Vc_-$.
If $x\in\mathcal C$, then $fx\in\Vc_-$ by (ii). This cone misses
both $\cl D$ and $\cl\mathcal C\subset\Vc_+$ by Lemma~\ref{lem:cone}.
If $x\in D\cap\mathcal W$, then $fx\notin\cl D$ because $fD$ is open
and disjoint from $D$ (Corollary~\ref{cor:refl}(a)). Also
$fD\cap\Vc_+=f(D\cap\Vc_-)=\varnothing$, so $fx\notin\cl\mathcal C$.
In either case $fx\in J\mathcal U$. This proves (P3), and
Lemma~\ref{lem:pingpong} gives the result.
\end{proof}
\begin{remark}[comparison with \cite{Comp}]\label{rem:dictionary}
In the ideal case~\cite{Comp}, the fixed points of $I_0I_1I_2$
determine a wall, and the parabolic element $I_0I_1$ translates it
to bound a strip. Here the fixed points of $g$ determine $\Sigma$,
the strip becomes $\mathcal W$, and the cap $D$ takes the place of
the Ford ball of the third reflection. Lemma~\ref{lem:pingpong} with
$X=\mathcal U$ serves the purpose of \cite[Thm.~3.1]{Comp}.

For reflections, the height estimate in \cite[Lemma~5.14]{Comp}
corresponds to (W2). The function
$\log|\ip v{\nu_+}/\ip v{\nu_-}|$ plays the role of the imaginary
part of the horizontal coordinate. For rotations there is a further
difficulty. Successive powers of the translation move the wall
monotonically to one side \cite[Lemma~5.11(b)]{Comp}. The powers of $R$
have no such ordering, so (WR) must account for every $2\le k\le n-2$.
\end{remark}

\subsubsection{Reduction to one half-space}
The involution $\sigma$ exchanges the two half-spaces forming $\cl\mathcal C$.
We can therefore test (i) and (ii) on just one of them. We return to
(WR) in Section~\ref{sec:reduction}.

\begin{lemma}[reduction by the symmetry $\sigma$]\label{lem:wedgeforms}
Let $\theta_B<\theta\le\pi$. Then
$\cl\mathcal C=J\{\Phi\ge0\}\cup\sigma J\{\Phi\ge0\}$,
$\mathcal C=J\Sigma^+\cup\sigma J\Sigma^+$, $J\{\Phi\ge0\}=R^{-1}\mathcal H$
and $\cl\mathcal C=R^{-1}\mathcal H\cup\sigma(R^{-1}\mathcal H)$. Hence
\begin{enumerate}[label=\textup{(\alph*)},leftmargin=*]
\item $\cl\mathcal C\subset\mathcal W$ if and only if $\Phi(v)\ge0$ implies
$\Phi(Jv)<0$ for negative $v$;
\item $\cl\mathcal C\subset\Vc_+$ if and only if $\mathcal H\subset\Vc_+$.
\end{enumerate}
\end{lemma}

\begin{proof}
We have $\B\setminus\mathcal W=\{\Phi\ge0\}\cup\{\Phi\circ R\le0\}
=\{\Phi\ge0\}\cup\sigma\{\Phi\ge0\}$ and $\mathcal O=\Sigma^+\cup\sigma\Sigma^+$
by Lemma~\ref{lem:regions}(a), and $\sigma$ commutes with $J$; this gives
the first two formulas. As $J=R^{-1}g$, $J\{\Phi\ge0\}=R^{-1}\mathcal H$.
(a) If $J\{\Phi\ge0\}\subset\Sigma^-$, then
$J\{\Phi\ge0\}\subset\mathcal W$ by Lemma~\ref{lem:regions}(c), and
applying $\sigma$ gives $\cl\mathcal C\subset\mathcal W$. Conversely
$\mathcal W\subset\Sigma^-$. (b) The cone $\Vc_+$ is invariant under $R$
and under $\sigma$, since $\sigma\nu_\pm$ is a unimodular multiple of
$\nu_\pm$ (Lemma~\ref{lem:regions}(a)).
\end{proof}

\subsection{The mirror condition (W1)}\label{sec:W1}
Recall that $n\ge10$ and $\theta_B<\theta\le\pi$. The
eigenvalues of $R$ are $e^{\pm2i\alpha}$ and $1$, and those of $J$ are
$-1,-1,1$. So $g=RJ$ has determinant $1$ and lies in $\mathrm{SU}(2,1)$.
As in Section~\ref{sec:wall}, its eigenvalues are $\lambda$,
$\bar\lambda^{-1}$ and $\bar\lambda/\lambda$, where
\[
 \lambda=Le^{i\psi},\qquad L=e^{\ell}>1,
\]
and $\lambda$ belongs to the attracting fixed point. Put
\[
 \eta=2\cosh\ell=L+L^{-1},\qquad t=-\cos\psi,\qquad y=\sin\psi,\qquad
 Z=2\delta-S=Sr^2 .
\]
By Section~\ref{ssec:conventions}, $g$ moves the points of its axis by
$2\ell$. By Section~\ref{ssec:normal}, $\sqrt Z=\sin\alpha\,\sinh(d_J/2)$,
where $d_J$ is the distance from $P$ to the mirror of $J$.

\begin{thm}\label{thm:W1}
Let $n\ge10$ and $\theta_B<\theta\le\pi$. Let $\eperp\pm$ be the
orthogonal projections of the attracting and repelling fixed points of $g$
to the mirror of $J$, and let $d_\perp=d(\eperp+,\eperp-)$. Then
$Z>t^2>S$ and
\begin{equation}\label{eq:dperp}
 \sinh\frac{d_\perp}2
 =\frac{t\,(t^2-S)}{\sqrt Z\,(Z-S)}\,\sinh\ell .
\end{equation}
Consequently $d_\perp<2\ell$, and the mirror
condition \textup{(W1)} holds: the mirror of $J$ lies in $\Sigma^-$.
\end{thm}

The function $X(X-S)^2$ increases for $X\ge S$. So \eqref{eq:dperp} shows
that $d_\perp\le2\ell$ is equivalent to $t^2\le Z$, that is, to
$|\cos\psi|\le\sin\alpha\,\sinh(d_J/2)$.

The proof has three steps. Lemma~\ref{lem:spectral} relates the spectral
data of $g$ to the triangle and gives the inequalities $Z>t^2>S$.
Proposition~\ref{prop:W1meaning} translates (W1) into the comparison of
$d_\perp$ with $2\ell$. Finally we compute $d_\perp$ by expanding $N$ in
eigenvectors of $g$ (Lemma~\ref{lem:qq}).

\begin{lemma}[spectral data]\label{lem:spectral}
Let $\theta_B<\theta\le\pi$. Then
\begin{gather}
 4Z=t(\eta-2t),\qquad 2ct\sin\theta=y(Z+t^2),\qquad
 c^2\sin^2\theta=Z-\delta^2,\label{eq:delta}\\
 (Z-t^2)^2=t^2(t^2-S)(2Z+t^2+S),\label{eq:tracerel}
\end{gather}
and $Z>t^2>S$, $\frac14<t\le1$. For $\theta<\pi$ we have $y>0$ and $t<1$,
and at $\theta=\pi$ we have $t=1$.
\end{lemma}

\begin{proof}
\emph{The identities.} The trace of $g$ is
$\tau=\lambda+\bar\lambda^{-1}+\bar\lambda/\lambda=\eta e^{i\psi}+e^{-2i\psi}$,
and $\tau=-5-4c^2+8ce^{i\theta}$ by \eqref{eq:traces}. The real parts give
\[
 -\eta t+2t^2-1=-5-4c^2+8c\cos\theta=-1+4S-8\delta=-1-4Z ,
\]
since $c\cos\theta=1-\delta$. This is the first identity. The imaginary parts
give $y(\eta+2t)=8c\sin\theta$. Multiplying by $\frac14t$ and using
$\frac14t(\eta+2t)=Z+t^2$ we obtain the second identity. The third is
contained in \eqref{eq:dict}.

Since $\theta>\theta_B>\alpha$, we have $\delta>S$ by \eqref{eq:dict}, so
$Z-S=2(\delta-S)>0$. As $\eta>2\ge2t$, the first
identity gives $t>0$. Now square the second identity and insert the third
one, with $2\delta=Z+S$ and $y^2=1-t^2$. This gives
\[
 t^2\bigl(4Z-(Z+S)^2\bigr)=(1-t^2)(Z+t^2)^2 ,
\]
which we rewrite as
\[
 (Z+t^2)^2-4t^2Z=t^2\bigl[(Z+t^2)^2-(Z+S)^2\bigr].
\]
The left side is a square and the bracket is a difference of two squares.
This is \eqref{eq:tracerel}.

\emph{The inequalities.} By \eqref{eq:tracerel}, $t^2\ge S$. If $t^2=S$, then
$Z=t^2=S$, which is excluded. So $t^2>S$. Put $z=Z/t^2$ and
$\varsigma=S/t^2$. Then $\varsigma<1$, $\varsigma<z$ and $z\ne1$, and
\eqref{eq:tracerel} reads
\[
 (z-1)^2=(1-\varsigma)(2z+1+\varsigma)\,t^2 .
\]
Also $\eta=2t(2z+1)$ by the first identity, so $(2z+1)^2t^2>1$. Suppose
that $z<1$. Then
\begin{align*}
 (1-z)^2(2z+1)^2&>(1-\varsigma)(2z+1+\varsigma)\\
 &=(1-z)(1+3z)+(z-\varsigma)(3z+\varsigma)>(1-z)(1+3z),
\end{align*}
whereas $(1-z)(2z+1)^2=1+3z-4z^3<1+3z$. This contradiction shows that
$z>1$, that is, $Z>t^2$.

If $z\le\frac32$, then $t^2>(2z+1)^{-2}\ge\frac1{16}$. If $z>\frac32$, then
$(1-\varsigma)(2z+1+\varsigma)<2z+1$ gives
$t^2>\frac{(z-1)^2}{2z+1}>\frac1{16}$, because this quotient increases for
$z>1$ and equals $\frac1{16}$ at $z=\frac32$. So $t>\frac14$.

\emph{The sign of $y$.} By the second identity, $y$ has the sign of
$\sin\theta$. So $y>0$ for $\theta<\pi$, and $y=0$, $t=1$ at $\theta=\pi$.
\end{proof}

The proof of Lemma~\ref{lem:spectral} uses only that $\theta>\alpha$ and
that $g$ is loxodromic.

\emph{The fixed points and their projections to the mirror.} We use the
vectors $e(\lambda_0)$, $\lambda_0\in\{\lambda,\bar\lambda^{-1}\}$, of
Section~\ref{sec:wall}. By \eqref{eq:epm}, $e_\pm$ are the multiples
$-(1+\lambda_0)e(\lambda_0)/r$ of $e(\lambda)$ and $e(\bar\lambda^{-1})$, and
$|1+\bar\lambda^{-1}|=|1+\lambda|/|\lambda|$; hence
\begin{equation}\label{eq:Phiezeta}
 \Phi(v)=\frac{|1+\lambda|^2}{r^2}\Bigl(e^{-2\ell}\,\bigl|\ip v{e(\bar\lambda^{-1})}\bigr|^2
 -\bigl|\ip v{e(\lambda)}\bigr|^2\Bigr).
\end{equation}
Put
\[
 \eperp+=2e(\lambda)-N,\qquad \eperp-=2e(\bar\lambda^{-1})-N .
\]
By \eqref{eq:eN} and $\ip{e(\lambda_0)}{e(\lambda_0)}=0$ we have
$\ip{\eperp\pm}{\eperp\pm}=-1$ and $\ip{\eperp\pm}N=0$; for example,
$\ip{\eperp+}{\eperp+}=-2\ip{e(\lambda)}N-2\ip N{e(\lambda)}+1=-1$.
The point $[\eperp\pm]$ lies in the mirror $N^\perp$ and on the complex
line spanned by $e_\pm$ and $N$, which is orthogonal to the mirror; so it
is the orthogonal projection to the mirror of the fixed point $[e_\pm]$.
Moreover $\ip{\eperp+}{\eperp-}=4\ip{e(\lambda)}{e(\bar\lambda^{-1})}-1$.

\begin{prop}[the mirror condition]\label{prop:W1meaning}
The following are equivalent:
\begin{enumerate}[label=\textup{(\roman*)},nosep]
\item if $v$ is negative and $\Phi(v)\ge0$, then $\Phi(Jv)<0$;
\item $\Phi(v)+\Phi(Jv)<0$ for every negative vector $v$;
\item the mirror of $J$ lies in the side $\Sigma^-$ of the wall;
\item $d_\perp=d(\eperp+,\eperp-)\le2\ell$.
\end{enumerate}
\end{prop}

We call (iii) the \emph{mirror condition} \textup{(W1)}. By
Lemma~\ref{lem:wedgeforms}(a), (i) is hypothesis (i) of
Proposition~\ref{thm:wedge}.

\begin{proof}
\emph{The parallelogram law.} Let $v\in\C^{2,1}$, $c_N=\ip vN$ and
$v_0=v-c_NN\in N^\perp$. Then $v=v_0+c_NN$ and $Jv=-v_0+c_NN$, so for the
Hermitian form $\Phi$
\begin{equation}\label{eq:par}
\Phi(v)+\Phi(Jv)=2\,\Phi(v_0)+2\,|c_N|^2\,\Phi(N),\qquad
\Phi(N)=\frac{|1+\lambda|^2}{4r^2}\bigl(e^{-2\ell}-1\bigr)<0 ,
\end{equation}
where $\Phi(N)$ is computed from \eqref{eq:Phiezeta} and \eqref{eq:eN}.

\emph{The first three conditions.} If $v$ is negative, so is
$v_0$, because $\ip{v_0}{v_0}=\ip vv-|c_N|^2$. Hence (iii) implies (ii)
by \eqref{eq:par}, and (ii) implies (i). If $v_0\in N^\perp$ is
negative, then $Jv_0=-v_0$ and $\Phi(Jv_0)=\Phi(v_0)$, so (i) forces
$\Phi(v_0)<0$; this is (iii).

\emph{(iii) and (iv) are equivalent.} For $v_0\in N^\perp$ we have
$\ip{v_0}{\eperp+}=2\ip{v_0}{e(\lambda)}$ and
$\ip{v_0}{\eperp-}=2\ip{v_0}{e(\bar\lambda^{-1})}$, so by
\eqref{eq:Phiezeta} $\Phi(v_0)$ is a positive multiple of
$e^{-2\ell}|\ip{v_0}{\eperp-}|^2-|\ip{v_0}{\eperp+}|^2$; and if
$\ip{v_0}{v_0}=-1$, then $|\ip{v_0}{\eperp\pm}|=\cosh\frac12d(v_0,\eperp\pm)$.
So (iii) says that
\[
\cosh\tfrac12d(v_0,\eperp-)<e^{\ell}\cosh\tfrac12d(v_0,\eperp+)\qquad\text{for
every point $v_0$ of the mirror.}
\]
For $x_1,x_2\ge0$ we have $\cosh(x_1+x_2)\le
e^{x_2}\cosh x_1$, with equality only for $x_2=0$. With the triangle inequality,
\[
\cosh\tfrac12d(v_0,\eperp-)\le e^{d_\perp/2}\cosh\tfrac12d(v_0,\eperp+),
\]
strictly if $d_\perp>0$. Thus (iv) implies (iii), also when
$d_\perp=0$ since $\ell>0$. For the converse we may assume
$d_\perp>0$. As $v_0$ tends to infinity along the geodesic ray of
the mirror from $\eperp-$ through $\eperp+$, we have
$d(v_0,\eperp-)-d(v_0,\eperp+)=d_\perp$ and the quotient of the two
hyperbolic cosines tends to $e^{d_\perp/2}$; so (iii) implies
$d_\perp\le2\ell$.
\end{proof}

It remains to compute $d_\perp$. Let $\mu=\bar\lambda/\lambda$ be the
eigenvalue of modulus one, and put $e(\mu)=(R+\mu)^{-1}RN$. By
Lemma~\ref{lem:eigen} and its proof, $e(\mu)$ is defined and spans the
$\mu$-eigenline, and $\ip{e(\mu)}N=\frac12$ as in \eqref{eq:eN}.

\begin{lemma}\label{lem:qq}
Put $\Pi(\lambda_0)=\det(\lambda_0+R)
=(\lambda_0+1)(\lambda_0+e^{2i\alpha})(\lambda_0+e^{-2i\alpha})$.
Then
\[
 \ip{e(\lambda)}{e(\bar\lambda^{-1})}
 =\frac{\lambda(\lambda-\bar\lambda^{-1})(\lambda-\mu)}{2\,\Pi(\lambda)},\qquad
 \ip{e(\mu)}{e(\mu)}
 =\frac{\mu(\mu-\lambda)(\mu-\bar\lambda^{-1})}{2\,\Pi(\mu)} .
\]
\end{lemma}

\begin{proof}
If $-\lambda_0$ is not an eigenvalue of $R$, put
$\mathcal F(\lambda_0)=2\ip{(R+\lambda_0)^{-1}RN}N$. The map
$x\mapsto2\ip xN\,RN$ has rank one, and $\lambda_0-g$ is $\lambda_0+R$ minus
this map. Hence
\[
 \det(\lambda_0-g)=\Pi(\lambda_0)\bigl(1-\mathcal F(\lambda_0)\bigr).
\]
Let $\lambda_0$ be one of the eigenvalues $\lambda,\mu$ of $g$, and let
$\lambda_1,\lambda_2$ be the other two. Differentiation at $\lambda_0$ gives
\[
 -\mathcal F'(\lambda_0)\,\Pi(\lambda_0)
 =(\lambda_0-\lambda_1)(\lambda_0-\lambda_2).
\]
On the other hand,
$e(\bar\lambda_0^{-1})=\bar\lambda_0(\bar\lambda_0R+1)^{-1}RN$, and the
adjoint of $(\bar\lambda_0R+1)^{-1}$ is
$(\lambda_0R^{-1}+1)^{-1}=(R+\lambda_0)^{-1}R$. Since $R$ is unitary,
\[
 \ip{e(\lambda_0)}{e(\bar\lambda_0^{-1})}
 =\lambda_0\ip{(R+\lambda_0)^{-2}RN}N
 =-\tfrac12\lambda_0\mathcal F'(\lambda_0) .
\]
Combine the last two formulas. For $\lambda_0=\mu$ use $\bar\mu^{-1}=\mu$.
\end{proof}

\begin{proof}[Proof of Theorem~\ref{thm:W1}]
The inequalities $Z>t^2>S$ are part of Lemma~\ref{lem:spectral}. Put
\[
 q_g=\ip{e(\lambda)}{e(\bar\lambda^{-1})},\qquad
 \nu_g=\ip{e(\mu)}{e(\mu)} .
\]
Here $q_g\ne0$, because $e(\lambda)$ and $e(\bar\lambda^{-1})$ span different
null lines, and $\nu_g>0$, because $e(\mu)$ is orthogonal to both.

\emph{The distance in terms of $q_g$ and $\nu_g$.} All three eigenvectors
have product $\frac12$ with $N$. Hence
\[
 N=\frac1{2q_g}\,e(\lambda)+\frac1{2\bar q_g}\,e(\bar\lambda^{-1})
 +\frac1{2\nu_g}\,e(\mu),
\]
and $\ip NN=1$ gives $\Re q_g^{-1}=2-(2\nu_g)^{-1}$. Since
$\cosh\frac12d_\perp=|\ip{\eperp+}{\eperp-}|=|4q_g-1|$,
\[
 \sinh^2\frac{d_\perp}2=|4q_g-1|^2-1
 =8|q_g|^2\Bigl(2-\Re\frac1{q_g}\Bigr)=\frac{4|q_g|^2}{\nu_g} .
\]

\emph{Reduction to the characteristic polynomial of $R$.} We have
$|\lambda-\bar\lambda^{-1}|=2\sinh\ell$ and
$|\mu-\bar\lambda^{-1}|=L^{-1}|\lambda-\mu|$. So in
Lemma~\ref{lem:qq} the factors $|\lambda-\mu|$ cancel, and
\[
 \sinh^2\frac{d_\perp}2
 =8\sinh^2\ell\;\frac{L^3\,|\Pi(\mu)|}{|\Pi(\lambda)|^2} .
\]
As $\mu=e^{-2i\psi}$, we have $|\mu+e^{2i\phi}|=2|\cos(\psi+\phi)|$ for real
$\phi$. Therefore
\[
 |\Pi(\mu)|=8\,|\cos\psi\cos(\psi+\alpha)\cos(\psi-\alpha)|=8t(t^2-S).
\]
For $\Pi(\lambda)$ note that $L^{-1}|1+\lambda|^2=\eta-2t=4Z/t$ by
\eqref{eq:delta}. The other two factors give
$L^{-2}|\lambda+e^{2i\alpha}|^2|\lambda+e^{-2i\alpha}|^2
=|\lambda+\lambda^{-1}+2\cos2\alpha|^2$, and we claim that
\begin{equation}\label{eq:square}
 |\lambda+\lambda^{-1}+2\cos2\alpha|^2=\frac{16(Z-S)^2}{t^2-S} .
\end{equation}
Then $L^{-3}|\Pi(\lambda)|^2=64Z(Z-S)^2/(t(t^2-S))$, and \eqref{eq:dperp}
follows.

\emph{Proof of the claim.} We have
$\lambda+\lambda^{-1}=-t\eta+iy(L-L^{-1})$, $t\eta=4Z+2t^2$ and
$2\cos2\alpha=2-4S$. So the left side of \eqref{eq:square} is
\begin{align*}
 (4Z+2t^2-2+4S)^2&+\frac{1-t^2}{t^2}\bigl((4Z+2t^2)^2-4t^2\bigr)\\
 &=\frac{16}{t^2}\bigl[Z^2+St^2(2Z+t^2+S-1)\bigr].
\end{align*}
On the other hand,
\begin{align*}
 t^2(Z-S)^2&-(t^2-S)\bigl[Z^2+St^2(2Z+t^2+S-1)\bigr]\\
 &=S\bigl[(Z-t^2)^2-t^2(t^2-S)(2Z+t^2+S)\bigr],
\end{align*}
which is $0$ by \eqref{eq:tracerel}. This proves \eqref{eq:square}.

\emph{Conclusion.} Since $Z>t^2>S$, we have $t^2(t^2-S)^2<Z(Z-S)^2$. By
\eqref{eq:dperp}, $\sinh\frac12d_\perp<\sinh\ell$, so $d_\perp<2\ell$, and
\textup{(W1)} holds by Proposition~\ref{prop:W1meaning}.
\end{proof}

\subsection{How a rotation orbit crosses the wall}\label{sec:rot2}
The wedge condition $\Phi(v)<0<\Phi(Rv)$ records a change of sign.
We shall identify a region where each orbit has exactly one change
from a nonpositive value to a positive one.
In the basis $(\nu_+,\nu_-,\widehat P)$ of
Section~\ref{ssec:eigenbasis}, let
$R_\varphi=\operatorname{diag}(e^{i\varphi},e^{-i\varphi},1)$,
so $R=R_{2\alpha}$. Put $\kappa_L=L-L^{-1}=2\sinh\ell>0$.

\begin{lemma}[harmonics of the wall function]\label{lem:trig}
For every $v\in\C^{2,1}$ the function $\varphi\mapsto\Phi(R_\varphi v)$ is a
real trigonometric polynomial with harmonics of orders $1$ and $2$ only.
Hence there are unique $\xi_1(v),\xi_2(v)\in\C$ with
\begin{equation}\label{eq:harm}
\Phi(R_\varphi v)=4\kappa_L\Im\bigl(e^{i\varphi}\xi_1(v)-e^{2i\varphi}\xi_2(v)\bigr)
\qquad\text{for all }\varphi .
\end{equation}
Moreover $\xi_j(R_{\varphi'}v)=e^{ij\varphi'}\xi_j(v)$ and
$\xi_j(\iota v)=\overline{\xi_j(v)}$ for $j=1,2$.
\end{lemma}

\begin{proof}
In the coordinates of \eqref{eq:Ncoords} write
$\Phi(v)=\sum_{j,k}Q_{jk}v_j\bar v_k$. As $R_\varphi$ multiplies
$v_+,v_-,v_3$ by $e^{i\varphi},e^{-i\varphi},1$, the term
$Q_{jk}v_j\bar v_k$ of $\Phi(R_\varphi v)$ is multiplied by one of $1$,
$e^{\pm i\varphi}$ and $e^{\pm2i\varphi}$, and by $1$ exactly when $j=k$.
So only the frequencies $0,\pm1,\pm2$ occur, and the frequency-$0$ part is
$\sum_jQ_{jj}|v_j|^2$. In these coordinates $\iota$ is complex conjugation
(Lemma~\ref{lem:sigmacoords}), and $\Phi\circ\iota=-\Phi$
(Lemma~\ref{lem:wall}(a)); comparing coefficients, the Hermitian matrix
$Q$ is purely imaginary and has zero diagonal. Pairing the conjugate
terms of frequencies $\pm1$ and $\pm2$ now gives \eqref{eq:harm}
uniquely. The transformation
rules follow from $R_\varphi R_{\varphi'}=R_{\varphi+\varphi'}$, and from
$\iota R_\varphi\iota=R_{-\varphi}$ together with $\Phi\circ\iota=-\Phi$.
\end{proof}

Explicit formulas for $\xi_1$ and $\xi_2$ in the coordinates
\eqref{eq:Ncoords} are given in Lemma~\ref{lem:xicoords}. Put
\[
\mathcal M=\{v\ \text{negative}:\ \lvert\xi_1(v)\rvert>2\lvert\xi_2(v)\rvert\}.
\]
By Lemma~\ref{lem:trig}, $\mathcal M$ is invariant under every $R_\varphi$
and under $\iota$, hence under $\sigma=\iota R$. We call the inclusion
$\mathcal H\subset\mathcal M$ the \emph{harmonic condition} \textup{(W3)}.

\begin{lemma}[two crossings]\label{lem:two}
Let $\xi_1,\xi_2\in\C$ satisfy $|\xi_1|>2|\xi_2|$, and put
\[
 h(\varphi)=e^{i\varphi}\xi_1-e^{2i\varphi}\xi_2 .
\]
Then $\Im h$ has exactly two zeros $\varphi_{\mathrm{in}}$ and
$\varphi_{\mathrm{out}}$ in $[0,2\pi)$. It is positive on the open
arc from $\varphi_{\mathrm{in}}$ to $\varphi_{\mathrm{out}}$ and
negative on the complementary open arc. Each arc has length
greater than $\pi/2$.
\end{lemma}

\begin{proof}
The curve $h(\varphi)=e^{i\varphi}(\xi_1-\xi_2e^{i\varphi})$
never passes through the origin. A continuous argument is
$\varphi+\arg(\xi_1-\xi_2e^{i\varphi})$, and
\[
 \frac{d}{d\varphi}\arg(\xi_1-\xi_2e^{i\varphi})
 =-\Re\frac{\xi_2e^{i\varphi}}{\xi_1-\xi_2e^{i\varphi}}.
\]
The absolute value of this derivative is bounded by
$|\xi_2|/(|\xi_1|-|\xi_2|)<1$. The factor
$\xi_1-\xi_2e^{i\varphi}$ describes a circle that does not enclose
the origin, so its argument has zero net change.
Consequently the argument of $h$ increases by $2\pi$ in one period,
at a rate strictly between $0$ and $2$.
The curve crosses the positive and negative real axes exactly once
each, giving the two sign changes. On each of the intervening arcs
its argument increases by $\pi$, which takes an interval of
length greater than $\pi/2$.
\end{proof}

\begin{cor}[the wedge is a fundamental domain on $\mathcal M$]\label{cor:funddom}
Let $v\in\mathcal M$. Then there is exactly one $k\in\Z/n$ with
$\Phi(R^kv)\le0<\Phi(R^{k+1}v)$. Hence $\mathcal M\cap\{\Phi\le0<\Phi\circ R\}$
is a fundamental domain for the action of $\langle R\rangle$ on $\mathcal M$. If moreover $v\in\mathcal W$, then $R^kv\in\mathcal O$ for every
$1\le k\le n-1$.
\end{cor}

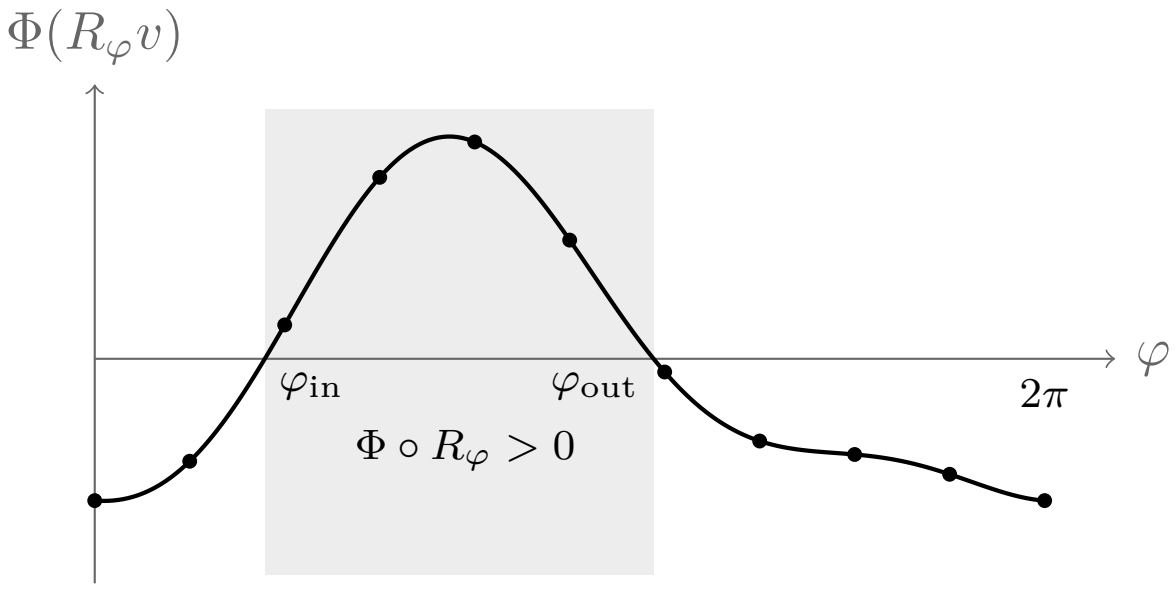
\begin{figure}[htbp]
\centering
\begin{tikzpicture}[x=1.0cm,y=1.1cm,font=\small]
  \fill[black!7] (1.1251,-1.3) rectangle (3.6966,1.5);
  \draw[->,black!60] (0,0) -- (6.75,0) node[right] {$\varphi$};
  \draw[->,black!60] (0,-1.35) -- (0,1.65) node[above] {$\Phi(R_\varphi v)$};
  \draw[thick,domain=0:6.2832,samples=200]
    plot (\x,{sin(deg(\x-0.9))-0.35*sin(deg(2*\x+0.2))});
  \foreach \k in {0,...,10}{\pgfmathsetmacro\xx{0.62832*\k}
    \fill (\xx,{sin(deg(\xx-0.9))-0.35*sin(deg(2*\xx+0.2))}) circle (1.4pt);}
  \node[below right,font=\scriptsize,inner sep=2.5pt] at (1.1251,0) {$\varphi_{\rm in}$};
  \node[below left,font=\scriptsize,inner sep=2.5pt] at (3.6966,0) {$\varphi_{\rm out}$};
  \node[below,font=\scriptsize] at (6.2832,0) {$2\pi$};
  \node[font=\scriptsize] at (2.45,-0.55) {$\Phi\circ R_\varphi>0$};
\end{tikzpicture}
\caption{Corollary~\ref{cor:funddom}, schematically: the wall function
along an orbit of $R_\varphi$ for a point $v\in\mathcal M$, drawn for
$n=10$ with $\xi_2/\xi_1=0.35\,e^{1.1i}$. The dots are at
$\varphi=2k\alpha$, and exactly one consecutive pair has signs
$(\le0,>0)$.}
\label{fig:funddom}
\end{figure}

\begin{proof}
Apply Lemma~\ref{lem:two} to $\xi_1(v)$ and $\xi_2(v)$.
By \eqref{eq:harm}, the angles where $\Phi(R_\varphi v)>0$ form
an open arc. The complementary closed arc consists of angles
where $\Phi(R_\varphi v)\le0$. Each arc has length greater than
$\pi/2\ge2\alpha$, so each contains a multiple of $2\alpha$.
It follows that the cyclic sequence of signs of $\Phi(R^kv)$,
$k\in\Z/n$, consists of one block of positive and one block of
nonpositive terms (Figure~\ref{fig:funddom}). It therefore changes from
$\le0$ to $>0$ exactly once, which proves the first two assertions.

Let $v\in\mathcal W\cap\mathcal M$. Then $\Phi(v)<0<\Phi(Rv)$.
Thus $\varphi_{\mathrm{in}}\in(0,2\alpha)$,
$\varphi_{\mathrm{out}}\in(2\alpha,2\pi)$, and
$\Phi(R_\varphi v)>0$ on $(\varphi_{\mathrm{in}},\varphi_{\mathrm{out}})$
while $\Phi(R_\varphi v)<0$ on $(\varphi_{\mathrm{out}},2\pi]$. The complement of $\mathcal O$ is
$\{\Phi\le0\le\Phi\circ R\}$. If $\Phi(R^kv)\le0$ with $1\le k\le n-1$,
then $2k\alpha\in[\varphi_{\mathrm{out}},2\pi)$, so
$2(k+1)\alpha\in(\varphi_{\mathrm{out}},2\pi]$ and $\Phi(R^{k+1}v)<0$. Hence
$R^kv\in\mathcal O$.
\end{proof}

The region $\mathcal M$ is not the whole ball: near $P$ the condition
$|\xi_1|>2|\xi_2|$ fails on a real $2$-plane through $P$ on which
$\xi_1$ vanishes (Lemma~\ref{lem:xicoords}); there
$\Phi(R_\varphi v)=-4\kappa_L\Im(e^{2i\varphi}\xi_2(v))$, which for
$[v]\ne P$ changes sign four times in a period.

\subsection{The half-space \texorpdfstring{$\mathcal H$}{H} and the wedge
criterion}\label{sec:reduction}

\begin{lemma}\label{lem:Hsimple}
With the standard normalisation of $e_\pm$,
\[
\mathcal H=g\{\Phi\ge0\}=\{v\in\B:\ |\ip v{e_-}|\ge e^{2\ell}\,|\ip v{e_+}|\},
\]
the closed side of the bisector $g\Sigma$ that does not contain $P$.
\end{lemma}

\begin{proof}
We have $v\in\mathcal H$ if and only if $\Phi(g^{-1}v)\ge0$, and
$\ip{g^{-1}v}{e_\pm}=\ip v{ge_\pm}$ with $ge_+=\lambda e_+$,
$ge_-=\bar\lambda^{-1}e_-$ and $|\lambda|=e^\ell$. Since
$|\ip{\widehat P}{e_\pm}|=1<e^{2\ell}$, the point $P$ is not in $\mathcal H$.
\end{proof}

\begin{thm}[wedge criterion]\label{thm:wedgecrit}
Let $n\ge10$ and $\theta_B<\theta\le\pi$. Assume
\begin{enumerate}[label=\textup{(W\arabic*)},leftmargin=3.5em,nosep]
\item \emph{(mirror condition)} the mirror of $J$ lies in $\Sigma^-$;
\item \emph{(cone condition)} $\mathcal H\subset\Vc_+$;
\item \emph{(harmonic condition)} $\mathcal H\subset\mathcal M$.
\end{enumerate}
Then the hypotheses of Proposition~\ref{thm:wedge} hold \textup{(}in particular
$R^k\mathcal C\subset\mathcal O$ for $2\le k\le n-2$\textup{)}, and
$\rho_\theta$ is a discrete embedding.
\end{thm}

In (W2), $\Vc_+$ is the open cone of Section~\ref{ssec:cone} and
$\mathcal H$ is closed in $\B$, so the condition requires the strict
inequality $|z_+|>\kappa_D|z_-|$ at every point of $\mathcal H$; this
is what the proof of Theorem~\ref{thm:cone} gives.

\begin{proof}
By Proposition~\ref{prop:W1meaning} and Lemma~\ref{lem:wedgeforms}(a),
\textup{(W1)} gives hypothesis (i) of Proposition~\ref{thm:wedge},
$\cl\mathcal C\subset\mathcal W$; in particular $\mathcal U\subset\mathcal W$.
By Lemma~\ref{lem:wedgeforms}(b), \textup{(W2)} gives (ii). The sets
$\Vc_+$ and $\mathcal M$ are invariant under $R$ and under $\sigma$
(Lemma~\ref{lem:regions}(a) and Section~\ref{sec:rot2}), so by
Lemma~\ref{lem:wedgeforms},
\begin{equation}\label{eq:CinM}
\mathcal C\subset\cl\mathcal C=R^{-1}\mathcal H\cup\sigma(R^{-1}\mathcal H)
\subset\Vc_+\cap\mathcal M .
\end{equation}
It remains to prove (WR). Fix $x\in\mathcal U$ and $2\le k\le n-2$.

If $x\in\mathcal M$, then $x\in\mathcal W\cap\mathcal M$, and
Corollary~\ref{cor:funddom} gives $R^kx\in\mathcal O$. This includes
every point of $\mathcal C$ by \eqref{eq:CinM}.

If $x\notin\mathcal M$, then \eqref{eq:CinM} forces $x\in D\cap\mathcal W$.
Since $\mathcal M$ is $R$-invariant, $R^kx$ lies outside $\mathcal M$
and hence outside $\cl\mathcal C$. Proposition~\ref{prop:second} and
Lemma~\ref{lem:6164} give $R^kx\notin\cl D$. This proves the second
alternative of (WR). Proposition~\ref{thm:wedge} now applies.
\end{proof}

Theorem~\ref{thm:W1} gives (W1) throughout $(\theta_B,\pi]$.
It remains to prove two inclusions for the same half-space,
\[
 \mathcal H\subset\Vc_+,\qquad \mathcal H\subset\mathcal M.
\]
The second inclusion replaces the separate tests for $2\le k\le n-2$.
We have used no such inclusion for $D$ itself. Indeed, numerically
$\cl D\not\subset\mathcal M$ for each of $n=11,12,13,14$ at some parameters
$\theta\in(\theta_B,\arccos\frac7{8c}]$.

\section{The cone and harmonic conditions}\label{part:estimates}

For the rest of this section assume, unless otherwise stated, that
$n\ge10$ and $\theta\in\mathcal I$, where
\begin{equation}\label{eq:range}
 \mathcal I=\bigl\{\theta:\ \theta_B<\theta<\pi,\ \
 \delta=1-c\cos\theta\le\tfrac18\bigr\}
 =\bigl(\theta_B,\arccos\tfrac7{8c}\bigr].
\end{equation}
This interval is not empty. Indeed, \eqref{eq:cubicG} gives
\[
 64\,G_c\bigl(\tfrac7{8c}\bigr)=64C^4+512C^3-1440C^2+1176C-307,\qquad C=c^2 .
\]
As a polynomial in $C-\frac9{10}$ the right side has positive coefficients, and
$C\ge\cos^2\frac\pi{10}>\frac9{10}$. So $G_c(\frac7{8c})>0$, and since
$\frac7{8c}<c$, Proposition~\ref{prop:cubic} gives
$\frac7{8c}<\cos\theta_B$.
Corollary~\ref{prop:bound}(b) covers the larger values of $\theta$. We
prove (W2) and (W3) on $\mathcal I$, by one argument for all $n\ge10$.

The sides of the new walls need not be convex in ball coordinates,
so the planar argument of Lemma~\ref{lem:plane} no longer applies.
We use orthogonal projection onto $C_g$ instead. In a suitable
coordinate $w$ the half-space $\mathcal H$ is the inverse image of
a disc (Section~\ref{sec:slices}), so it is a union of complex slices.
The proof has three ingredients.
\begin{enumerate}[label=\textup{(\arabic*)},leftmargin=*,nosep]
\item The coefficients of the wall form are ratios of coordinates of the polar
vector of $C_g$. In suitable parameters $\Lambda,\rho,\varsigma$ they
have short closed forms (Lemmas~\ref{lem:polar} and~\ref{lem:constants}).
\item One inequality between these parameters (Lemma~\ref{lem:key})
gives (W2) by a single application of the Cauchy--Schwarz inequality
(Section~\ref{sec:cone2}).
\item On the points of a slice with $|V_+|^2+|V_-|^2$ fixed, in the
coordinates $V_\pm$ of Section~\ref{ssec:normslice}, the first harmonic
is bounded below by completing a square (Lemma~\ref{lem:circle}). This reduces (W3)
to an inequality in two variables (Section~\ref{sec:harmonic}).
\end{enumerate}

\emph{The size of the margins.}
Both inclusions become tight as $n\to\infty$. For (W3), numerically, the
smallest value of $|\xi_1|/(2|\xi_2|)-1$ on $\mathcal H$ decreases like
$n^{-2}$, that is, like $S$, whereas for fixed $n$ it stays bounded away
from zero as $\theta\downarrow\theta_B$. The Cauchy--Schwarz estimate for (W2)
leaves only a margin of order $S$, whereas numerically the smallest value of
$|z_+|/(\kappa_D|z_-|)-1$ on $\mathcal H$ is larger, of order $n^{-1}$. In the proof the small factor
$\varsigma=S/t^2$ is divided out exactly, both in
Proposition~\ref{prop:nustar} and in Lemma~\ref{lem:reduce}. What remains
is uniform in $n$, and the order enters only through
$S\le\sin^2\frac\pi{10}<\frac{12}{125}$. The remaining inequalities of the proof are
closest to equality near $\Lambda=6$, $\rho=2$, $t=\frac14$, the limit of
the parameters as $n\to\infty$ and $\theta\downarrow\theta_B$.

\subsection{The wall in rotation coordinates}\label{sec:coords}
For (W2) and (W3) we need $\Phi$ in the eigenbasis of $R$. The form $\Phi$
has rank two, and its kernel is the line orthogonal to $C_g$. This line is
the third eigenline of $g$, and its eigenvalue $\bar\lambda/\lambda$ has modulus
one. We show that a spanning vector $E$ has simple real coordinates
(Lemma~\ref{lem:polar}). If the coordinates of a point $v$ are divided by those
of $E$, the wall form and the two harmonics take a normal form
(Lemma~\ref{lem:formsclosed}). All later constants are therefore
ratios of coordinates of $E$, and this is why they have closed forms
(Lemma~\ref{lem:constants}).

The coordinate formulas in this section hold on the larger interval
$\theta_B<\theta<\pi$. We exclude $\pi$ because we use $y=\sin\psi>0$.
We keep the notation $\lambda=Le^{i\psi}$, $L=e^\ell$, $\eta$, $t$, $y$, $Z$ of
Section~\ref{sec:W1} and $\kappa_L=L-L^{-1}$, and put
\[
 \eta_0=\eta-2t=\frac{4Z}t,\qquad \mathsf k=\frac{c\eta_0}s .
\]

\subsubsection{The polar vector of the mirror of \texorpdfstring{$J$}{J}}\label{ssec:eigen}
In the basis $(\nu_+,\nu_-,\widehat P)$ of \eqref{eq:Ncoords} we have
\[
 R=\operatorname{diag}(e^{2i\alpha},e^{-2i\alpha},1),\qquad
 N=(e^{-i\alpha}N_+,e^{i\alpha}N_-,r),\qquad N_\pm>0 .
\]
Since $\iota$ acts by complex conjugation, $e_-=\overline{e_+}$ and
the wall contains the real points of the ball.

\begin{lemma}\label{lem:Npm}
We have $r^2=Z/S$ and
\begin{gather*}
 N_+^2+N_-^2=1+r^2=\frac{Z+S}S,\qquad
 N_+^2-N_-^2=\frac{2\sin\theta}s,\qquad
 2c\,N_+N_-=r^2-1=\frac{Z-S}S,\\
 \kappa_D=\frac{N_+N_-+r}{r^2-N_-^2}.
\end{gather*}
\end{lemma}

\begin{proof}
By definition $Z=Sr^2$. By \eqref{eq:pq} and \eqref{eq:Ncoords},
$N_\pm^2=(1-\cos(\theta\pm\alpha))/S=(\delta\pm s\sin\theta)/S$, which gives
the sum and the difference, since $2\delta=Z+S$. The product follows
from \eqref{eq:product}. The formula for $\kappa_D$ is \eqref{eq:kappa}
rewritten with $N_-^2=(1-\cos(\theta-\alpha))/S$.
\end{proof}

The formulas for the sum and the product give the law of cosines
\begin{equation}\label{eq:cosine}
 N_+^2+N_-^2-2N_+N_-\cos\alpha=2 ,
\end{equation}
which expresses that the mirror of $J$ is asymptotic to the mirrors of $I_0$
and $I_2$. It is the source of the factor $\cos(\pi/n)$ in the closed forms
below.

\subsubsection{The polar vector of \texorpdfstring{$C_g$}{Cg} and the wall form}\label{ssec:harmcoeff}
By Lemma~\ref{lem:spectral}, $t>0$ and $t^2>S$. Hence
\begin{equation}\label{eq:ctsy}
 (ct+sy)(ct-sy)=c^2t^2-S(1-t^2)=t^2-S>0 ,
\end{equation}
and both factors are positive. Define the real vector
\begin{equation}\label{eq:E3}
 E=(E_+,E_-,E_3)=\Bigl(\frac{N_+}{ct+sy},\ \frac{N_-}{ct-sy},\ \frac rt\Bigr).
\end{equation}
Up to sign its entries are $N_\pm/\cos(\psi\pm\alpha)$ and $r/\cos\psi$.

\begin{lemma}\label{lem:polar}
The vector $E$ is an eigenvector of $g$ with eigenvalue $\bar\lambda/\lambda$.
It is orthogonal to $e_+$ and $e_-$, that is, it is a polar vector of $C_g$.
\end{lemma}

\begin{proof}
Put $\mu=\bar\lambda/\lambda=e^{-2i\psi}$. By the proof of
Lemma~\ref{lem:eigen}, the $\mu$-eigenline is spanned by $(R+\mu)^{-1}RN$. The
coordinates of this vector are
\[
 \frac{N_\pm e^{\pm i\alpha}}{e^{\pm2i\alpha}+e^{-2i\psi}}
 =\frac{e^{i\psi}N_\pm}{2\cos(\psi\pm\alpha)},\qquad
 \frac r{1+e^{-2i\psi}}=\frac{e^{i\psi}\,r}{2\cos\psi},
\]
because $e^{2i\phi}+e^{-2i\psi}=2e^{i(\phi-\psi)}\cos(\psi+\phi)$ for real
$\phi$. As $\cos\psi=-t$ and $\cos(\psi\pm\alpha)=-(ct\pm sy)$, the vector is
$-\frac12e^{i\psi}E$. Eigenvectors of $g$ for $\mu$ are orthogonal to $e_\pm$,
since $\lambda\bar\mu\ne1$ and $\bar\lambda^{-1}\bar\mu\ne1$.
\end{proof}

For $v=(v_+,v_-,v_3)$ put
\begin{equation}\label{eq:AB}
 V_\pm(v)=\frac{E_3}{E_\pm}\,v_\pm .
\end{equation}
Thus $V_+=V_-=v_3$ exactly for the multiples of $E$, and $V_\pm(\widehat P)=0$.

\begin{lemma}[the wall form]\label{lem:formsclosed}
For the normalisation \eqref{eq:epm} and every $v\in\C^3$,
\begin{align}
 \ip v{e_\pm}&=v_3-\tfrac12(1+\zeta_\pm)V_+-\tfrac12(1-\zeta_\pm)V_-,
 \qquad \zeta_\pm=\frac{2y\mp i\kappa_L}{\mathsf k},\label{eq:eab}\\
 \Phi(v)&=-\frac{2\kappa_L}{\mathsf k}
 \Im\bigl((v_3-V_+)\overline{(v_3-V_-)}\bigr).\label{eq:Phinormal}
\end{align}
\end{lemma}

\begin{proof}
The linear form $\ip\cdot{e_+}$ has the value $1$ at $\widehat P$ and vanishes
at $E$. So it is $v_3-\frac12(1+\zeta_+)V_+-\frac12(1-\zeta_+)V_-$ for some
$\zeta_+\in\C$. It also vanishes at $e_+$, and we determine $\zeta_+$ from
this. The coordinates of $e(\lambda)$ are $N_\pm e^{\pm i\alpha}/(e^{\pm
2i\alpha}+\lambda)$ and $r/(1+\lambda)$. Dividing them by those of
$e(\mu)=-\frac12e^{i\psi}E$, computed in the proof of
Lemma~\ref{lem:polar}, we find at $v=e(\lambda)$
\[
 \frac{V_\pm}{v_3}=\frac{(e^{\pm2i\alpha}+\mu)(1+\lambda)}
 {(e^{\pm2i\alpha}+\lambda)(1+\mu)},\qquad
 1-\frac{V_\pm}{v_3}=\frac{(\mu-\lambda)(e^{\pm2i\alpha}-1)}
 {(1+\mu)(e^{\pm2i\alpha}+\lambda)} .
\]
Put $p_\pm=e^{\pm i\alpha}+\lambda e^{\mp i\alpha}$. Since
$(e^{2i\alpha}-1)/(e^{-2i\alpha}-1)=-e^{2i\alpha}$, the ratio of the two
differences is $(v_3-V_+)/(v_3-V_-)=-p_-/p_+$. Here
$p_++p_-=2c(1+\lambda)\ne0$, so $V_+\ne V_-$. Hence
\begin{align*}
 \zeta_+&=\frac{(v_3-V_+)+(v_3-V_-)}{(v_3-V_-)-(v_3-V_+)}
 =\frac{p_+-p_-}{p_++p_-}
 =-\frac{is}c\cdot\frac{\lambda-1}{\lambda+1}\\
 &=-\frac{is}c\cdot\frac{\kappa_L+2iy}{\eta_0}
 =\frac{2y-i\kappa_L}{\mathsf k},
\end{align*}
where we multiplied numerator and denominator by $\bar\lambda+1$ and used
$|\lambda+1|^2=L\eta_0$. As $e_-=\overline{e_+}$ and $E$ is real,
$\zeta_-=\overline{\zeta_+}$. This proves \eqref{eq:eab}.

Put $X_1=v_3-\frac12(V_++V_-)$ and $X_2=\frac12(V_+-V_-)$. Then
$\ip v{e_\pm}=X_1-\zeta_\pm X_2$, and
\[
 \Phi(v)=|X_1-\overline{\zeta_+}X_2|^2-|X_1-\zeta_+X_2|^2
 =4\,\Im\zeta_+\,\Im\bigl(X_1\overline{X_2}\bigr).
\]
Here $\Im\zeta_+=-\kappa_L/\mathsf k$, and
$\Im(X_1\overline{X_2})=\frac12\Im\bigl((v_3-V_+)\overline{(v_3-V_-)}\bigr)$,
since $2X_1$ and $2X_2$ are the sum and the difference of $v_3-V_-$ and
$v_3-V_+$.
\end{proof}

\begin{lemma}\label{lem:xicoords}
In the coordinates \eqref{eq:Ncoords}, the coefficients of
Lemma~\ref{lem:trig} are
\[
\xi_1(v)=\frac{V_+\bar v_3+v_3\overline{V_-}}{2\mathsf k},\qquad
\xi_2(v)=\frac{V_+\overline{V_-}}{2\mathsf k} .
\]
\end{lemma}

\begin{proof}
Expanding \eqref{eq:Phinormal} gives
$\Phi(v)=\frac{2\kappa_L}{\mathsf k}
\Im\bigl(V_+\bar v_3+v_3\overline{V_-}-V_+\overline{V_-}\bigr)$. The rotation
$R_\varphi$ multiplies $V_+,V_-,v_3$ by $e^{i\varphi},e^{-i\varphi},1$. So
it multiplies the first two terms by $e^{i\varphi}$ and the third by
$e^{2i\varphi}$. Compare with \eqref{eq:harm} and use uniqueness in
Lemma~\ref{lem:trig}.
\end{proof}

\subsection{Normalised parameters}\label{sec:bounds}
Let $\theta\in\mathcal I$. By Lemma~\ref{lem:spectral}, $\eta>2$,
$\frac14<t<1$ and $Z>t^2>S$. Put
\begin{gather*}
 \Lambda=\frac{\eta_0}t=\frac{4Z}{t^2},\qquad
 \varsigma=\frac S{t^2}\in(0,1),\qquad
 x=\Lambda-4,\qquad \rho=\frac x{1-\varsigma},\\
 T=\Lambda+2+2\varsigma,\qquad \vartheta=\frac\rho{\rho+4},\qquad
 h=\eta^2 .
\end{gather*}
Then $x>0$ and $\rho\ge x$. Thus $\eta=t(\Lambda+2)$ and $\eta_0=t\Lambda$. In these
parameters
\begin{equation}\label{eq:Zdict}
\begin{gathered}
 Z-t^2=\tfrac14t^2x,\qquad Z+t^2=\tfrac14t^2(\Lambda+4),\qquad
 t^2-S=t^2(1-\varsigma),\\
 Z-S=\tfrac14t^2(1-\varsigma)(\rho+4),\qquad
 2Z+t^2+S=\tfrac12t^2T,\qquad \vartheta=\frac{Z-t^2}{Z-S}.
\end{gathered}
\end{equation}
We shall use
without comment the relations
\[
 \varsigma\rho=\rho-x,\qquad \Lambda=\rho+4-\varsigma\rho,\qquad
 \Lambda-4\varsigma=(1-\varsigma)(\rho+4),\qquad
 T+\varsigma\rho=\rho+6+2\varsigma .
\]
Table~\ref{tab:symbols3} lists the notation of this section.

\begin{table}[htbp]\centering\small
\renewcommand{\arraystretch}{1.12}
\begin{tabular}{@{}lp{76mm}l@{}}
\toprule
Symbol & Meaning & Defined in\\\midrule
$\eta_0,\mathsf k$ & $\eta-2t=4Z/t$, $c\eta_0/s$ & \S\ref{sec:coords}\\
$E=(E_+,E_-,E_3)$ & real polar vector of $C_g$ & \eqref{eq:E3}\\
$V_\pm$ & $v_\pm E_3/E_\pm$, normalised coordinates & \eqref{eq:AB}\\
$\zeta_\pm$ & values of $\zeta$ at the fixed points of $g$ &
\eqref{eq:eab}\\
$\Lambda,\varsigma,x,\rho,T,\vartheta,h$ & normalised spectral
parameters & \S\ref{sec:bounds}\\
$\mathsf G,\beta_0,j,\kappa_1$ & $E_3^2/(2E_+E_-)$,
$\frac12\log(E_-/E_+)$ and the quantities in their closed forms &
Lemma~\ref{lem:constants}\\
$\chi_D$ & angle with $\tan\chi_D=\kappa_D$ & \eqref{eq:qpm}\\
$\zeta=d-i\varepsilon$, $w=X+iY$ & coordinates of the projection to $C_g$ &
\S\ref{sec:slices}\\
$\mathbb D_g$ & disc with centre $iY_c$ and radius $2/\eta$ &
\S\ref{sec:slices}\\
$C_w$ & slice at $w$ & \S\ref{sec:slices}\\
$\Omega,\Omega_0,\omega_0$ & bound for $|2y-w|^2$, $\Omega-\eta_0^2$,
$\Omega_0/\Lambda$ & \eqref{eq:Om}, \S\ref{sec:cone2}\\
$\mathsf N,\varkappa,\varkappa^*$ & $1+|\zeta|^2$, $\mathsf G\mathsf N$, upper bound for
$c\varkappa$ & \eqref{eq:nu}\\
$\mu_0$ & $1-\varkappa\cosh2\beta_0$ & Prop.~\ref{prop:nustar}\\
$\mathsf e,\mathsf r$ & $\sqrt{1+\varepsilon^2}$, radius of the circle &
Lemma~\ref{lem:circle}\\
$\mathsf A$ & $1-\varkappa+\frac12\varepsilon^2$ & Prop.~\ref{prop:scalar}\\
$\mathsf a,\mathsf Q$ & lower bound for $\Lambda\mathsf A/(\varsigma\vartheta)$ and a
term in it & \eqref{eq:adef}\\
$\mathsf P$ & factor on the right side of \eqref{eq:E} & \eqref{eq:E}\\
\bottomrule
\end{tabular}
\caption{Notation for the estimates.}\label{tab:symbols3}
\end{table}

\begin{lemma}[the trace relation]\label{lem:trace}
We have
\begin{equation}\label{eq:tracex}
 x^2=8t^2(1-\varsigma)\,T,\qquad\text{that is,}\qquad 8t^2=\frac{\rho x}T .
\end{equation}
Consequently
\begin{enumerate}[label=\textup{(\alph*)},leftmargin=2em]
\item $8\delta=t^2(\Lambda+4\varsigma)$, so $t^2(\Lambda+4\varsigma)\le1$ and
$h=t^2(\Lambda+2)^2\le(\Lambda+2)^2/\Lambda$;
\item $\rho x(x+6)\ge8h>32$, $\ \rho x\le 8(\Lambda+2)/\Lambda$ and
$4<\Lambda<\frac{36}5$.
\end{enumerate}
\end{lemma}

\begin{proof}
Inserting \eqref{eq:Zdict} in \eqref{eq:tracerel} gives
$\frac1{16}t^4x^2=\frac12t^6(1-\varsigma)T$, which is \eqref{eq:tracex}.

(a) We have $8\delta=4(Z+S)=t^2\Lambda+4S$, and
$\delta\le\frac18$ by \eqref{eq:range}.

(b) By \eqref{eq:tracex} and $T\ge\Lambda+2=x+6$,
$h=\rho x(\Lambda+2)^2/(8T)\le\rho x(x+6)/8$, and $h=\eta^2>4$. By (a),
\[
 \rho x=8Tt^2\le8\,\frac{\Lambda+2+2\varsigma}{\Lambda+4\varsigma}
 \le8\,\frac{\Lambda+2}\Lambda .
\]
Since $\rho\ge x$, this gives $\Lambda(\Lambda-4)^2\le8(\Lambda+2)$. The
quotient $\Lambda(\Lambda-4)^2/(\Lambda+2)$ increases for $\Lambda\ge4$,
and at $\Lambda=\frac{36}5$ we have
$\Lambda(\Lambda-4)^2=73.728>73.6=8(\Lambda+2)$.
\end{proof}

Let $\chi_D=\arctan\kappa_D$. By Lemma~\ref{lem:Npm}, \eqref{eq:kappa} and
$N_+^2+N_-^2=1+r^2$,
\begin{equation}\label{eq:qpm}
\kappa_D=\frac{N_++rN_-}{rN_+-N_-},\qquad
\sin\chi_D=\frac{N_++rN_-}{1+r^2},\qquad \cos\chi_D=\frac{rN_+-N_-}{1+r^2}.
\end{equation}
By Lemma~\ref{lem:cone}, $\chi_D=\chi_0+\chi_1$ is the largest Hermitian
angle between $\nu_+$ and a point of $\overline D$.

\begin{lemma}[closed forms]\label{lem:constants}
Put $\mathsf G=E_3^2/(2E_+E_-)$, $e^{2\beta_0}=E_-/E_+$ and
\[
 j=\frac{2St^2}{Z-S}=\frac{\varsigma\rho^2}{T(\rho+4)},\qquad
 \kappa_1=\frac{x(\rho+4)}{16c^2(\Lambda+4)} .
\]
Then
\begin{gather*}
 \mathsf G=\frac{c\,Z(t^2-S)}{t^2(Z-S)}=\frac{c\,\Lambda}{\rho+4},\qquad
 \cosh2\beta_0=c\,(1+j),\\
 \sinh2\beta_0=\frac{sy\,(Z-t^2+2St^2)}{t(Z-S)}=\sqrt\varsigma\;y\,\vartheta\,
 \Bigl(1+\frac{\varsigma\rho}T\Bigr)>0,\\
 0<-\cos2\chi_D\le\frac{s(Z-S)}{4c^2\sin\theta},\qquad
 0<-\cos2\chi_D\,\sinh2\beta_0\le c\,j\,\kappa_1 .
\end{gather*}
\end{lemma}

\begin{proof}
\emph{The two forms of the parameters.} By \eqref{eq:Zdict} and
\eqref{eq:tracex}, $2St^2=2\varsigma t^4=\varsigma t^2\rho x/(4T)$. Dividing by
$Z-S$ and by $Z-t^2$ gives
\begin{equation}\label{eq:jforms}
 \frac{2St^2}{Z-S}=\frac{\varsigma\rho^2}{T(\rho+4)},\qquad
 \frac{2St^2}{Z-t^2}=\frac{\varsigma\rho}T .
\end{equation}
So the two expressions for $j$ agree, and those for $\mathsf G$ and
$\sinh2\beta_0$ agree by \eqref{eq:Zdict}.

\emph{The coordinates of $E$.} Put $m_\pm=N_\pm(ct\mp sy)$. By
\eqref{eq:ctsy}, $E_\pm=m_\pm/(t^2-S)$. Hence $e^{2\beta_0}=m_-/m_+$ and
$m_+m_-=N_+N_-(t^2-S)$, so
\[
 \cosh2\beta_0=\frac{m_-^2+m_+^2}{2N_+N_-(t^2-S)},\qquad
 \sinh2\beta_0=\frac{m_-^2-m_+^2}{2N_+N_-(t^2-S)} .
\]
By Lemma~\ref{lem:Npm}, $2N_+N_-=(Z-S)/(cS)$ and $E_3^2=Z/(St^2)$. Therefore
\[
 \mathsf G=\frac{E_3^2(t^2-S)}{2N_+N_-}=\frac{c\,Z(t^2-S)}{t^2(Z-S)} .
\]
By Lemma~\ref{lem:Npm} and \eqref{eq:delta},
\[
 N_+^2+N_-^2=\frac{Z+S}S,\qquad
 N_+^2-N_-^2=\frac{2\sin\theta}s=\frac{y(Z+t^2)}{sct}.
\]
Since $(ct\mp sy)^2=(t^2+S-2St^2)\mp2csty$ and $y^2=1-t^2$, $c^2=1-S$, we get
\begin{align*}
 S(m_+^2+m_-^2)&=(Z+S)(t^2+S-2St^2)-2S(1-t^2)(Z+t^2)\\
 &=(t^2-S)(Z-S+2St^2),\\
 \frac{sct}y\,(m_-^2-m_+^2)&=2(1-S)t^2(Z+S)-(Z+t^2)(t^2+S-2St^2)\\
 &=(t^2-S)(Z-t^2+2St^2).
\end{align*}
This gives the formulas for $\cosh2\beta_0$ and $\sinh2\beta_0$. The latter is
positive because $Z>t^2$.

\emph{The angle $\chi_D$.} By \eqref{eq:qpm} and Lemma~\ref{lem:Npm},
\[
\cos2\chi_D=\frac{(r^2-1)(N_+^2-N_-^2)-4rN_+N_-}{(1+r^2)^2}
 =-\frac{2(r^2-1)}{cs(1+r^2)^2}\bigl(\sqrt Z-c\sin\theta\bigr).
\]
Since $Z-c^2\sin^2\theta=\delta^2$, $1+r^2=2\delta/S$ and
$r^2-1=(Z-S)/S>0$, this equals
$-s(Z-S)/\bigl(2c(\sqrt Z+c\sin\theta)\bigr)$, and
$\sqrt Z>c\sin\theta$. This gives the bound for $-\cos2\chi_D$.
Multiply it by $\sinh2\beta_0$ and use
$2ct\sin\theta=y(Z+t^2)$. The result is
\[
 \frac{S(Z-t^2+2St^2)}{2c(Z+t^2)}
 =\frac{S\,x\,(\rho+6+2\varsigma)}{2c(\Lambda+4)T}
 =c\,j\,\kappa_1\,\frac{(1-\varsigma)(\rho+6+2\varsigma)}T ,
\]
where the first equality follows from \eqref{eq:Zdict} and
\eqref{eq:jforms}. Finally
$(1-\varsigma)(\rho+6+2\varsigma)=x+(1-\varsigma)(6+2\varsigma)\le T$.
\end{proof}

\begin{remark}\label{rem:meaning}
The constants $\mathsf G$ and $\beta_0$ have a geometric meaning. They describe
the position of the polar vector $E$ with respect to $P$ and the
two $R$-invariant complex lines through $P$. In particular
\[
 \frac{\mathsf G}{\cosh2\beta_0}=\frac{E_3^2}{E_+^2+E_-^2}
 =\tanh^2\frac{d(P,C_g)}2 .
\]
Since $r^2-1=(Z-S)/S$, the formula for $\cosh2\beta_0$ reads
\[
 \frac{E_+^2+E_-^2}{2E_+E_-}=\cos\frac\pi n\,
 \Bigl(1+\frac{2\cos^2\psi}{r^2-1}\Bigr).
\]
By \eqref{eq:cosine} the entries $N_\pm$ of $N$ satisfy the same formula with
$1$ in place of $\cos^2\psi$.
\end{remark}

\subsection{Complex slices of the half-space}\label{sec:slices}
For a negative vector $v$, put
\begin{equation}\label{eq:zetaw}
 \zeta(v)=\frac{2v_3-V_+-V_-}{V_+-V_-}\in\C\cup\{\infty\},\qquad
 w(v)=2y-\mathsf k\,\zeta(v).
\end{equation}
For finite $w=X+iY$ let $C_w$ be the projective line consisting of the $[v]$
with
\begin{equation}\label{eq:line}
 V_+(1+\zeta)+V_-(1-\zeta)=2v_3,\qquad
 \zeta=\frac{2y-w}{\mathsf k}=d-i\varepsilon,\qquad
 d=\frac{2y-X}{\mathsf k},\quad \varepsilon=\frac Y{\mathsf k}.
\end{equation}
These are the lines through $[E]$ other than the line $V_+=V_-$, so they are
orthogonal to $C_g$.
We use the intersection of $C_w$ with $\B$ whenever we speak of a slice in $\CH$.
Define the disc
\[
 \mathbb D_g=\{w:|w-iY_c|\le 2/\eta\},\qquad Y_c=\eta-2/\eta .
\]

\begin{lemma}\label{lem:slices}
\begin{enumerate}[label=\textup{(\alph*)},leftmargin=2em]
\item The quotient $\zeta(v)$ is defined for every negative $v$,
$\Sigma^+=\{\Im w>0\}$, and $\{w(v)=w\}=C_w$ on negative lines.
\item $\mathcal H=\{[v]\in\B:w(v)\in\mathbb D_g\}
=\bigcup_{w\in\mathbb D_g}(C_w\cap\B)$,
and $\mathbb D_g\subset\{0\le Y\le\eta,\ \lvert X\rvert\le 2/\eta\}$.
\item $C_w$ meets the ball if and only if
$\mathsf G\bigl((1+|\zeta|^2)\cosh2\beta_0+2d\sinh2\beta_0\bigr)>1$.
\end{enumerate}
\end{lemma}

\begin{proof}
(a) If $V_+=V_-$ and $2v_3=V_++V_-$, then $v$ is a multiple of $E$, which is
positive. By \eqref{eq:eab},
$\ip v{e_\pm}=\frac12(V_+-V_-)\bigl(\zeta(v)-\zeta_\pm\bigr)$ if $V_+\ne V_-$.
Since $2y-\mathsf k\zeta_\pm=\pm i\kappa_L$, this gives
\begin{equation}\label{eq:wmeaning}
 \frac{\ip v{e_-}}{\ip v{e_+}}
 =\frac{w(v)+i\kappa_L}{w(v)-i\kappa_L} .
\end{equation}
Hence $\Phi(v)>0$ if and only if $\Im w(v)>0$. If $V_+=V_-$, then
$\ip v{e_+}=\ip v{e_-}$ and $\Phi(v)=0$. The last statement follows from
\eqref{eq:zetaw}.

(b) By Lemma~\ref{lem:Hsimple}, $v\in\mathcal H$ if and
only if $|\ip v{e_-}|\ge L^2|\ip v{e_+}|$. Since $L>1$, this excludes
$V_+=V_-$, and by \eqref{eq:wmeaning} it means
$\lvert w+i\kappa_L\rvert\ge L^2\lvert w-i\kappa_L\rvert$. This
Apollonius disc has centre $i\kappa_L(L^4+1)/(L^4-1)$ and radius
$2\kappa_LL^2/(L^4-1)$; since $L^4-1=L^2\kappa_L\eta$ and
$L^2+L^{-2}=\eta^2-2$, it is $\mathbb D_g$. Its lowest point is
$i\kappa_L^2/\eta$, its highest $i\eta$.

(c) By \eqref{eq:line} and \eqref{eq:AB} a polar vector of $C_w$ is
\[
 \Bigl(\frac{E_3(1+\bar\zeta)}{2E_+},\ \frac{E_3(1-\bar\zeta)}{2E_-},\ 1\Bigr).
\]
Since $E_3^2/E_\pm^2=2\mathsf Ge^{\pm2\beta_0}$ and
$|1\pm\zeta|^2=1+|\zeta|^2\pm2d$, its norm is
$\mathsf G\bigl((1+|\zeta|^2)\cosh2\beta_0+2d\sinh2\beta_0\bigr)-1$. A complex
line meets the ball if and only if its polar vector is positive.
\end{proof}

\emph{Geometric meaning of $w$.} In \eqref{eq:wmeaning}
both inner products depend only on the component of $v$ in the
span of $e_+$ and $e_-$. Their ratio is a projective coordinate on
$C_g$. Hence $w(v)$ records the orthogonal projection of $[v]$ onto
$C_g$, and a nonempty slice is perpendicular to $C_g$ at the point
with coordinate $w$.

\begin{figure}[htbp]
\centering
\begin{tikzpicture}[scale=1.95,font=\small,>=stealth]
  \draw[->,black!55] (-1.55,0) -- (1.65,0) node[right] {$X=\Re w$};
  \draw[->,black!55] (0,-1.0) -- (0,2.45) node[above] {$Y=\Im w$};
  \node[above right,wallink,font=\scriptsize] at (-1.55,0) {$\Sigma$ ($Y=0$)};
  \draw[wallink,densely dashed] (0,1) circle[radius=1];
  \node[left,wallink,font=\scriptsize] at (-0.98,0.68)
    {limit at $\theta_B$};
  \fill[capink!14] (0,1.2198) circle[radius=0.9302];
  \draw[capink,thick] (0,1.2198) circle[radius=0.9302];
  \begin{scope}
    \clip (-1.55,-1.0) rectangle (1.65,2.45);
    \draw[black!65,dashdotted,thick] (4.5858,0) circle[radius=4.6531];
  \end{scope}
  \node[right,black!70,font=\scriptsize] at (0.6,2.36) {$\partial C_g$};
  \node[black!70,font=\scriptsize] at (-0.88,-0.5) {$C_w$ meets $\B$};
  \node[black!70,font=\scriptsize] at (0.95,-0.5) {$C_w\cap\B=\varnothing$};
  \fill[wallink] (0,0) circle[radius=0.8pt] node[below right,font=\scriptsize]
    {$0$};
  \fill (0,0.7890) circle[radius=0.9pt] node[left,font=\scriptsize]
    {$i\kappa_L$};
  \fill (0,-0.7890) circle[radius=0.9pt] node[left,font=\scriptsize]
    {$-i\kappa_L$};
  \fill[capink] (0,1.2198) circle[radius=0.9pt]
    node[left,font=\scriptsize] {$iY_c$};
  \fill[capink] (0,0.2895) circle[radius=0.9pt]
    node[below right,font=\scriptsize,xshift=1pt,yshift=0pt,fill=white,inner sep=0.8pt]
    {$i\kappa_L^2/\eta$};
  \fill[capink] (0,2.1500) circle[radius=0.9pt]
    node[above right,font=\scriptsize] {$i\eta$};
  \fill[capink] (0.9302,1.2198) circle[radius=0.9pt]
    node[right,font=\scriptsize,xshift=2pt] {$\frac{2}{\eta}+iY_c$};
  \fill[capink] (-0.9302,1.2198) circle[radius=0.9pt]
    node[left,font=\scriptsize,xshift=-3pt] {$-\frac{2}{\eta}+iY_c$};
  \node[capink] at (-0.45,0.98) {$\mathbb D_g$};
\end{tikzpicture}
\caption{Projection onto $C_g$ at $n=16$, $\theta=0.338$, with
$\eta\approx2.15$. The shaded disc $\mathbb D_g$ gives the condition
for membership in $\mathcal H$. Only the part on the exterior side
of the dash-dotted circle corresponds to slices meeting $\B$.
The dashed circle bounds the limiting disc at $\theta_B$.}
\label{fig:apollonius}
\end{figure}
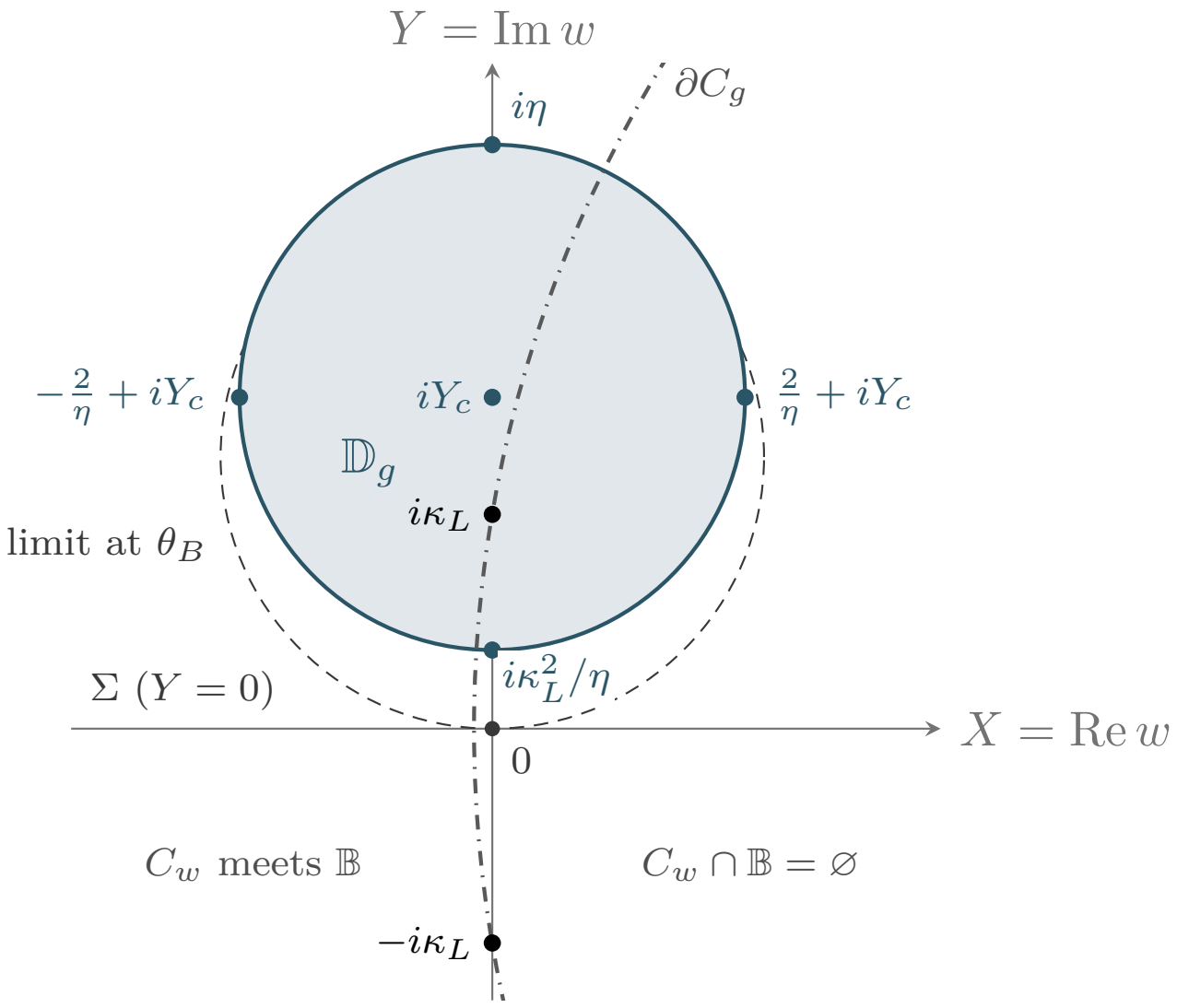

The fixed points $[e_\pm]$ have coordinates $\pm i\kappa_L$ and
$w(P)=\infty$. The coordinate domain of $C_g$ is bounded by the circle on
which equality holds in Lemma~\ref{lem:slices}(c), and this circle passes
through $\pm i\kappa_L$. Within this domain the real axis
represents $\Sigma$, and the upper half-plane represents $\Sigma^+$.
The action of $g$ multiplies the ratio in \eqref{eq:wmeaning} by
$L^2$. Thus the slices of $g\Sigma$ have $w\in\partial\mathbb D_g$.
Figures~\ref{fig:wall} and~\ref{fig:apollonius} show the same
projection in two coordinates.

As $\theta\downarrow\theta_B$, $\eta\to2$ and $\kappa_L\to0$.
The discs $\mathbb D_g$ tend to the unit disc centred at $i$, tangent
to the real axis at $0$.

\subsubsection{Normalised coordinates on a slice}\label{ssec:normslice}
For points of the ball we normalise $v_3=1$. By Lemma~\ref{lem:xicoords},
$2\mathsf k\,|\xi_1(v)|=|V_++\overline V_-|$ and
$2\mathsf k\,|\xi_2(v)|=|V_+V_-|$, so
\begin{equation}\label{eq:W3V}
 v\in\mathcal M\iff |V_++\overline V_-|>2\,|V_+V_-| .
\end{equation}
In terms of $\mathsf G$ and $\beta_0$, the ball is described by
\begin{equation}\label{eq:Vball}
 |V_\pm|^2=2\mathsf G\,e^{\pm2\beta_0}\,|v_\pm|^2,\qquad
 |v_+|^2+|v_-|^2\le1 .
\end{equation}

We need three bounds for $w\in\mathbb D_g$, where $|w-iY_c|\le2/\eta$,
$Y_c=\eta-2/\eta$ and $Y_c^2=h-4+4/h$. As
$(x_1+x_2)^2\le\frac32x_1^2+3x_2^2$,
\begin{align}
 |2y-w|^2&\le\tfrac32(4y^2+Y_c^2)+\tfrac{12}h
 =\tfrac32h+\tfrac{18}h-6t^2=:\Omega,\label{eq:Om}\\
 (2y-X)^2&\le6y^2+\tfrac{12}h\le9-6t^2 .\label{eq:Dm}
\end{align}
The convex function $(2y-X)^2+\frac12Y^2$ is largest on the boundary,
where $X=-\frac2\eta\cos\phi$ and $Y=Y_c+\frac2\eta\sin\phi$. There it is at
most $4y^2+\frac12Y_c^2+\frac4h+\frac2\eta\sqrt{16y^2+Y_c^2}$. Since
$\frac2\eta\sqrt{x_1}\le\frac8h+\frac18x_1$ for $x_1\ge0$, we get
\begin{equation}\label{eq:Hm}
 (2y-X)^2+\tfrac12Y^2\le6y^2+\tfrac58Y_c^2+\tfrac{12}h
 =\tfrac72-6t^2+\tfrac58h+\tfrac{29}{2h}.
\end{equation}

\subsection{The key inequality and the cone condition (W2)}\label{sec:cone2}
Put $\Omega_0=\Omega-\eta_0^2$ and $\omega_0=\Omega_0/\Lambda$. With
$t^2=h/(\Lambda+2)^2$,
\begin{equation}\label{eq:Om0}
 \Omega_0=\frac{h\,\Lambda(\Lambda+12)}{2(\Lambda+2)^2}+\frac{18}h .
\end{equation}

\begin{lemma}[the key inequality]\label{lem:key}
$\Omega_0\le\dfrac{4\rho\Lambda}{\rho+4}$ and $0<\omega_0\le\frac52$.
\end{lemma}

\begin{proof}
Put $\mathsf q=(\Lambda+2)(\Lambda-4)$. By Lemma~\ref{lem:trace}(b),
$\rho\ge8h/\mathsf q$, so it suffices to show
$\Omega_0\le8\Lambda h/(2h+\mathsf q)$. Fix $\Lambda$ and treat $h$ as an
independent variable. The left side is
convex in $h$ and the right side is concave, so it suffices to prove the
inequality at the two ends of an interval containing $h$. As upper end we take
$h_2=(\Lambda+2)^2/\Lambda$ (Lemma~\ref{lem:trace}(a)). As lower end we
take $4$ if $\Lambda\le6$, and $h_1=\frac18x^2(\Lambda+2)$ if
$\Lambda\ge6$. Indeed, $h=x^2(\Lambda+2)^2/\bigl(8(1-\varsigma)T\bigr)$ by
\eqref{eq:tracex}, and
$(1-\varsigma)T=(1-\varsigma)\bigl(\Lambda+4-2(1-\varsigma)\bigr)\le\Lambda+2$.

\emph{The end $h=4$, $\Lambda=6-\upsilon$, $0\le\upsilon<2$.} The right
side is $32/(\Lambda-2)=64/(8-2\upsilon)$. The left side is
\[
 2+\frac{88-16\upsilon}{(8-\upsilon)^2}+\frac92
 \le\frac{13}2+\frac{88-16\upsilon}{64-16\upsilon}
 =\frac{15}2+\frac3{8-2\upsilon}.
\]
The difference is at least
$\frac{61}{8-2\upsilon}-\frac{15}2\ge\frac{61}8-\frac{15}2=\frac18$.

\emph{The end $h=h_2$.} The left side is
$\frac{\Lambda+12}2+\frac{18\Lambda}{(\Lambda+2)^2}\le\frac\Lambda2+8$, and
the right side is $8\Lambda(\Lambda+2)/(\Lambda^2-2\Lambda+4)$. So we need
$\frac12\Lambda^3-\Lambda^2-30\Lambda+32\le0$. This function is convex on
$[4,\frac{36}5]$ and negative at both ends, with values $-72$ and less
than $-49$.

\emph{The end $h=h_1$, $2\le x\le\frac{16}5$.} The right side is $4x$.
Multiplying the difference of the two sides by $x+6$, we need
\[
 24x-\tfrac54x^3-\tfrac1{16}x^4-\tfrac{144}{x^2}\ge0 .
\]
The left side is concave in $x$. It is $1$ at $x=2$ and greater than
$15$ at $x=\frac{16}5$.

\emph{The bound for $\omega_0$.} For fixed $\Lambda$, $\omega_0$ is convex
in $h$. At $h=4$ and $h=h_2$ it equals
$\frac{2(\Lambda+12)}{(\Lambda+2)^2}+\frac9{2\Lambda}$ and
$\frac12+\frac6\Lambda+\frac{18}{(\Lambda+2)^2}$, respectively. Both
decrease with $\Lambda$, and at $\Lambda=4$ they are less than $\frac52$ and
equal to $\frac52$, respectively.
\end{proof}

Fix $w\in\mathbb D_g$, let $\zeta$ be as in \eqref{eq:line}, and put
$\mathsf N=1+|\zeta|^2$ and $\varkappa=\mathsf G\mathsf N$. Since
$1/\mathsf k^2=\varsigma/(c^2\Lambda^2)$ and
$c^2=1-S=1-\varsigma\eta_0^2/\Lambda^2$, Lemma~\ref{lem:constants} and
\eqref{eq:Om} give
\begin{equation}\label{eq:nu}
 c\,\varkappa=\frac{\Lambda}{\rho+4}
 \Bigl(1+\frac{\varsigma\,(|2y-w|^2-\eta_0^2)}{\Lambda^2}\Bigr)
 \le\varkappa^*:=\frac{\Lambda+\varsigma\omega_0}{\rho+4}.
\end{equation}

\begin{prop}\label{prop:nustar}
We have $\varkappa^*\bigl(1+j(1+\kappa_1)\bigr)<1$ and
\[
 \varkappa^*\le1-\varsigma\vartheta^2,\qquad
 \mu_0:=1-\varkappa\cosh2\beta_0\ \ge\
 \frac{2\varsigma\vartheta^2(\Lambda+4\varsigma)}{(\rho+4)T}>0 .
\]
In particular $\varkappa<1$.
\end{prop}

\begin{proof}
Multiplying $1-\varkappa^*(1+j(1+\kappa_1))$ by
$T(\rho+4)^2/\varsigma$ gives
\[
 T\bigl[(4-\omega_0)\rho-4\omega_0\bigr]
 +\rho^2\bigl[2+2\varsigma-\varsigma\omega_0
 -\kappa_1(\Lambda+\varsigma\omega_0)\bigr].
\]
The first bracket is nonnegative by Lemma~\ref{lem:key}. In the second,
$2+2\varsigma-\varsigma\omega_0\ge\frac32$ because $\omega_0\le\frac52$ and
$\varsigma<1$, and
$\Lambda+\varsigma\omega_0\le\Lambda+\frac52$. By
Lemma~\ref{lem:trace}(b), $\rho x\le8(\Lambda+2)/\Lambda$, and
$c^2>\frac9{10}$, so
\[
 \kappa_1\le\frac{10}9\cdot
 \frac{8(\Lambda+2)/\Lambda+4(\Lambda-4)}{16(\Lambda+4)}
 =\frac5{18}\cdot\frac{\Lambda^2-2\Lambda+4}{\Lambda(\Lambda+4)} .
\]
The function $\frac32\Lambda(\Lambda+4)
-\frac5{18}(\Lambda^2-2\Lambda+4)(\Lambda+\frac52)$ is concave on
$[4,\frac{36}5]$, and at the ends it is greater than $26$ and $9$,
respectively. So the second bracket is positive.

By Lemma~\ref{lem:key},
$\varkappa^*\le\frac1{\rho+4}\bigl(\Lambda+\frac{4\varsigma\rho}{\rho+4}\bigr)
=1-\varsigma\vartheta^2$, because $\Lambda=\rho+4-\varsigma\rho$. Hence
$\mu_0\ge1-(1-\varsigma\vartheta^2)(1+j)$. With
$j=\varsigma\rho\vartheta/T$ the right side equals
$\frac{2\varsigma\vartheta^2}T(1+\varsigma-2\varsigma\vartheta)$, and
$1+\varsigma-2\varsigma\vartheta=(\Lambda+4\varsigma)/(\rho+4)$. Finally
$\varkappa\le\varkappa\cosh2\beta_0<1$.
\end{proof}

\begin{thm}[the cone condition]\label{thm:cone}
Let $n\ge10$ and $\theta\in\mathcal I$. Then \textup{(W2)} holds:
$\mathcal H\subset\Vc_+$. Equivalently, hypothesis \textup{(ii)} of
Proposition~\ref{thm:wedge} holds.
\end{thm}

\begin{proof}
\emph{No slice meets the boundary of the cone.} Suppose that for some
$w\in\mathbb D_g$ the slice $C_w$ contains a point $v=(v_+,v_-,1)$ of the
closed ball with $|v_+|=\kappa_D|v_-|$. Then $|v_+|\le\sin\chi_D$ and
$|v_-|\le\cos\chi_D$. By \eqref{eq:line}, \eqref{eq:Vball} and the
Cauchy--Schwarz inequality,
\begin{align*}
 4&\le2\mathsf G\bigl(e^{\beta_0}\sin\chi_D|1+\zeta|
 +e^{-\beta_0}\cos\chi_D|1-\zeta|\bigr)^2\\
 &\le2\mathsf G\cdot2\mathsf N\bigl(e^{2\beta_0}\sin^2\chi_D
 +e^{-2\beta_0}\cos^2\chi_D\bigr)
 =4\varkappa\bigl(\cosh2\beta_0-\cos2\chi_D\sinh2\beta_0\bigr),
\end{align*}
because $|1+\zeta|^2+|1-\zeta|^2=2\mathsf N$. By
Lemma~\ref{lem:constants}, \eqref{eq:nu} and
Proposition~\ref{prop:nustar}, the last expression is at most
$4\varkappa^*(1+j(1+\kappa_1))<4$, a contradiction.

\emph{Conclusion.} By Lemma~\ref{lem:slices}(b), $\mathcal H$ does not
meet $\{|v_+|=\kappa_D|v_-|\}$. The half-space $\mathcal H$, a closed
half-space in $\B$, is connected, so it lies in $\Vc_+$ or in
$\{|v_+|<\kappa_D|v_-|\}$. It contains $gP=RJP$, whose first two
coordinates have moduli proportional to $N_+$, $N_-$. By
\eqref{eq:qpm}, $N_+/N_->\kappa_D$ is equivalent to
$r(N_+^2-N_-^2)>2N_+N_-$, that is, by Lemma~\ref{lem:Npm}, to
$c\sin\theta\sqrt Z>\delta-S$. Using
$c^2\sin^2\theta=2\delta-\delta^2-S$, the difference of the squares of
the two sides is $\delta\bigl(\delta(3-2\delta+S)-2S\bigr)$. Since
$S<\delta\le\frac18$, we have $3-2\delta+S>2$ and
$\delta(3-2\delta+S)-2S>2(\delta-S)>0$. So $gP\in\Vc_+$, and
$\mathcal H\subset\Vc_+$. The last assertion is
Lemma~\ref{lem:wedgeforms}(b).
\end{proof}

\subsection{The harmonic condition (W3)}\label{sec:harmonic}

\subsubsection{Completing the square on a slice}

\begin{lemma}[the circle lemma]\label{lem:circle}
Let $\zeta=d-i\varepsilon$ with $d,\varepsilon\in\R$, let
$\mathsf N=1+|\zeta|^2$ and $\mathsf e=\sqrt{1+\varepsilon^2}$, and let
$V_\pm\in\C$ satisfy $V_+(1+\zeta)+V_-(1-\zeta)=2$. Then
$\mathsf N\mathsf r^2=2(|V_+|^2+|V_-|^2)-4/\mathsf N$ defines a real number
$\mathsf r\ge0$, and
\[
 |V_++\overline V_-|\ \ge\ \frac{2\mathsf e}{\mathsf N}
 -\frac{\mathsf r\,|d|}{\mathsf e} .
\]
\end{lemma}

\begin{proof}
Put $U_\pm=V_+\pm V_-$. Then $U_+=2-\zeta U_-$ and
\begin{gather*}
 |V_++\overline V_-|^2=(\Re U_+)^2+(\Im U_-)^2,\\
 2(|V_+|^2+|V_-|^2)=|U_-|^2+|2-\zeta U_-|^2
 =\mathsf N\Bigl|U_--\frac{2\bar\zeta}{\mathsf N}\Bigr|^2+\frac4{\mathsf N} .
\end{gather*}
So $U_-=2\bar\zeta/\mathsf N+\mathsf re^{i\phi}$ for some $\phi$: for fixed
$|V_+|^2+|V_-|^2$ the point $U_-$ lies on a circle. Here
\[
 \Re U_+=\frac2{\mathsf N}-\mathsf r(d\cos\phi+\varepsilon\sin\phi),\qquad
 \Im U_-=\frac{2\varepsilon}{\mathsf N}+\mathsf r\sin\phi .
\]
In the sum of the squares the terms linear in $\varepsilon\sin\phi$ cancel:
\[
 |V_++\overline V_-|^2=\frac{4\mathsf e^2}{\mathsf N^2}
 -\frac{4\mathsf rd\cos\phi}{\mathsf N}
 +\mathsf r^2\bigl[(d\cos\phi+\varepsilon\sin\phi)^2+\sin^2\phi\bigr].
\]
Since $d\cos\phi=(d\cos\phi+\varepsilon\sin\phi)-\varepsilon\sin\phi$, the
Cauchy--Schwarz inequality gives
$d^2\cos^2\phi\le\mathsf e^2\bigl[(d\cos\phi+\varepsilon\sin\phi)^2+\sin^2\phi\bigr]$.
So the right side is at least
$\bigl(\frac{2\mathsf e}{\mathsf N}-\frac{\mathsf rd\cos\phi}{\mathsf e}\bigr)^2$.
\end{proof}

\begin{prop}[a scalar criterion]\label{prop:scalar}
Let $v\in\mathcal H$ and $w=w(v)$, with $\varkappa,d,\varepsilon$ and
$\mu_0$ as above, and put $\mathsf A=1-\varkappa+\frac12\varepsilon^2$. If
$\mathsf A>0$ and
\begin{equation}\label{eq:II}
 \varkappa\,d^4\sinh^22\beta_0
 <4\mathsf A\bigl(\mathsf A^2+d^2\mu_0\bigr),
\end{equation}
then $v\in\mathcal M$.
\end{prop}

\begin{proof}
Normalise $v_3=1$ and put $\gamma_1=2|v_+v_-|\le1$ and
$\gamma_2=\sqrt{1-\gamma_1^2}$. As $|v_+|^2+|v_-|^2\le1$, also
$\bigl||v_+|^2-|v_-|^2\bigr|\le\gamma_2$. By \eqref{eq:Vball},
$|V_+V_-|=\mathsf G\gamma_1$ and
$|V_+|^2+|V_-|^2\le2\mathsf G(\cosh2\beta_0+\gamma_2\sinh2\beta_0)$. Hence in
Lemma~\ref{lem:circle}
\[
 \tfrac14\mathsf N^2\mathsf r^2
 \le\varkappa(\cosh2\beta_0+\gamma_2\sinh2\beta_0)-1
 =\varkappa\gamma_2\sinh2\beta_0-\mu_0 ;
\]
in particular the right side is nonnegative. By \eqref{eq:W3V} and
Lemma~\ref{lem:circle}, multiplied by $\frac12\mathsf N\mathsf e$, it
suffices that
\[
 \mathsf e(\mathsf e-\varkappa\gamma_1)
 >|d|\sqrt{\varkappa\gamma_2\sinh2\beta_0-\mu_0}.
\]
We have $\varkappa<1$ by Proposition~\ref{prop:nustar},
$\gamma_1\le1-\frac12\gamma_2^2$ and
$1\le\mathsf e\le1+\frac12\varepsilon^2$. Therefore
\[
 \mathsf e(\mathsf e-\varkappa\gamma_1)
 \ge\mathsf e^2-\mathsf e\varkappa+\tfrac12\varkappa\gamma_2^2
 \ge\mathsf A+\tfrac12\varkappa\gamma_2^2 .
\]
Finally
$(\mathsf A+\frac12\varkappa\gamma_2^2)^2
\ge\mathsf A^2+\mathsf A\varkappa\gamma_2^2$ and
\[
 d^2\varkappa\gamma_2\sinh2\beta_0\le\mathsf A\varkappa\gamma_2^2
 +\frac{\varkappa d^4\sinh^22\beta_0}{4\mathsf A},
\]
so \eqref{eq:II} gives the claim.
\end{proof}

\subsubsection{Reduction to two variables}
Put
\begin{equation}\label{eq:adef}
 \mathsf a=\Lambda-\frac{\mathsf Q}\rho
 -\frac59\Bigl(1+\frac4\rho\Bigr)t^2\Lambda,\qquad
 \mathsf Q=\frac72+\frac{29}{2h}
 +h\Bigl(\frac58-\frac{\Lambda^2+6}{(\Lambda+2)^2}\Bigr).
\end{equation}

\begin{lemma}\label{lem:reduce}
If $\mathsf a>0$ and
\begin{equation}\label{eq:E}
 \frac9{196}\Lambda\mathsf a^3+\frac67\cdot
 \frac{\Lambda\mathsf a(\Lambda+4\varsigma)}{(\rho+4)T}
 \ >\ \frac{31}{32}\,\mathsf P,\qquad
 \mathsf P=\Bigl(1+\frac4\Lambda+\frac{16}{\rho\Lambda}\Bigr)
 \Bigl(1+\frac{\varsigma\rho}T\Bigr),
\end{equation}
then $\mathsf A>0$ and \eqref{eq:II} hold for every $w\in\mathbb D_g$.
\end{lemma}

\begin{proof}
\emph{The bound for $\mathsf A$.} As $\varkappa<1$, we have
$1-\varkappa\ge1-c\varkappa-(1-c)\ge1-c\varkappa-S/(2c^2)$, because
$1-c=S/(1+c)$ and $1+c\ge2c^2$. By Lemma~\ref{lem:constants},
$\mathsf G/c=\Lambda/(\rho+4)\le1$. Then
$1-\mathsf G/c=\varsigma\vartheta$,
$\varepsilon^2=\varsigma Y^2/(c^2\Lambda^2)$ and
$S=\varsigma\eta_0^2/\Lambda^2$. By the equality in \eqref{eq:nu},
\begin{align*}
 \frac{\Lambda^2}\varsigma\mathsf A
 &\ge\Lambda^2\vartheta-\frac{\mathsf G}c\bigl((2y-X)^2+Y^2-\eta_0^2\bigr)
 +\frac{Y^2-\eta_0^2}{2c^2}\\
 &\ge\Lambda^2\vartheta
 -\frac{\mathsf G}c\bigl((2y-X)^2+\tfrac12Y^2-\eta_0^2\bigr)-\tfrac59\eta_0^2 ,
\end{align*}
since $\mathsf G/c\le1\le c^{-2}<\frac{10}9$. By \eqref{eq:Hm} and
$t^2=h/(\Lambda+2)^2$ the bracket is at most $\mathsf Q$. As
$\mathsf G/c=\vartheta\Lambda/\rho$ and $\eta_0^2=t^2\Lambda^2$, this gives
$\mathsf A\ge\varsigma\vartheta\,\mathsf a/\Lambda>0$.

\emph{The bound for $d$.} By \eqref{eq:Dm},
$d^2=\varsigma(2y-X)^2/(c^2\Lambda^2)\le\frac{28}3\varsigma/\Lambda^2$, because
$t^2>S$ and $S<\frac1{10}$ give
$\frac{9-6t^2}{1-S}\le\frac{9-6S}{1-S}=6+\frac3{1-S}<\frac{28}3$.

\emph{Conclusion.} If $d=0$, then \eqref{eq:II} is clear. Otherwise divide
\eqref{eq:II} by $d^4$. The right side then decreases in $d^2$ and
increases in $\mathsf A$ and $\mu_0$. So we may insert the two bounds just
proved, the bound for $\mu_0$ from Proposition~\ref{prop:nustar} and the
formula for $\sinh2\beta_0$ from Lemma~\ref{lem:constants}. Thus
\eqref{eq:II} follows from
\[
 \varkappa\,\varsigma y^2\vartheta^2\Bigl(1+\frac{\varsigma\rho}T\Bigr)^2
 <4\Bigl(\frac{\varsigma\vartheta\mathsf a}\Lambda\Bigr)^3
 \Bigl(\frac{3\Lambda^2}{28\,\varsigma}\Bigr)^2
 +4\cdot\frac{\varsigma\vartheta\mathsf a}\Lambda\cdot
 \frac{2\varsigma\vartheta^2(\Lambda+4\varsigma)}{(\rho+4)T}\cdot
 \frac{3\Lambda^2}{28\,\varsigma} .
\]
Dividing by $\varsigma\vartheta^3$ gives
\[
 \varkappa\,\frac{y^2}\vartheta\Bigl(1+\frac{\varsigma\rho}T\Bigr)^2
 <\frac9{196}\Lambda\mathsf a^3+\frac67\cdot
 \frac{\Lambda\mathsf a(\Lambda+4\varsigma)}{(\rho+4)T},
\]
whose right side is the left side of \eqref{eq:E}. It remains to show that
the left side is at most $\frac{31}{32}\mathsf P$. Now
$\varkappa\le(1-\varsigma\vartheta^2)/c$. Since $t^2>S$, we have $c>y$, so
$y^2/c<y<\frac{\sqrt{15}}4<\frac{31}{32}$ by $t>\frac14$. Further
\[
 (1-\varsigma\vartheta^2)\Bigl(1+\frac{\varsigma\rho}T\Bigr)
 \le\frac{\Lambda+4\varsigma\vartheta}{\rho+4}\cdot\frac{\rho+4}\Lambda
 =1+\frac{4\varsigma\vartheta}\Lambda ,
\]
because
$1+\frac{\varsigma\rho}T
=\frac{\rho+6+2\varsigma}{\Lambda+2+2\varsigma}\le\frac{\rho+4}\Lambda$.
Dividing by $\vartheta$ gives
$\frac1\vartheta+\frac{4\varsigma}\Lambda=1+\frac4\rho+\frac{4\varsigma}\Lambda=1+\frac4\Lambda+\frac{16}{\rho\Lambda}$.
\end{proof}

\subsubsection{Lower bounds for \texorpdfstring{$\mathsf a$}{a}}
Fix $\Lambda$ and $\rho$ and treat $h$ as an independent variable. Then
\eqref{eq:adef}, with $t^2=h/(\Lambda+2)^2$, is concave in $h$, and
$4<h\le(\Lambda+2)^2/\Lambda$. So
$\mathsf a\ge\min(\mathsf a_1,\mathsf a_2)$, where $\mathsf a_1$ and
$\mathsf a_2$ are the values at $h=4$ and at $h=(\Lambda+2)^2/\Lambda$:
\begin{align*}
 \mathsf a_1&=\Lambda-\mathsf B_0(\Lambda)-\frac{\mathsf B_1(\Lambda)}\rho,&
 \mathsf B_0&=\frac{20\Lambda}{9(\Lambda+2)^2},&
 \mathsf B_1&=\frac{77}8
 -\frac{4\Lambda^2-\frac{80}9\Lambda+24}{(\Lambda+2)^2},\\
 \mathsf a_2&=\Lambda-\frac59-\frac{\mathsf B_2(\Lambda)}\rho,&&&
 \mathsf B_2&=\frac{74}9-\frac{3\Lambda}8-\frac7{2\Lambda}
 +\frac{29\Lambda}{2(\Lambda+2)^2}.
\end{align*}
The functions $\mathsf B_0,\mathsf B_1,\mathsf B_2$ of $\Lambda$ decrease for $\Lambda\ge4$, since
\[
 \mathsf B_0'=-\frac{20(\Lambda-2)}{9(\Lambda+2)^3},\qquad
 \mathsf B_1'=-\frac{224\Lambda-592}{9(\Lambda+2)^3},\qquad
 \mathsf B_2'\le-\frac38+\frac7{2\Lambda^2}<0 .
\]
We use the values
\begin{gather*}
 \mathsf B_0(5)<\tfrac5{22},\qquad \mathsf B_1(5)<8.002,\qquad
 \mathsf B_2(5)<7.13,\\
 \mathsf B_0(6)=\tfrac5{24},\qquad \mathsf B_1(6)=\tfrac{47}6,\qquad
 \mathsf B_2(6)<\tfrac{27}4 .
\end{gather*}

\begin{lemma}\label{lem:abounds}
\begin{enumerate}[label=\textup{(\alph*)},leftmargin=2em]
\item If $x\le1$, then $x>\frac3{10}$ and
$\mathsf a\ge(372-95\,x)/100$.
\item If $x\ge1$ and $\rho\ge\frac{16}5$, then
$\mathsf a\ge\Lambda-\frac59-\frac{7.13}\rho$.
\item If $\rho\le\frac{16}5$, then $x>1.35$ and
$\mathsf a\ge\frac{15}8+\max(2-x,0)$.
\end{enumerate}
\end{lemma}

\begin{proof}
Recall that $\frac1\rho\le\frac{x(x+6)}{32}$ by Lemma~\ref{lem:trace}(b), and
$S\le\sin^2\frac\pi{10}=\frac{3-\sqrt5}8<\frac{12}{125}$.

(a) Here $\varsigma=1-\frac x\rho\ge1-\frac{x^2(x+6)}{32}\ge\frac{25}{32}$, so
$t^2=S/\varsigma<\frac18$. The coefficient of $h$ in $\mathsf Q$ decreases
with $\Lambda$ and is $\frac1{72}$ at $\Lambda=4$. Moreover
$4<h=t^2(\Lambda+2)^2<\frac{49}8$, and
$\frac{29}{2h}+\frac h{72}$ decreases on this interval, so
$\mathsf Q\le\frac{57}8+\frac1{18}<7.2$. Hence
\[
 \mathsf a\ge\tfrac{67}{72}\Lambda-\tfrac1\rho\bigl(7.2+\tfrac5{18}\Lambda\bigr)
 \ge\tfrac{67}{72}(4+x)-\tfrac{8.6}{32}\,x(x+6).
\]
The right side is concave in $x$, and at $x=0$ and $x=1$ it exceeds $3.72$
and $2.77$, respectively. This gives the bound for $\mathsf a$. If
$x\le\frac3{10}$, then $\varsigma>0.982$, while
$4\varsigma\le h\varsigma=S(x+6)^2<0.096\cdot6.3^2<3.82$, a contradiction.

(b) As $\Lambda\ge5$, we have
$\mathsf a_1\ge\Lambda-\frac5{22}-\frac{8.002}\rho$ and
$\mathsf a_2\ge\Lambda-\frac59-\frac{7.13}\rho$. The second bound is the
smaller one, since $\frac59-\frac5{22}>0.32>\frac{8.002-7.13}{3.2}$.

(c) From $x(x+6)\ge32/\rho\ge10$ we get $x>1.35$. If $x\ge2$, use
$\rho\ge x$: then
$\mathsf a_1\ge x+4-\frac5{24}-\frac{47}{6x}\ge\frac{15}8$ and
$\mathsf a_2\ge6-\frac59-\frac{27}8>2$. Now let $x=2-\upsilon$ with
$0<\upsilon<0.65$, so that
$\frac1\rho\le\frac{16-10\upsilon+\upsilon^2}{32}$. On $[5,6]$ we have
$|\mathsf B_0'|\le\frac1{25}$ and $|\mathsf B_1'|\le\frac14$, hence
\begin{align*}
 \mathsf a_1&\ge6-\upsilon-\tfrac5{24}-\tfrac\upsilon{25}
 -\bigl(\tfrac{47}6+\tfrac\upsilon4\bigr)
 \tfrac{16-10\upsilon+\upsilon^2}{32}
 \ge\tfrac{15}8+1.28\,\upsilon-0.17\,\upsilon^2-0.01\,\upsilon^3 ,\\
 \mathsf a_2&\ge6-\upsilon-\tfrac59
 -7.13\cdot\tfrac{16-10\upsilon+\upsilon^2}{32}
 \ge\tfrac{15}8+1.22\,\upsilon-0.23\,\upsilon^2 ,
\end{align*}
and both exceed $\frac{15}8+\upsilon$.
\end{proof}

\subsubsection{The inequality in two variables}
Since $x=\Lambda-4$, $\varsigma=1-\frac x\rho$ and $8t^2=\frac{\rho x}T$, all
quantities in \eqref{eq:E} are functions of $\Lambda$ and $\rho$. We
distinguish three cases, which cover all parameters:
\begin{center}
\renewcommand{\arraystretch}{1.15}
\begin{tabular}{@{}clll@{}}
\toprule
Case & Range & Bound for $\mathsf a$ & Bound for $\mathsf P$\\\midrule
1 & $x\le1$ & Lemma~\ref{lem:abounds}(a) & first bound in \eqref{eq:P}\\
2 & $x\ge1$, $\rho\ge\frac{16}5$ & Lemma~\ref{lem:abounds}(b) & both bounds in
\eqref{eq:P}\\
3 & $\rho\le\frac{16}5$ & Lemma~\ref{lem:abounds}(c) & second bound in
\eqref{eq:P}\\
\bottomrule
\end{tabular}
\end{center}
\begin{prop}\label{prop:twovar}
For $n\ge10$ and $\theta\in\mathcal I$ we have $\mathsf a>0$, and
\eqref{eq:E} holds.
\end{prop}

\begin{proof}
Lemma~\ref{lem:abounds} gives $\mathsf a>0$ in all cases; in (b) use
$\Lambda\ge5$ and $\rho\ge\frac{16}5$. By \eqref{eq:tracex} and
$S=\varsigma t^2$ we have
$\frac{\varsigma\rho}T=\frac{8S}x<\frac{96}{125\,x}$. Also
$\frac{\varsigma\rho}T\le\frac{\rho-x}{x+6}$. Hence
\begin{equation}\label{eq:P}
\begin{aligned}
 \mathsf P&\le\Bigl(1+\frac4\Lambda+\frac{16}{\rho\Lambda}\Bigr)
 \Bigl(1+\frac{96}{125x}\Bigr),\\
 \mathsf P&\le\widetilde{\mathsf P}(\rho):=
 \Bigl(1+\frac4\Lambda+\frac{16}{\rho\Lambda}\Bigr)\frac{\rho+6}{x+6},
\end{aligned}
\end{equation}
and for fixed $\Lambda$ the function $\widetilde{\mathsf P}$ is convex in $\rho$.

\medskip\noindent\emph{Case 1: $x\le1$.} Then $x>\frac3{10}$. Drop the second
term of \eqref{eq:E}, and use $\frac{16}\rho\le\frac12x^2+3x$. It
suffices that
\[
 \tfrac9{196}\,x\,(4+x)^2\Bigl(\tfrac{372-95x}{100}\Bigr)^3
 >\tfrac{31}{32}\bigl(8+4x+\tfrac12x^2\bigr)\bigl(x+\tfrac{96}{125}\bigr).
\]
The right side is convex. The left side $f(x)$ is concave on
$[\frac3{10},1]$: its logarithmic derivative
$\frac1x+\frac2{4+x}-\frac{285}{372-95x}$ lies between $0$ and
$\frac1x$, and the derivative of the logarithmic derivative is less than
$-\frac1{x^2}$, so $f''/f<0$. At $x=\frac3{10}$ the two sides are greater
than $10.3$ and less than $9.6$, and at $x=1$ they are greater than $24.3$
and less than $21.5$.

\medskip\noindent\emph{Case 2: $x\ge1$ and $\rho\ge\frac{16}5$.} Again drop
the second term of \eqref{eq:E}. Let $\rho^*=x+\frac{96(x+6)}{125x}$, the value
of $\rho$ at which the two bounds in \eqref{eq:P} agree. Then
$\rho^*\ge\frac{96}{125}+2\sqrt{\frac{576}{125}}>5$. The first bound
decreases in $\rho$ and $\widetilde{\mathsf P}$ is convex, so
$\mathsf P\le\max\bigl(\widetilde{\mathsf P}(\frac{16}5),
\widetilde{\mathsf P}(\rho^*)\bigr)$. Here
\[
 \widetilde{\mathsf P}\bigl(\tfrac{16}5\bigr)
 =\Bigl(1+\frac9\Lambda\Bigr)\frac{46}{5(x+6)}\le3.68,\qquad
 \widetilde{\mathsf P}(\rho^*)\le\mathsf P^*(x):=
 \Bigl(1+\frac{36}{5\Lambda}\Bigr)\Bigl(1+\frac{96}{125x}\Bigr),
\]
and $\mathsf P^*$ decreases. Note that $\frac{31}{32}\cdot3.68<3.6$.
\begin{itemize}[nosep]
\item If $1\le x\le\frac65$, then
$\mathsf a\ge4+x-\frac59-\frac{7.13}{32}x(x+6)$, and with this bound
$\Lambda\mathsf a^3$ decreases in $x$, so
$\frac9{196}\Lambda\mathsf a^3>4.7$, while
$\frac{31}{32}\mathsf P^*(1)<4.2$.
\item If $\frac65\le x\le1.36$, then likewise
$\frac9{196}\Lambda\mathsf a^3>4.1$, while
$\frac{31}{32}\mathsf P^*(\frac65)<3.8$.
\item If $x\ge1.36$, then
$\mathsf a\ge\Lambda-\frac59-\frac{7.13}{3.2}>\Lambda-2.79\ge2.57$ and
$\frac9{196}\Lambda\mathsf a^3>4.1$, while
$\frac{31}{32}\mathsf P^*(1.36)<3.6$.
\end{itemize}

\medskip\noindent\emph{Case 3: $\rho\le\frac{16}5$.} Then $\rho\ge2$, because
either $\rho\ge x\ge2$, or $x<2$ and $\rho\ge\frac{32}{x(x+6)}>2$. Put
$\upsilon=\max(2-x,0)\in[0,0.65)$. We have
$\frac{\Lambda+4\varsigma}T\ge\frac\Lambda{\Lambda+2}$, and
$\frac1{\rho+4}\ge\frac{25}{1089}\bigl(\frac{46}5-\rho\bigr)$, the tangent
at $\rho=\frac{13}5$. So the left side of \eqref{eq:E} is at least
\[
 \tfrac9{196}\Lambda\mathsf a^3
 +\tfrac{25}{1089}\mathsf K\bigl(\tfrac{46}5-\rho\bigr),\qquad
 \mathsf K=\tfrac67\cdot\tfrac{\Lambda^2\mathsf a}{\Lambda+2}
 \ge\tfrac{405}{56} .
\]
Here $\frac{405}{56}$ is the value for $\Lambda=6$ and
$\mathsf a=\frac{15}8$. For $x\ge2$ the bound for $\mathsf K$ is clear. For
$\Lambda=6-\upsilon$ and $\mathsf a\ge\frac{15}8+\upsilon$ it holds because
the logarithmic derivative of
$\frac{(6-\upsilon)^2(15/8+\upsilon)}{8-\upsilon}$ is at least
$-\frac2{5.35}+\frac1{2.525}+\frac18>0$. As $\widetilde{\mathsf P}$ is convex in
$\rho$ and the lower bound is linear in $\rho$, it suffices to compare
them at $\rho=2$ and $\rho=\frac{16}5$.

\emph{Let $x\ge2$.} For fixed $\rho$, $\widetilde{\mathsf P}(\rho)$ decreases with
$x$, so we may take $x=2$ on the right, and we use $\Lambda\ge6$ and
$\mathsf a\ge\frac{15}8$ on the left. At $\rho=2$ the left side is greater
than $1.816+1.195=3.011$ and the right side is
$\frac{31}{32}\cdot3<2.907$. At $\rho=\frac{16}5$ the left side is greater
than $1.816+0.996=2.812$ and the right side is
$\frac{31}{32}\cdot\frac{23}8<2.786$.

\emph{Let $x=2-\upsilon$ with $\upsilon>0$.} The expression
$\frac9{196}(6-\upsilon)(\frac{15}8+\upsilon)^3$ has logarithmic derivative
at least $\frac3{2.525}-\frac1{5.35}>1$, so it is at least
$1.816\,(1+\upsilon)$. On the right,
\[
 \widetilde{\mathsf P}(2)=\frac{8(18-\upsilon)}{(6-\upsilon)(8-\upsilon)},
 \qquad
 \widetilde{\mathsf P}\bigl(\tfrac{16}5\bigr)
 =\frac{46(15-\upsilon)}{5(6-\upsilon)(8-\upsilon)}
\]
have logarithmic derivative less than
$\frac1{5.35}+\frac1{7.35}<\frac13$, so they grow at most by the factor
$e^{\upsilon/3}\le1+\frac12\upsilon$. As $\frac12\cdot2.907<1.816$, both
comparisons persist for $\upsilon>0$.
\end{proof}

\begin{thm}[the harmonic condition]\label{thm:harmonic}
Let $n\ge10$ and $\theta\in\mathcal I$. Then \textup{(W3)} holds:
$\mathcal H\subset\mathcal M$.
\end{thm}

\begin{proof}
Let $v\in\mathcal H$. By Lemma~\ref{lem:slices}(b),
$w(v)\in\mathbb D_g$. Proposition~\ref{prop:twovar} and
Lemma~\ref{lem:reduce} give the hypotheses of
Proposition~\ref{prop:scalar}, so $v\in\mathcal M$.
\end{proof}

\section{Completion of the proof}\label{part:complete}

\subsection{\texorpdfstring{Proof of Theorem~\ref{thm:main} for $n\ge10$}{Proof of
Theorem A for n>=10}}\label{sec:proofA}
We first combine the three conditions of the wedge criterion for all
$n\ge10$.

\begin{thm}\label{thm:free}
Let $n\ge10$ and $\theta_B<\theta\le\arccos\frac7{8c}$. Then $\rho_\theta$ is
a discrete embedding.
\end{thm}

\begin{proof}
These are the parameters in $\mathcal I$, see \eqref{eq:range}.
Theorem~\ref{thm:W1} gives (W1), Theorem~\ref{thm:cone} gives (W2) and
Theorem~\ref{thm:harmonic} gives (W3). The wedge criterion
(Theorem~\ref{thm:wedgecrit}) completes the proof.
\end{proof}

\begin{proof}[Proof of Theorem~\ref{thm:main} for $n\ge10$]
Lemma~\ref{lem:easy} gives (i)$\Rightarrow$(ii). By
Theorem~\ref{thm:endpoint}, neither word is elliptic precisely for
$\theta_B\le\theta\le\pi$. This proves (ii)$\Rightarrow$(iii) and
gives the types at $\theta_B$.

For (iii)$\Rightarrow$(i), first suppose $\theta_B<\theta\le\pi$.
Corollary~\ref{prop:bound}(b) gives a discrete embedding if
$c\cos\theta\le\frac78$, that is, for $\theta\ge\arccos\frac7{8c}$, and
Theorem~\ref{thm:free} gives one for the remaining $\theta$. Letting $\theta\downarrow\theta_B$
and applying Theorem~\ref{thm:closed} proves the assertion at the
endpoint.
\end{proof}

\subsection{The limit \texorpdfstring{$n\to\infty$}{n to infinity} and the
Goldman--Parker conjecture}\label{sec:GP}
As $n\to\infty$ the finite vertex becomes ideal. Two points require
care. First, the second entry $(e^{-i\theta}-c)/s$ of $N$ in
Lemma~\ref{lem:normal} is unbounded as $n\to\infty$ for fixed
$\theta>0$. We therefore
choose polar vectors that vary continuously up to $c=1$.
Second, the groups $\Delta_n$ vary with $n$. We work on the fixed
group $\Delta_\infty$ and show that each nontrivial word survives in
all sufficiently large quotients $\Delta_n$.

\begin{lemma}\label{lem:gram}
For $0<c\le1$ and $0<\theta\le\pi$ put
\[
 \Gr(c,\theta)=\begin{pmatrix}1&1&c\\1&1&e^{i\theta}\\c&e^{-i\theta}&%
 1\end{pmatrix},
 \qquad z_0:=c-e^{i\theta}\ne0,\qquad
 x:=-\frac12-\frac{1-c^2}{2|z_0|^2}\in\R,
\]
and define the matrix
\[
 \mathbf T(c,\theta):=\begin{pmatrix}
 1 & 1 & c\\
 0 & 1 & x\,z_0\\
 0 & 1 & (x+1)\,z_0
 \end{pmatrix}.
\]
Then $\mathbf T(c,\theta)$ depends smoothly \textup{(}in fact rationally in
$c,\cos\theta,\sin\theta$\textup{)} on $(c,\theta)\in(0,1]\times(0,\pi]$,
$\det \mathbf T(c,\theta)=z_0\ne0$, and $\mathbf T^*\mathbf H\mathbf T=\Gr(c,\theta)$. The columns
$N_j=\mathbf T e_j$, $j=0,1,2$, are unit positive vectors with $\ip{N_0}{N_1}=1$,
$\ip{N_0}{N_2}=c$ and $\ip{N_2}{N_1}=e^{i\theta}$. For $c=\cos(\pi/n)$ the
representation $\varepsilon_j\mapsto I_{N_j}$ of $\Delta_n$ is conjugate to
$\rho_\theta$, and for $c=1$ the representation $\varepsilon_j\mapsto
I_{N_j}$ of $\Delta_\infty$ is conjugate to $\rho^\infty_\theta$.
\end{lemma}

\begin{proof}
Since $0<c\le1$ and $0<\theta\le\pi$, we have $z_0=c-e^{i\theta}\ne0$.
Expanding along the first column gives
$\det\mathbf T=(x+1)z_0-xz_0=z_0\ne0$. Direct evaluation with
$\mathbf H=\operatorname{diag}(1,1,-1)$ yields $\ip{N_0}{N_0}=1$,
$\ip{N_1}{N_1}=1+1-1=1$, $\ip{N_0}{N_1}=1$, $\ip{N_0}{N_2}=c$,
$\ip{N_2}{N_1}=c+xz_0-(x+1)z_0=c-z_0=e^{i\theta}$ and
\[
 \ip{N_2}{N_2}=c^2+\bigl(x^2-(x+1)^2\bigr)|z_0|^2
 =c^2-(2x+1)|z_0|^2=c^2+(1-c^2)=1,
\]
so $\mathbf T^*\mathbf H\mathbf T=\Gr(c,\theta)$. After multiplying the unit polar vectors
of the introduction by unimodular numbers we may assume $\ip{N_0}{N_1}=1$
and $\ip{N_0}{N_2}=|\ip{N_0}{N_2}|$; then $\ip{N_2}{N_1}=e^{i\theta}$ by
the definition of $\theta$ (compare Lemma~\ref{lem:normal}). As
$\det\mathbf T\ne0$, both triples are bases with the same Gram matrix, hence
differ by a unitary map.
\end{proof}

\begin{lemma}\label{lem:pin}
Let $\pi_n\colon\Delta_\infty\to\Delta_n$ be the homomorphism with
$\pi_n(\varepsilon_j)=\varepsilon_j$. If $1\ne\gamma\in\Delta_\infty$, then
$\pi_n(\gamma)\ne1$ for all sufficiently large $n$.
\end{lemma}

\begin{proof}
Write $\Delta_\infty=\Dih_\infty*\langle\varepsilon_1\rangle$ with
$\Dih_\infty=\langle\varepsilon_0,\varepsilon_2\rangle$ infinite dihedral,
and write $\gamma=d_0\varepsilon_1d_1\varepsilon_1\cdots\varepsilon_1d_j$
in normal form, with $d_i\in\Dih_\infty$ and $d_1,\dots,d_{j-1}\ne1$. The
elements of $\Dih_\infty$ are $(\varepsilon_2\varepsilon_0)^k$ and
$(\varepsilon_2\varepsilon_0)^k\varepsilon_2$, $k\in\Z$. A nontrivial one
is mapped to $1$ by $\pi_n$ only if it equals
$(\varepsilon_2\varepsilon_0)^k$ with $n\mid k$ and $k\ne0$. So if $n$
exceeds every $|k|$ that occurs in the $d_i$, then $\pi_n(\gamma)$ is a
reduced word of length at least one in $\Dih_n*\langle\varepsilon_1\rangle$,
and hence $\pi_n(\gamma)\ne1$ (Section~\ref{ssec:group}).
\end{proof}

\begin{proof}[Proof of Corollary~\ref{cor:GP}]
(i)$\Rightarrow$(ii). The word $\varepsilon_0\varepsilon_1\varepsilon_2$ is
cyclically reduced of length three in the free product $\Delta_\infty$, so
it has infinite order, and the argument of Lemma~\ref{lem:easy} applies.

(ii)$\Rightarrow$(iii). By Lemma~\ref{lem:gram} with $c=1$ and the proof
of Lemma~\ref{lem:traces}, $\tr(I_0I_1I_2)=3-12+8e^{i\theta}=8e^{i\theta}-9$.
The proof of Lemma~\ref{lem:discWB} is a polynomial identity in
$c$, so Goldman's discriminant of this trace is
$256\,G_1(\cos\theta)=256(1-\cos\theta)^2(61-64\cos\theta)$. If
$\cos\theta>61/64$, this is negative, because $\theta>0$, and $I_0I_1I_2$ is
regular elliptic.

(iii)$\Rightarrow$(i). Suppose $\cos\theta\le61/64$ and set
\[
 c_n=\cos(\pi/n),\qquad \theta_n=\max\{\theta,\theta_B(n)\}
 \quad(n\ge10).
\]
Since $\theta_B(n)\to\arccos(61/64)\le\theta$ by
Proposition~\ref{prop:limit}, we have $\theta_n\to\theta$.
Theorem~\ref{thm:main} gives a discrete embedding of $\Delta_n$
at $\theta_n$. Using the columns of $\mathbf T(c_n,\theta_n)$ from
Lemma~\ref{lem:gram} gives a conjugate embedding, say $\rho'_n$.

On $\Delta_\infty$ put $\rho_n=\rho'_n\circ\pi_n$, and let $\rho$
be the representation given by $\mathbf T(1,\theta)$. Continuity of
the columns gives $\rho_n(\gamma)\to\rho(\gamma)$ for every word
$\gamma$. Each image $\rho_n(\Delta_\infty)$ is discrete.

To apply Lemma~\ref{lem:limit}, take
$\mathcal E=\{1,\varepsilon_0,\varepsilon_1,\varepsilon_2\}$.
Fix $1\ne\gamma\in\Delta_\infty$. For all sufficiently large $n$,
$\pi_n(\gamma)\ne1$ by Lemma~\ref{lem:pin}. The elements
$\rho_n(y\gamma y^{-1})$, $y\in\mathcal E$, generate a group
isomorphic to $\langle\pi_n(\gamma)\rangle_{\pi_n(\mathcal E)}$
because $\rho'_n$ is faithful. Lemma~\ref{lem:notnil} shows that
this group is not nilpotent. Thus $\rho$ is a discrete embedding.
By Lemma~\ref{lem:gram} it is conjugate to $\rho^\infty_\theta$.
\end{proof}

In the ideal triangle group $R$ is parabolic. The limiting argument
avoids having to find an analogue of $\mathcal M$ for this case. It uses Theorem~\ref{thm:main} only for sufficiently
large $n$, and requires no computer search or certificate
(compare~\cite{S-GT,Comp}).

\appendix
\counterwithout{thm}{subsection}\counterwithin{thm}{section}

\section{The set of discrete embeddings is closed}\label{sec:closed}
We need closedness at the endpoint $\theta_B$ and a version for
varying quotients in Section~\ref{sec:GP}. Theorem~\ref{thm:closed}
is the analogue for this family of Chuckrow's theorem for Kleinian
groups~\cite{Chu}. The proof uses the Zassenhaus--Kazhdan--Margulis
lemma. If the limit fails to be a discrete embedding, a nontrivial
element and finitely many of its conjugates have images close to the
identity. In a nearby discrete group these images generate a nilpotent
subgroup. We use the tree of the free product to rule this out.

\emph{The Bass--Serre tree.}
Let $\mathcal X$ be the tree of
$\Delta_n=\Dih_n*\langle\varepsilon_1\rangle$
\cite[\S I.4, \S I.6]{Serre}. Its
vertices are the cosets $\gamma\Dih_n$ and $\gamma\langle\varepsilon_1\rangle$,
and each $\gamma\in\Delta_n$ is an edge joining $\gamma\Dih_n$ to
$\gamma\langle\varepsilon_1\rangle$. Vertex stabilisers are the conjugates
of $\Dih_n$ and of $\langle\varepsilon_1\rangle$, and edge stabilisers are
trivial. The action has no edge inversions. A finite subgroup fixes a
vertex, and its fixed set is a subtree. Since all vertex stabilisers are
finite, an element of infinite order translates along a unique invariant
line, its axis $\Ax(\gamma)$. Since edge stabilisers are trivial, a
nontrivial element of finite order fixes exactly one vertex.

\begin{lemma}\label{lem:nilpotent}
Let $H\subset\Delta_n$ be a nilpotent subgroup. Then
$H$ is finite or preserves a line of $\mathcal X$. If $H$ is infinite,
then $H$ is infinite cyclic.
\end{lemma}

\begin{proof}
Suppose $H$ is infinite. Choose $1\ne z$ in its centre.
If $z$ has finite order, its unique fixed vertex is fixed by every
element commuting with $z$, hence by $H$. Vertex stabilisers are
finite, a contradiction. Thus $z$ has infinite order. For every
$x\in H$,
\[
 x\Ax(z)=\Ax(xzx^{-1})=\Ax(z).
\]
Write $\mathfrak l=\Ax(z)$.
The kernel of the action of $H$ on $\mathfrak l$ fixes an edge, so it is
trivial, and $H$ embeds in the automorphism group of the simplicial line
$\mathfrak l$, which is infinite dihedral. If $H$ contained a reflection of
$\mathfrak l$ and a nontrivial translation, these would generate an
infinite dihedral group, which is not nilpotent. So the infinite group $H$
consists of translations, and it is infinite cyclic.
\end{proof}

\begin{lemma}\label{lem:notnil}
Let $1\ne\gamma\in\Delta_n$ and let $\langle\gamma\rangle_{\mathcal E}$ be the subgroup
generated by $y\gamma y^{-1}$,
$y\in\mathcal E=\{1,\varepsilon_0,\varepsilon_1,\varepsilon_2\}$.
Then $\langle\gamma\rangle_{\mathcal E}$ is not nilpotent.
\end{lemma}

\begin{proof}
We use the tree $\mathcal X$ and Lemma~\ref{lem:nilpotent}. No line is
preserved by all of $\Delta_n$: a line in the bipartite tree $\mathcal X$
passes through a vertex $\gamma'\Dih_n$, whose stabiliser
$\gamma'\Dih_n\gamma'^{-1}$ acts simply transitively on the $2n$ edges
$\gamma' f$, $f\in\Dih_n$, at that vertex, and cannot preserve the two
edges of the line there.

Suppose $\gamma$ has finite order and fixes the vertex $\mathfrak v$. Then
$y\gamma y^{-1}$ fixes only $y\mathfrak v$. If
$\langle\gamma\rangle_{\mathcal E}$ were finite, it would fix a vertex $\mathfrak w$, so
$y\mathfrak v=\mathfrak w=\mathfrak v$ for all $y\in\mathcal E$, and $\Delta_n$ would fix $\mathfrak v$, which is impossible since
$\Delta_n$ is infinite. So $\langle\gamma\rangle_{\mathcal E}$ is infinite, and
$y\mathfrak v\ne\mathfrak v$ for some $y\in\mathcal E$. By
Lemma~\ref{lem:nilpotent} it suffices to show that
$\langle\gamma\rangle_{\mathcal E}$ is not nilpotent if it preserves a line
$\mathfrak l$. In that case $\mathfrak v\in\mathfrak l$, for otherwise
$\gamma$ would also fix the projection of $\mathfrak v$ to $\mathfrak l$.
Thus $\gamma$ acts on $\mathfrak l$ as the reflection in $\mathfrak v$,
since it fixes no edge, and likewise $y\gamma y^{-1}$ acts as the
reflection in $y\mathfrak v\ne\mathfrak v$. These two reflections
generate an infinite dihedral group of automorphisms of $\mathfrak l$,
which is not nilpotent and is a quotient of a subgroup of
$\langle\gamma\rangle_{\mathcal E}$; so $\langle\gamma\rangle_{\mathcal E}$ is not
nilpotent.

Suppose $\gamma$ has infinite order. Then $\langle\gamma\rangle_{\mathcal E}$ is
infinite, and by Lemma~\ref{lem:nilpotent} it suffices to show that it
preserves no line. If it preserved a line $\mathfrak l$, then each of its elements of
infinite order would translate along $\mathfrak l$, so $\mathfrak l$ would
be its axis, and $y\Ax(\gamma)=\Ax(y\gamma y^{-1})=\mathfrak l=\Ax(\gamma)$
for all $y\in\mathcal E$. Then $\Delta_n$ would preserve
$\Ax(\gamma)$, which is impossible.
\end{proof}

\begin{lemma}[limits of discrete representations]\label{lem:limit}
Let $\Delta$ be a group, $\mathcal E\subset\Delta$ a finite subset
containing $1$, and $\rho_k\colon\Delta\to\mathrm{PU}(2,1)$ homomorphisms
with discrete images that converge pointwise to $\rho$. Assume that for
every $\gamma\ne1$ in $\Delta$ and all sufficiently large $k$ the group
generated by the elements $\rho_k(y\gamma y^{-1})$,
$y\in\mathcal E$, is not nilpotent. Then $\rho$ is a discrete
embedding.
\end{lemma}

\begin{proof}
We use the Zassenhaus--Kazhdan--Margulis lemma in the form of
Zassenhaus's theorem \cite[Thm.~8.16]{Rag}: a Lie group $G$ has an
open neighbourhood $\mathcal N$ of $1$ such that, for every discrete
subgroup $\Gamma'$ of $G$, the set $\Gamma'\cap\mathcal N$ is contained
in a connected nilpotent Lie subgroup of $G$. Since subgroups of
nilpotent groups are nilpotent, the subgroup of $\Gamma'$ generated by
$\Gamma'\cap\mathcal N$ is then nilpotent. Apply this with
$G=\mathrm{PU}(2,1)$. If $\rho$ is not a discrete
embedding, there are $\gamma_j\ne1$ with $\rho(\gamma_j)\to1$ (if $\rho$
is not faithful, take a constant sequence). Conjugation by the fixed
elements $\rho(y)$ is continuous, so we can fix $j$ with
$\rho(y\gamma_jy^{-1})\in\mathcal N$ for all
$y\in\mathcal E$. As $\mathcal N$ is open,
$\rho_k(y\gamma_jy^{-1})\in\mathcal N$ for all large $k$, so
these elements of the discrete group $\rho_k(\Delta)$ generate a nilpotent
group, a contradiction.
\end{proof}

\begin{thm}\label{thm:closed}
For every $n\ge3$, the set of $\theta\in[0,\pi]$ for which $\rho_\theta$
is a discrete embedding is closed.
\end{thm}

\begin{proof}
The matrices of $\rho_\theta(\varepsilon_j)$ in \eqref{eq:normal} depend
continuously on $\theta$. Let $\theta_k\to\theta$ with $\rho_{\theta_k}$
discrete embeddings. Since $\rho_{\theta_k}$ is faithful, the group
generated by $\rho_{\theta_k}(y\gamma y^{-1})$ is isomorphic
to $\langle\gamma\rangle_{\mathcal E}$, which is not nilpotent by Lemma~\ref{lem:notnil}.
Apply Lemma~\ref{lem:limit} with $\Delta=\Delta_n$.
\end{proof}

\section*{AI use declaration}
The development of this paper benefited substantially from the assistance
of the LLM tool Claude (Anthropic), particularly in the computations and
refinement of several arguments and proofs. Further, the authors used
Claude to help edit and proofread the text, check calculations, prepare
the figures, and write the verification programs.

All AI-assisted output was independently reviewed and verified by the
authors, who take full responsibility for the content of the manuscript.

\end{document}